\documentclass[11pt]{amsart}
\usepackage[margin=0.9in,includeheadfoot]{geometry}
\usepackage{enumerate}
\usepackage{comment}
\usepackage{tikz}
\usepackage{tikz-cd}
\usetikzlibrary{calc}
\usepackage{bm}
\usetikzlibrary{positioning} 
\usepackage{amsfonts}
\usepackage{amssymb}
\usepackage{amsmath,amsthm}
\usepackage{latexsym}
\usepackage{amscd}
\usepackage{esint}
\usepackage{mathrsfs}
\usepackage{indentfirst}
\usepackage{enumitem}
\newlist{Aenumerate}{enumerate}{1}
\setlist[Aenumerate]{label=(S\arabic*)}
\usepackage{enumerate}
\usepackage{slashed}
\usepackage{fancyhdr}
\usepackage{aliascnt}
\usepackage{pdfsync}
\usepackage{setspace}
\usepackage{color}
\usepackage{xcolor}
\definecolor{citeblue}{RGB}{0,0,139}
 \usepackage[colorlinks = true,
            linkcolor = citeblue,
            urlcolor  =  citeblue,
            citecolor =  citeblue,
            anchorcolor = citeblue]{hyperref}
\newtheorem{theorem}{Theorem}[section]
\newtheorem{coro}[theorem]{Corollary}
\newtheorem{lemma}[theorem]{Lemma}
\newtheorem{prop}[theorem]{Proposition}

\theoremstyle{definition}

\newtheorem*{defi*}{Definition}
\theoremstyle{remark}
\newtheorem{rmk}[theorem]{Remark}
\numberwithin{equation}{subsection}
\numberwithin{theorem}{subsection}
\newcounter{stepnum}[section]

\newcounter{claimnum}[subsection]

\newcounter{casenum}[section]

\usepackage{etoolbox}

\makeatletter
\newcommand{\reduceoperator}[1]{%
  \@for\next:=#1\do{\expandafter\reduceoperator@\expandafter{\next}}%
}
\newcommand{\reduceoperator@}[1]{%
  \csletcs{normal@#1@}{#1@}%
  \csedef{#1@}{\noexpand\reduceoperator@@\csname normal@#1@\endcsname}%
}
\newcommand{\reduceoperator@@}[1]{%
  \mathop{\mathpalette\reduceoperator@@@{#1}}%
}
\newcommand{\reduceoperator@@@}[2]{%
  \ifx#1\displaystyle\textstyle\fi#2%
}
\makeatother

\reduceoperator{bigcup,bigcap,bigotimes}

\selectfont
\allowdisplaybreaks[4]
\makeatletter
\def\@tocline#1#2#3#4#5#6#7{\relax
	\ifnum #1>\c@tocdepth % then omit
	\else
	\par \addpenalty\@secpenalty\addvspace{#2}%
	\begingroup \hyphenpenalty\@M
	\@ifempty{#4}{%
		\@tempdima\csname r@tocindent\number#1\endcsname\relax
	}{%
		\@tempdima#4\relax
	}%
	\parindent\z@ \leftskip#3\relax \advance\leftskip\@tempdima\relax
	\rightskip\@pnumwidth plus4em \parfillskip-\@pnumwidth
	#5\leavevmode\hskip-\@tempdima
	\ifcase #1
	\or\or \hskip 2em \vspace{0.5mm}\or \hskip 3em \else \hskip 3em \fi%
	#6\nobreak\relax
	\hfill\hbox to\@pnumwidth{\@tocpagenum{#7}}\par% <-- \dotfill -> \hfill
	\nobreak
	\endgroup
	\fi}
\makeatother

\begin{document}
	\title[Bubble Tree Convergence and Applications]{Bubble Tree Convergence for $\alpha$-Harmonic Maps with Free Boundaries and Applications to Geometric Flows}

	\author[Gao]{Rui Gao}
    \address{School of Mathematics and Statistics, Shaanxi Normal University, 620 West Chang'an Avenue, Xi'an, Shaanxi, 710119, P. R. China}
    \email{rui.gao@snnu.edu.cn}
	
	\author[Zhu]{Miaomiao Zhu}
	\address{School of Mathematical Sciences, Shanghai Jiao Tong University\\ 800 Dongchuan Road \\ Shanghai, 200240 \\ P. R. China}
	\email{mizhu@sjtu.edu.cn}
	
	% %\thanks{}
	 \date{\today}
	
%\commby{}% 
% --------------------------------

\begin{abstract}
We study the bubble tree convergence as $\alpha\searrow1$ of $\alpha$-harmonic maps from a compact Riemann surface with smooth nonempty boundary into a closed Riemannian manifold $N$, with free boundary on a closed smooth submanifold $\mathcal{K}\subset N$ and uniformly bounded $\alpha$-energy. We identify the limiting curves from boundary half-annular neck regions as intrinsic geodesics of $\mathcal{K}$. We further establish the energy identity and finite length of all limiting necks for minimizers of the $\alpha$-energy in a fixed homotopy class, where homotopies keep the boundary values in $\mathcal{K}$. The same conclusions hold under a uniform Morse index bound when both $N$ and $\mathcal{K}$ have positive Ricci curvature, with $\mathcal{K}$ carrying the induced metric. For minimizers in mutually distinct homotopy classes, we construct sequences of stable $\alpha$-harmonic maps for which the energy identity fails. We also construct $\alpha$-harmonic map sequences satisfying the energy identity whose neck limits include geodesics of infinite length in $N$, intrinsic geodesics of infinite length in $\mathcal{K}$, or both in the same bubble tree. Finally, as applications of bubble tree convergence, we prove that free boundary harmonic maps from oriented stratified disks with a fixed upper bound on their total Dirichlet energy represent only finitely many free homotopy classes of disk maps into $N$ with boundary in $\mathcal{K}$. Furthermore, we construct an infinite family of embedded disks for which both the free boundary harmonic map heat flow and the free boundary mean curvature flow develop finite-time singularities.
\end{abstract}

\maketitle
% \vskip1cm
\tableofcontents
% --------------------------------
% \vskip1cm
	
%%%%%%%%%%%%%%%%%%%%%%%%%%%%%%%%%%%%%%%%%%%%%%%%%%
\section{Introduction}

Sacks--Uhlenbeck \cite{sacks1981existence} introduced the $\alpha$-energy approximation in their existence theory for minimal $2$-spheres in closed Riemannian manifolds. For $\alpha>1$, the superquadratic perturbation of the Dirichlet energy satisfies the Palais--Smale condition, so that variational methods can be applied to construct its critical points. Let $(M,g)$ be a closed Riemann surface and $(N,h)$ a closed Riemannian manifold. As $\alpha\searrow1$, a sequence $\{u_\alpha\}_{\alpha\searrow1}$ of $\alpha$-harmonic maps with uniformly bounded $\alpha$-energy converges, after passing to a subsequence, to a harmonic map $u_0$ away from finitely many energy concentration points. Rescaling near these points produces nonconstant harmonic $2$-spheres, called bubbles. The remaining questions concern the energy carried by the neck regions between successive scales and the curves to which the reparametrized neck maps converge.

For sequences of harmonic maps from a fixed closed surface with uniformly bounded energy, Jost \cite{jost1991two} proved that the limiting Dirichlet energy is the sum of the energies of the base map and all bubbles. Parker \cite{Parker} proved bubble tree convergence with the no-neck property, meaning that the oscillation on each neck tends to zero. In particular, the images of the base map and all bubbles form a connected set. 

For the Sacks--Uhlenbeck approximation, determining whether the energy identity and the no-neck property hold is much more involved. Chen--Tian \cite{chen-tian} proved the energy identity and finite length of the connecting neck geodesics for a minimizing sequence in a fixed homotopy class. The energy identity for a min-max sequence was established by Jost \cite{jost1991two} and Lamm \cite{Lamm2010}. Li--Wang \cite{li2010} established a generalized (or weak) energy identity in which the contribution of each bubble depends on its concentration scale and on $\alpha-1$. They also described the limiting necks by geodesics in $N$ and, in the one-bubble case, related their lengths to the concentration scale. In particular, an infinite-length geodesic can occur. Li--Wang \cite{Li2015107} subsequently constructed a $\alpha$-harmonic map sequence for which the energy identity fails. Li--Zhu \cite{LiZhu2019} proved the energy identity and the no-neck property for spherical targets, and Bayer--Roberts \cite{BayerRoberts2026} extended these conclusions to compact homogeneous targets. Under positive Ricci curvature of $N$, Li--Liu--Wang \cite{Li-Liu-Wang2017} showed that a uniform Morse index bound forces the limiting neck geodesics to have finite length and yields the energy identity. Liu--Zhu \cite{Liu-Zhu2024} investigated the asymptotic analysis and qualitative behaviour for a general sequence of $\alpha$-harmonic maps from degenerating Riemann surfaces which answered an open problem proposed by Moore \cite{moore2017}.

When the source surface $M$ has smooth boundary, the free boundary problem allows the boundary values to move in a closed smooth supporting submanifold $\mathcal{K}\subset N$. For a critical map $u$ with $u(\partial M)\subset\mathcal{K}$, the boundary term in the first variation gives $du_x(\nu)\perp T_{u(x)}\mathcal{K}$ at each $x\in\partial M$, where $\nu$ is the outward unit conormal with respect to $g$. Fraser \cite{FraserCPAM} developed the Sacks--Uhlenbeck approximation for minimal disks with free boundary in arbitrary codimension. At a boundary concentration point, a rescaled sequence can converge either to a harmonic disk with free boundary on $\mathcal{K}$ or to a harmonic sphere, depending on the distance of the concentration centre from the boundary relative to its concentration scale. For approximate harmonic maps with uniformly bounded energy and tension fields uniformly bounded in $L^2$, Jost--Liu--Zhu \cite{Jost-Liu-Zhu2019} established the energy identity and the no-neck property at the free boundary. Gao--Zhu \cite{gao2025morse} studied the lower semicontinuity of Morse index and the upper semicontinuity of Morse index plus nullity for approximate harmonic maps with free boundaries. 
% Related boundary bubbling results for approximate H-surfaces were obtained by Gao--Wang--Zhu \cite{GaoWangZhu2025,GaoWangZhu2026}.

For $\alpha$-harmonic maps with free boundary into general compact Riemannian manifolds, Jost--Liu--Zhu \cite{JostLiuZhu2022} established a generalized energy identity and obtained length formulas when a single bubble forms at a boundary point. Furthermore, they discovered that a new phenomenon can occur at the free boundary, namely, the limit of neck can be some curve in $\mathcal{K}$, called a ``geodesic-like curve'', by an equation involving the geometry of $\mathcal{K}\hookrightarrow N$. This raises the question of whether this curve has an intrinsic characterization, and under what hypotheses the necks have finite length and all bubble energies occur with coefficient one in the generalized energy identity, which gives an energy identity. For $\alpha$-harmonic maps with free boundary into round spheres, Li--Zhu--Zhu \cite{LiChaonaZhuMiaomiaoZhu2023} proved the energy identity and the no-neck property. In a heat flow approach for minimal surfaces, under some decay assumptions on the tension fields relative to the collapsing length characterizing the degeneration of the domain surfaces, Li--Liu--Zhu \cite{LiLiuZhu2026Cylinders} obtained limiting neck geodesics in $N$ when a closed geodesic in the domain collapses and also they derived limiting neck geodesic-like curves in $\mathcal{K}$ when a geodesic in the domain joining two boundary points collapses, revealing similar phenomenon as in the case of $\alpha$-harmonic maps with free boundary. 

In this paper, particularly in Theorem \ref{Main Theorem 1}, we establish a bubble tree convergence theorem for sequences of free boundary $\alpha$-harmonic maps into general closed Riemannian manifolds and uniformly bounded $\alpha$-energy as $\alpha\searrow1$. In particular, we show that the ``geodesic-like curves'' obtained in \cite{JostLiuZhu2022} are intrinsic geodesics of $\mathcal{K}$. By analyzing the second variation of the $\alpha$-energy, we establish the lower semicontinuity of the Morse index, including the contributions from the limiting neck geodesics. Furthermore, we prove the energy identity and the finiteness of the lengths of all limiting neck geodesics for minimizers in a fixed homotopy class and for sequences of uniformly bounded Morse index when both $N$ and $\mathcal{K}$ have positive Ricci curvature. Moreover, the examples in Theorem~\ref{thm:energy-loss-and-infinite-necks} show that the energy identity may fail for general sequences of $\alpha$-harmonic maps with free boundary and that, even when it holds, a limiting neck geodesic in $N$ or in $\mathcal{K}$ may have infinite length.

Furthermore, we apply the bubble tree convergence obtained in Theorem~\ref{Main Theorem 1} to the study of homotopy classes of disk maps and singularities of geometric flows. In Theorem~\ref{thm:intro-relative-homotopy-finiteness}, we prove that free boundary harmonic maps from oriented stratified disks with uniformly bounded total energy represent only finitely many free homotopy classes of disk maps into $N$ with boundary in $\mathcal{K}$. In Theorem~\ref{thm:intro-free-boundary-flow-singularities}, we give a criterion for finite-time singularities of the free boundary harmonic map heat flow in terms of the energy and homotopy class of the initial map. In particular, for a suitable pair $(N,\mathcal{K})$, we construct infinitely many pairwise nonhomotopic conformal embeddings of a disk with uniformly bounded area for which both the free boundary harmonic map heat flow and the free boundary mean curvature flow develop singularities in finite time.

\subsection{Main results on bubble tree convergence}

Let $(M,g)$ be a compact Riemann surface with smooth nonempty boundary and $(N,h)$ a closed $n$-dimensional Riemannian manifold. Let $\mathcal{K}\subset N$ be a closed smooth embedded submanifold of dimension $k$, where $1\leq k\leq n-1$. We write $u:(M,\partial M)\to(N,\mathcal{K})$ if $u:M\to N$ satisfies $u(\partial M)\subset\mathcal{K}$. In a homotopy $u_t$ of such maps, we require that $u_t(\partial M)\subset\mathcal{K}$ for all $t\in[0,1]$. Every nonconstant weakly conformal harmonic map $u:M\to N$ with free boundary on $\mathcal{K}$ parametrizes a branched immersed minimal surface that meets $\mathcal{K}$ orthogonally at every boundary point where $du\ne0$.

By Nash's embedding theorem, we may regard $N$ as an isometrically embedded submanifold of $\mathbb{R}^K$. For $\alpha> 1$, define
\begin{equation*}
    W^{1,2\alpha}(M,N;\mathcal{K}) :=\left\{u\in W^{1,2\alpha}(M,\mathbb{R}^K):
    \begin{array}{l}
        u(x)\in N\text{ for a.e. }x\in M,\\
        \operatorname{Tr}u(x)\in\mathcal{K} \text{ for a.e. }x\in\partial M
    \end{array}\right\}.
\end{equation*}
Since $\alpha>1$, maps in $W^{1,2\alpha}(M,N;\mathcal{K})$ have continuous representatives, so the constraints $u(M)\subset N$ and $u(\partial M)\subset\mathcal{K}$ can equivalently be imposed pointwise. We use the Dirichlet energy normalization
\[
    E(u;\Omega)=\frac{1}{2}\int_\Omega|\nabla_g u|^2\,dV_g,
\]
omitting $\Omega$ when it is the full domain. The Sacks--Uhlenbeck $\alpha$-energy

\begin{equation}
    \label{eq:alpha energy 1} E_\alpha : W^{1,2\alpha}(M,N;\mathcal{K}) \rightarrow \mathbb{R}, \quad u \mapsto \frac{1}{2}\int_{M}\left( \left(1 + \left\vert \nabla_g u\right\vert^2\right)^\alpha -1 \right) dV_g
\end{equation}
is a $C^2$ functional satisfying the Palais--Smale condition. Its critical points are the $\alpha$-harmonic maps with free boundary on $\mathcal{K}$. We write $\mathcal{I}(u)$ for the Morse index of $E_\alpha$ at such a critical point on $W^{1,2\alpha}(M,N;\mathcal{K})$. When $M=D$ is the unit disk and $\pi_l(N,\mathcal{K})\neq0$ for some $l\geq2$, Fraser \cite[Lemma~1.13]{FraserCPAM} constructed nonconstant critical points of $E_\alpha$, for $\alpha>1$ sufficiently close to $1$, with uniformly bounded $\alpha$-energy and Morse index at most $l-2$.

% Using the first variation, we prove that each nonconstant limiting curve on a boundary half-annular neck region is a geodesic in $\mathcal{K}$ with respect to the metric induced by $h$. On admissible fields transported from a compact segment of such a geodesic, the second variation of $E_\alpha$, divided by $\sqrt{\alpha-1}$, converges to a positive multiple of the intrinsic geodesic index form.

We now investigate the asymptotic behavior of general $\alpha$-harmonic maps $u_\alpha \in W^{1,2\alpha}(M,N;\mathcal{K})$ with uniformly bounded $\alpha$-energy as $\alpha \searrow 1$. Write $D^M_r(x)=\{y\in\overline{M}:\operatorname{dist}_M(x,y)<r\}$. By the interior estimates of Sacks--Uhlenbeck \cite[Main Estimate~3.2 and Theorem~3.3]{sacks1981existence} and the boundary estimates of Fraser \cite[Proposition~1.7 and Theorem~1.8]{FraserCPAM}, choose $\varepsilon_0>0$ sufficiently small for the interior and boundary small-energy estimates, such that every nonconstant harmonic sphere in $N$ and every nonconstant harmonic disk with free boundary on $\mathcal{K}$ has energy at least $\varepsilon_0^2$. In our first main result below, we identify the limiting curves on the neck regions and give some sufficient conditions for these curves to have finite length and for the energy identity to hold. 

\begin{theorem}\label{Main Theorem 1}
Let $(M,g)$ be a compact Riemann surface with smooth nonempty boundary, $(N,h)$ a closed $n$-dimensional Riemannian manifold, and $\mathcal{K}\subset N$ a closed smooth embedded submanifold of dimension $1\leq k\leq n-1$. Let $\{u_\alpha\}_{\alpha\searrow1}$ be a sequence of $\alpha$-harmonic maps from $M$ to $N$ with free boundary on $\mathcal{K}$ and uniformly bounded $\alpha$-energy $\sup_{\alpha \searrow 1}E_\alpha(u_\alpha) \leq \Lambda$. After passing to a subsequence, the energy concentration set (blow-up set)
\begin{equation*}
    \mathscr{S} : = \left\{x \in \overline{M}\,:\,  \lim_{r \searrow 0} \liminf_{\alpha \searrow 1} \int_{D^M_r(x)} \left\vert \nabla_g u_\alpha\right\vert^2 dV_g \geq \varepsilon^2_0\right\}
\end{equation*}
is a finite set, denoted $\mathscr{S}=\{x_1,\ldots,x_m\}$. Along this subsequence, $u_\alpha$ converges weakly in $W^{1,2}(M,N)$ and strongly in $C^\infty_{\mathrm{loc}}(\overline{M}\setminus\mathscr{S},N)$ to a smooth harmonic map $u_0:M\to N$ with free boundary on $\mathcal{K}$. At each $x_i$, the nonconstant bubbles consist of smooth harmonic spheres $\psi_i^j:\mathbb{S}^2\to N$, $1\leq j\leq j_i$, and smooth harmonic disks $\phi_i^l:D\to N$, $1\leq l\leq l_i$, with free boundary on $\mathcal{K}$, where $1\leq j_i+l_i<\infty$. The limiting curves on boundary half-annular neck regions are intrinsic geodesics of $\mathcal{K}$. Thus, each nonconstant limiting curve along a neck is a geodesic in $N$, an intrinsic geodesic of $\mathcal{K}$, or a concatenation of the two. In the arc-length coordinates of Lemma~\ref{lem:general-collar}, the convergence is locally $C^1$ and the limiting geodesics are parameterized by arc length. 

Moreover, suppose that one of the following conditions holds:
\begin{enumerate}
    \item each $u_\alpha$ globally minimizes $E_\alpha$ in a fixed homotopy class of maps $(M,\partial M)\to(N,\mathcal{K})$;
    \item the Morse indices $\mathcal{I}(u_\alpha)$ are uniformly bounded as $\alpha\searrow1$ and both $(N,h)$ and $\mathcal{K}$, equipped with the metric induced by $h$, have positive Ricci curvature.
\end{enumerate}
Then all necks have finite length, and their limiting curves join the bubbles to one another and to the base map. We also have the energy identity
\begin{equation}\label{eq:Main Theorem 1 ide}
    \begin{aligned}
        \lim_{\alpha\searrow1}E_\alpha(u_\alpha) =\lim_{\alpha\searrow1}E(u_\alpha)=E(u_0)+\sum_{i=1}^m\sum_{j=1}^{j_i}E(\psi_i^j;\mathbb{S}^2) +\sum_{i=1}^m\sum_{l=1}^{l_i}E(\phi_i^l;D).
    \end{aligned}
\end{equation}
\end{theorem}

% For example, both curvature assumptions hold for every sufficiently small $C^2$ perturbation of the round metric on $\mathbb{S}^3$ with fixed equatorial $\mathcal{K}=\mathbb{S}^2$, even when homogeneity and reflection symmetry are lost.

In Theorem~\ref{Main Theorem 1}(1), it is essential that the homotopy class be fixed. Indeed, in the following theorem we construct a sequence of global minimizers of the $\alpha$-energy in pairwise distinct homotopy classes for which the energy identity \eqref{eq:Main Theorem 1 ide} fails. Since each minimizer has Morse index zero, this example also shows that the positive Ricci curvature assumptions on $N$ and $\mathcal{K}$ in Theorem~\ref{Main Theorem 1}(2) cannot be dropped altogether. Moreover, we construct examples in which the energy identity holds but the neck limits include a geodesic of infinite length in $N$, an intrinsic geodesic of infinite length in $\mathcal{K}$, or both in the same bubble tree.

\begin{theorem}\label{thm:energy-loss-and-infinite-necks}
Let $M=\mathbb{S}^2_+$ be the unit round upper hemisphere. There exist a smooth closed connected surface $\mathcal{K}_1$ of genus $2$ in a Euclidean coordinate ball of the flat torus $N_1=\mathbb{R}^3/(10\mathbb{Z})^3$, and a smooth metric on a closed $3$-manifold $N_2$ diffeomorphic to $\mathbb{T}^3\#\mathbb{T}^3$, for which the fixed set $\mathcal{K}_2$ of an isometric involution is a round totally geodesic $2$-sphere. Here $\mathbb{T}^3=\mathbb{R}^3/\mathbb{Z}^3$ and $\#$ denotes connected sum. Give $N_1\times N_2$ the product metric, and let $c$ be the energy of a degree-one conformal parametrization of $\mathcal{K}_2$.

In each of the following cases, there exists a sequence $\{u_\alpha\}_{\alpha\searrow1}$ of smooth $\alpha$-harmonic maps from $M$ to $N$ with free boundary on $\mathcal{K}$ and uniformly bounded $\alpha$-energy. The maps $u_\alpha$ are pairwise nonhomotopic, and each $u_\alpha$ globally minimizes $E_\alpha$ in its free homotopy class and has Morse index zero. After passing to a subsequence, we use the notation of Theorem~\ref{Main Theorem 1}. In (1) and (2)(a), the base map $u_0$ is constant and the only nonconstant bubble is a sphere bubble $\psi_1^1$ of energy $c$.
\begin{enumerate}
    \item For $(N,\mathcal{K})=(N_2,\mathcal{K}_2)$, $\mathscr{S}=\{x_1\}$ with $x_1\in M\setminus\partial M$. The energy identity \eqref{eq:Main Theorem 1 ide} fails since $E_\alpha(u_\alpha)=3c/2$ and $\liminf_{\alpha\searrow1}E(u_\alpha)\geq\sqrt{3/2}\,c>c$.

    \item In each of the following three examples, the energy identity \eqref{eq:Main Theorem 1 ide} holds and at least one limiting neck geodesic has infinite length.
    \begin{enumerate}
        \item For $(N,\mathcal{K})=(N_2,\mathcal{K}_2)$, $\mathscr{S}=\{x_1\}$ with $x_1\in M\setminus\partial M$. The limiting geodesic in $N$ on the interior annular neck region at $x_1$ has infinite length.

        \item For $(N,\mathcal{K})=(N_1,\mathcal{K}_1)$, $\emptyset\neq\mathscr{S}\subset\partial M$ and all nonconstant bubbles are disk bubbles. All neck regions of the bubble tree\footnote{Here we successively delete all terminal constant components other than the base component.} are boundary half-annular neck regions. On at least one of them, the limiting intrinsic geodesic of $\mathcal{K}$ has infinite length.

        \item For $(N,\mathcal{K})=(N_1\times N_2,\mathcal{K}_1\times\mathcal{K}_2)$, $\mathscr{S}\cap\partial M\neq\emptyset$. In the same bubble tree, the limiting geodesic in $N$ on an interior annular neck region and the limiting intrinsic geodesic of $\mathcal{K}$ on a boundary half-annular neck region both have infinite length.
    \end{enumerate}
\end{enumerate}

% On each piece of infinite length, the $C^1$ convergence of Theorem~\ref{Main Theorem 1} holds on every compact subinterval of the interior of the limiting arc in its arc-length parametrization.
\end{theorem}

% We give the detailed constructions in Section~\ref{sec:energy-loss-infinite-necks}, see Theorems~\ref{thm:free-boundary-energy-defect}, \ref{thm:ambient-infinite-neck}, \ref{thm:support-infinite-neck} and~\ref{thm:both-infinite-neck-types} for more details.

% They discovered and explored a new phenomenon, that the connection between bubbles, instead of being a geodesic joining them as in interior blow-up case, can be a more general curve that involves the geometry of both $N$ and $\mathcal{K}$, which is called geodesic-like curve in \cite{JostLiuZhu2022}.

% \subsection{Application to Existence of Minimal Disk}\ 
% \vskip5pt

\subsection{Homotopy classes and applications to geometric flows}
\label{subsec:intro-geometric-applications}

As an application of the bubble tree convergence described in Theorem~\ref{Main Theorem 1}, we study the free homotopy classes represented by harmonic maps from oriented stratified disks with free boundary on $\mathcal{K}$. We then use the finiteness of these classes under a uniform energy bound to investigate finite-time blow-up for the free boundary harmonic map heat flow and the free boundary mean curvature flow.

Let $D$ be an oriented closed disk. We denote by $[(D,\partial D),(N,\mathcal{K})]$ the set of free homotopy classes of maps $(D,\partial D)\to(N,\mathcal{K})$. During a homotopy the boundary values are allowed to vary in $\mathcal{K}$.  We regard the base map together with all the sphere and free boundary disk bubbles as a single continuous map $u:(\Sigma,\Gamma)\to(N,\mathcal{K})$ on an oriented stratified disk. Here $\Sigma$ consists of disks and $2$-spheres joined at finitely many nodes, and $\Gamma$ is the image of the union of the disk boundaries. The total energy $E(u)$ is the sum of the energies of its restrictions to the components of $\Sigma$. To define the free homotopy class represented by $u$, we choose an oriented normalization $\varphi:(D,\partial D)\to(\Sigma,\Gamma)$ and set
\[
    [u]_D:=[u\circ\varphi]\in[(D,\partial D),(N,\mathcal{K})].
\]
In Subsection~\ref{subsec:relative-homotopy}, we give the precise definitions of oriented stratified disk and normalization, and prove that $[u]_D$ is independent of the choice of the oriented normalization and the nodal resolution.

By showing that $[u]_D$ is preserved under bubble tree convergence of free boundary harmonic maps from oriented stratified disks, we obtain the following homotopy finiteness theorem.

\begin{theorem}\label{thm:intro-relative-homotopy-finiteness}
Let $(N,h)$ be a closed Riemannian manifold  and let $\mathcal{K}\subset N$ be a nonempty closed smooth embedded submanifold, with $1\leq\dim\mathcal{K}\leq\dim N-1$. For every $\Lambda\geq0$, only finitely many free homotopy classes of maps $(D,\partial D)\to(N,\mathcal{K})$ can be represented by harmonic maps from oriented stratified disks to $N$ with free boundaries on $\mathcal{K}$ and total energy at most $\Lambda$.
\end{theorem}

% We prove this result in Theorem~\ref{thm:relative-homotopy-finiteness}. 
% To identify the homotopy class of the limiting map, we use the vanishing oscillation of the maps on the neck regions proved by Jost--Liu--Zhu \cite{Jost-Liu-Zhu2019}. In contrast, smooth maps $(D,\partial D)\to(N,\mathcal{K})$ with uniformly bounded energy can represent infinitely many classes. We construct such maps as embedded disks in Proposition~\ref{prop:relative-disk-family}.

Let $g$ be a fixed smooth Riemannian metric on $D$. The harmonic map heat flow from $(D,g)$ into $N$ with free boundary on $\mathcal{K}$ is given by
\begin{equation}\label{eq:intro-free-boundary-heat-flow}
    \partial_tu=\tau_g(u),\qquad u(\partial D,t)\subset\mathcal{K},\qquad du(\nu)\perp T_{u}\mathcal{K}\quad\text{on }\partial D,
\end{equation}
where $\tau_g(u)=\operatorname{tr}_g\nabla du$ is the tension field and $\nu$ is the outward unit conormal of $(D,g)$.

For a family of immersions $F(\cdot,t):D\to N$, the mean curvature flow with free boundary on $\mathcal{K}$ is given by
\begin{equation}\label{eq:intro-free-boundary-mean-curvature-flow}
    \partial_tF=H,\qquad F(\partial D,t)\subset\mathcal{K},\qquad \eta\perp T_F\mathcal{K}\quad\text{on }\partial D,
\end{equation}
where $H$ is the mean curvature vector, defined as the trace of the second fundamental form, and $\eta$ is the outward unit conormal of the evolving surface with respect to the induced metric.

For the harmonic map heat flow with free boundary, Struwe \cite{Struwe1991FreeBoundary} proved the existence of partially regular global weak solutions on a Euclidean ball under some geometric assumptions on the supporting submanifold. For maps from compact Riemannian surfaces with geodesic boundary, Ma \cite{Ma1991} proved the existence of global weak solutions which are regular away from finitely many space-time points. Jost--Liu--Zhu \cite[Theorems~1.2 and~1.3]{Jost-Liu-Zhu2019} proved the energy identity at finite singular times and both the energy identity and the no-neck property at infinite time.

Chen--Lin \cite{ChenLin1998FreeBoundary} proved local existence and uniqueness of regular solutions and constructed examples of finite-time singularities on domains of dimension greater than two. In answer to a question of Chen--Lin \cite[Remark~4.9]{ChenLin1998FreeBoundary} in dimension two, Sire--Wei--Zheng \cite[Theorem~1]{Sire-Wei-Zheng2023} constructed solutions of the harmonic map heat flow from the upper half-plane $\mathbb{R}^2_+$ into $\mathbb{R}^2$ with free boundary on $\mathbb{S}^1$. Given finitely many distinct points on $\partial\mathbb{R}^2_+$ and any sufficiently small $T>0$, the initial map can be chosen so that the solution blows up at precisely these points at time $T$.

For the mean curvature flow with free boundary, Stahl \cite{StahlConvergence1996} proved that a compact strictly convex embedded hypersurface of dimension at least $2$ with free boundary in a Euclidean ball or half-space shrinks in finite time to a point on the supporting sphere or hyperplane, respectively. Hirsch--Li \cite{HirschLi2023} extended this result to sufficiently convex compact immersed surfaces in $\mathbb{R}^3$ with free boundary on convex barriers of bounded geometry. For rotationally symmetric graphical disks with free boundary on a pinched cylinder, Wheeler \cite{Wheeler2017FreeBoundary} and Wheeler--Wheeler \cite{WheelerWheeler2020} gave some sufficient conditions for the formation of type~I and type~II singularities in finite time, respectively.

In this paper, we give a criterion for finite-time singularities of the harmonic map heat flow with free boundary in terms of the energy and the free homotopy class of the initial map. For a fixed pair $(N,\mathcal{K})$, we use Theorem~\ref{thm:intro-relative-homotopy-finiteness} and the corresponding homotopy finiteness result for the doubled spheres to construct infinitely many pairwise nonhomotopic conformal embeddings $u_j:(D,\partial D)\to(N,\mathcal{K})$ of uniformly bounded energy for which both flows develop singularities in finite time.

\begin{theorem}\label{thm:intro-free-boundary-flow-singularities}
Let $(N,h)$ and $\mathcal{K}$ be as in Theorem~\ref{thm:intro-relative-homotopy-finiteness}. Suppose that the harmonic map heat flow \eqref{eq:intro-free-boundary-heat-flow} from $(D,g)$ into $N$ with free boundary on $\mathcal{K}$ admits a local regular solution with smooth initial map $u_0:(D,\partial D)\to(N,\mathcal{K})$. If no harmonic map $v$ from an oriented stratified disk to $N$ with free boundary on $\mathcal{K}$ satisfies $[v]_D=[u_0]$ and $E(v)\leq E(u_0)$, then the maximal existence time of the regular solution is finite.

In particular, let $B$ be a small smoothly embedded closed $3$-ball in the first summand of $\mathbb{T}^3\#\mathbb{T}^3$, disjoint from the sphere given by the connected sum. Set
    \[
        W=(\mathbb{T}^3\#\mathbb{T}^3)\setminus\operatorname{int}B, \qquad N=W_+\cup_{\partial W}W_-, \qquad \mathcal{K}=\partial W\simeq\mathbb{S}^2,
    \]
    where $W_+$ and $W_-$ are two copies of $W$ glued along their common boundary $\mathcal{K}$. There exists a smooth Riemannian metric $h$ on $N$ such that the reflection interchanging $W_+$ and $W_-$ is an isometry and $h$ is a product metric in a tubular neighborhood of $\mathcal{K}$. Let $(D,g_D)$ be the unit round upper hemisphere. There exist infinitely many smooth conformal embeddings $u_j:(D,\partial D)\to(N,\mathcal{K})$ representing pairwise distinct free homotopy classes. For each $j$, $u_j(D)\subset W_+$, $u_j^{-1}(\mathcal{K})=\partial D$,  $u_j(D)$ meets $\mathcal{K}$ orthogonally along $u_j(\partial D)$ and 
    \[
        \sup_j E(u_j)=\sup_j\operatorname{Area}(u_j(D))<\infty.
    \]
    Moreover, for each $j$, the harmonic map heat flow \eqref{eq:intro-free-boundary-heat-flow} from $(D,g_D)$ into $N$ with free boundary on $\mathcal{K}$ and initial map $u_j$ develops a singularity in finite time. The mean curvature flow \eqref{eq:intro-free-boundary-mean-curvature-flow} with free boundary on $\mathcal{K}$ and initial surface $u_j(D)$ also develops a singularity in finite time. The second fundamental form of the time slices is unbounded as $t$ approaches the maximal existence time.
\end{theorem}

% The proof is given in Theorem~\ref{thm:free-boundary-flow-singularities}. 
% The doubles of the initial disks $u_j$ lie in distinct free homotopy classes of maps from $\mathbb{S}^2$ and have twice the disk energy and area. For the mean curvature flow, we apply Theorem~\ref{thm:intro-relative-homotopy-finiteness} with support the diagonal in $N\times N$ to obtain finiteness for sphere classes defined by orientation-preserving normalizations. We then use Chen--Li's compactness theorem for closed conformal immersions \cite{ChenLiWillmore2014} on the doubled surfaces.

\subsection{Notation}

\begin{itemize}[beginpenalty=10000]
    \item For $x_0\in\mathbb{R}^2$ and $r>0$, let $D_r(x_0)=\{x=(x^1,x^2)\in\mathbb{R}^2:|x-x_0|<r\}$. We write
    \[
        \begin{aligned}
            D_r^\pm(x_0)&=D_r(x_0)\cap\{\pm x^2\geq0\},\\
            \partial^0D_r^\pm(x_0)&=D_r(x_0)\cap\{x^2=0\},\\
            \partial^\pm D_r^\pm(x_0)&=\partial D_r(x_0)\cap\{\pm x^2>0\}.
        \end{aligned}
    \]
    We omit the center when $x_0=0$ and write $D^+=D_1^+$. In a boundary isothermal chart, $\partial^0D_r^+$ and $\partial^+D_r^+$ are the genuine and artificial boundaries of $D_r^+$, respectively.

    \item In isothermal coordinates with $g=e^\varphi|dx|^2$, $\nabla u$ denotes the Euclidean gradient of $u$, so $|\nabla_g u|^2=e^{-\varphi}|\nabla u|^2$. We write $\operatorname{Osc}_A u=\sup_{x,y\in A}|u(x)-u(y)|$.

    \item We denote by $\nabla^N$ and $\nabla^{\mathcal{K}}$ the Levi-Civita connections of $N$ and $\mathcal{K}$, respectively, and by $A^N$ and $A^{\mathcal{K}}$ the second fundamental forms of $N$ in $\mathbb{R}^K$ and of $\mathcal{K}$ in $N$. For a section $V$ of $u^*TN$, $\nabla V$ denotes its covariant derivative.

    \item In the neck analysis, $\lambda_\alpha$ denotes a bubble scale or the ratio of the inner to the outer scale of a neck region. After passing to a subsequence, we write
    \[
        \mu=\lim_{\alpha\searrow1}\lambda_\alpha^{2-2\alpha}\in[1,\infty),\qquad \nu=\lim_{\alpha\searrow1}\lambda_\alpha^{-\sqrt{\alpha-1}}\in[1,\infty].
    \]

    \item The constant $C>0$ may vary from line to line and depend on $\Lambda$, the geometries of $(M,g)$, $(N,h)$ and $\mathcal{K}\subset N$, and other fixed parameters. Unless otherwise stated, $C$ is independent of $\alpha$ as $\alpha\searrow1$. We use the same notation for subsequences.
\end{itemize}

\subsection{Main ideas}\label{subsec:proof-outline}
For simplicity, we explain the proof of Theorem~\ref{Main Theorem 1} in the case of a single bubble. In Subsection~\ref{subsec:finite-tree}, we treat the general case by adapting the induction argument on the number of bubbles in \cite[p.~552]{DingTian1995}. Since the geodesic reflection across $\mathcal{K}$ need not be an isometry, we consider admissible variations of $u_\alpha$ on the original boundary half-annular neck region. Passing to the limit in the first variation of $E_\alpha$, we show that the ``geodesic-like curve'' obtained in \cite{JostLiuZhu2022} satisfies the intrinsic geodesic equation in $\mathcal{K}$ (see Proposition~\ref{prop: convergence 2}). To include the contributions of the limiting geodesics in the lower semicontinuity estimate for the Morse index, we analyze the second variation of $E_\alpha$. The key point is to evaluate the boundary term involving the second fundamental form of $\mathcal{K}$. By the Gauss equation, this term combines with the interior terms to give, after rescaling, a positive multiple of the intrinsic index form of the limiting geodesic in $\mathcal{K}$ (see Lemma~\ref{lem: to thm morse semi}). Under the positive Ricci curvature assumptions, a geodesic of infinite length in $N$ or in $\mathcal{K}$ has infinite Morse index. The lower semicontinuity estimates in Theorem~\ref{thm:morse semi} and Proposition~\ref{prop:finite-tree-index} thus exclude such limiting geodesics when the Morse indices of $u_\alpha$ are uniformly bounded. For global minimizers of $E_\alpha$ in a fixed homotopy class, the small oscillation of $u_\alpha$ on circles and semicircles of the neck regions allows us to join the base map to the bubble by fixed paths in $N$ or in $\mathcal{K}$ without changing the homotopy class. Comparison with the resulting maps gives $E_\alpha(u_\alpha)-E(u_\alpha)\leq C\sqrt{\alpha-1}$. A lower bound for this difference on the bubble scale $\lambda_\alpha$ yields $\sqrt{\alpha-1}\log(1/\lambda_\alpha)\leq C$ and hence $\nu<\infty$ and the energy identity holds (see Proposition~\ref{prop:minimizing-scale-control}).

To obtain the counterexample of energy energy in Theorem~\ref{thm:energy-loss-and-infinite-necks}, we adapt the construction in \cite{Li2015107} to free boundary disks by varying the homotopy class as $\alpha\searrow1$. Furthermore, we refine this construction to obtain three examples in which the energy identity holds and the bubble tree contains a geodesic of infinite length in $N$, an intrinsic geodesic of infinite length in $\mathcal{K}$, or both.

Our proof of Theorem~\ref{thm:intro-relative-homotopy-finiteness} is inspired by the argument for stratified $2$-spheres in \cite{ChenLiHomotopy2014}. In the free boundary case, the difficulty is to preserve the free homotopy class $[u]_D$ under bubble tree convergence. We show that the homotopy class of an oriented normalization $\varphi$ is determined by its degree on each component together with the free homotopy class of the boundary loop $\varphi|_{\partial D}$ in $\Gamma$. To recover this loop up to free homotopy, we follow the oriented disk boundaries in the prescribed cyclic order at each boundary node. We therefore first pass to a nodal resolution of each stratified disk. As we extract a bubble tree on each component, we keep track of the two preimages of each node of the resulting nodal disk. In the rescaled coordinates, several of these marked points may converge to the same point, or an interior marked point may approach the boundary of a disk component in the bubble tree. Further rescaling in these cases gives disk or sphere components on which the limiting map is constant. We retain these components in the bubble tree so that distinct branches attach at distinct points, sphere branches attach at interior points, and the boundary branches retain their cyclic order. Using the no-neck property for harmonic spheres \cite[Theorem~2.2]{Parker} and for harmonic disks with free boundary \cite[Theorem~1.1 and Section~5]{Jost-Liu-Zhu2019}, we construct oriented normalizations from a common disk so that the original and limiting maps are uniformly close after composition with these normalizations (see \eqref{eq:relative-uniform-recovery}). The two compositions are then homotopic through maps taking $\partial D$ into $\mathcal{K}$.

For Theorem~\ref{thm:intro-free-boundary-flow-singularities}, we construct conformal embeddings $u_j:(D,\partial D)\to(N,\mathcal{K})$ of uniformly bounded area in pairwise distinct free homotopy classes. Their doubles $w_j:\mathbb{S}^2\to N$ also represent pairwise distinct free homotopy classes. If the harmonic map heat flow with free boundary starting from $u_j$ were regular for all time, bubble tree convergence along a sequence of times tending to infinity would give a harmonic representative of $[u_j]$ on an oriented stratified disk with free boundary on $\mathcal{K}$ and total energy at most $E(u_j)$. By Theorem~\ref{thm:intro-relative-homotopy-finiteness}, this is possible for only finitely many $j$. Similarly, it follows from \cite[Theorem~1.1]{ChenLiHomotopy2014} that only finitely many of the classes $[w_j]$ of the doubled spheres admit harmonic representatives on oriented stratified $2$-spheres with total energy at most $E(w_j)$. Reflection across $\mathcal{K}$ extends the mean curvature flow with free boundary starting from $u_j(D)$ to the mean curvature flow of the closed surface $w_j(\mathbb{S}^2)$. If the latter flow were smooth for all time, the area dissipation identity and the compactness theorem in \cite[Theorem~1]{ChenLiWillmore2014} applied to a sequence of conformally parametrized time slices would yield such a harmonic representative of $[w_j]$. Thus, for all but finitely many $j$, both the free boundary harmonic map heat flow and the free boundary mean curvature flow develop singularities in finite time.

\subsection{Organization of the paper}\label{subsec:organization}

In Section~\ref{section 2}, we recall the small-energy estimates in Subsection~\ref{subsec:small-energy-regularity}, describe the one-bubble decomposition and geodesic reflection in Subsection~\ref{section 2.1}, and identify the limiting curves on boundary half-annular neck regions as intrinsic geodesics of $\mathcal{K}$ in Subsection~\ref{subsec:annular-geodesics}.

In Section~\ref{section 2.2}, we prove Theorem~\ref{Main Theorem 1}. Subsection~\ref{subsec:one-bubble-index} gives the second variation formula and the Morse index estimate in the one-bubble case, and Subsection~\ref{subsec:finite-tree} extends the estimate to finite bubble trees. Subsection~\ref{subsec:minimizing-scale-control} gives an estimate for the bubble scales of global minimizers in a fixed homotopy class, and Subsection~\ref{subsec:minimizing proof} completes the proof.

In Section~\ref{sec:energy-loss-infinite-necks}, we prove Theorem~\ref{thm:energy-loss-and-infinite-necks}. We locate the concentration point on the hemisphere in Subsection~\ref{subsec:hemisphere-single-concentration} and construct a counterexample to the energy identity in Subsection~\ref{subsec:examples-reflected}. In Subsections~\ref{subsec:ambient-infinite-neck} and~\ref{subsec:examples-support}, we obtain a geodesic of infinite length in $N$ and an intrinsic geodesic of infinite length in $\mathcal{K}$, respectively. In Subsection~\ref{subsec:examples-both}, both occur in the same bubble tree.

In Section~\ref{sec:homotopy-applications}, we study free boundary harmonic maps from oriented stratified disks and their applications to geometric flows. We prove the homotopy finiteness theorem in Subsection~\ref{subsec:relative-homotopy}, construct embedded disks of uniformly bounded area in Subsection~\ref{subsec:relative-disk-family}, and establish finite-time blow-up for both free boundary flows in Subsection~\ref{subsec:flow-singularities}.

%%%%%%%%%%%%%%%%%%%%%%%%%%%%%%%%%%%%%%%%%%%%
\vskip0.5cm
\section{Local geometry of \texorpdfstring{$\alpha$}{alpha}-harmonic necks}\label{section 2}
%%%%%%%%%%%%%%%%%%%%%%%%%%%%%%%%%%%%%%%%%%
In this section, we identify the geodesics that arise at an isolated boundary concentration point for one bubble case. We use the small-energy estimates in Subsection~\ref{subsec:small-energy-regularity} to decompose the neck region in Subsection~\ref{section 2.1}, and apply the annular estimates in \cite{JostLiuZhu2022} to the circular averages of the maps in Subsection~\ref{subsec:annular-geodesics}.

\subsection{Small-energy regularity}\label{subsec:small-energy-regularity}

In this subsection, we recall the local $W^{1,p}$ estimates for $\nabla u_\alpha$ in terms of its $L^2$ norm when the Dirichlet energy is small. Lemmas~\ref{lem:interior small} and~\ref{lem: boundary small} give these estimates on disks and boundary half-disks, respectively.

In an isothermal chart, $\nabla u$ denotes the Euclidean coordinate gradient of the map into $\mathbb{R}^K$, so $2E(u;\Omega)=\int_\Omega|\nabla u|^2\,dx$. A dilation by a scale $0<r_\alpha\leq1$ replaces the constant $1$ in the Euler--Lagrange equation by $r_\alpha^2$. The estimates below also apply to this equation for a fixed positive lower bound on $r_\alpha^{2\alpha-2}$, as in \cite[equation~(1.3) and Lemmas~2.3--2.4]{JostLiuZhu2022}. At $\alpha=1$ the maps in the two lemmas are harmonic.

\begin{lemma}[Interior small-energy regularity {\cite[Lemma~2.3]{JostLiuZhu2022}}]\label{lem:interior small}
Let $g_\alpha=e^{\varphi_\alpha}((dx^1)^2+(dx^2)^2)$ on $D_1$, with $\varphi_\alpha(0)=0$ and $g_\alpha\to g$ in $C^\infty(D_1)$ as $\alpha\searrow1$. For every $1<p<\infty$, there exist $\epsilon_0=\epsilon_0(p,g,N)>0$ and $\alpha_0>1$ such that every $\alpha$-harmonic map $u_\alpha:(D_1,g_\alpha)\to N$ with $1\leq\alpha\leq\alpha_0$ and $E(u_\alpha)\leq\epsilon_0$ satisfies
\[
    \|\nabla u_\alpha\|_{W^{1,p}(D_{1/2})}\leq C(p,g,N)\|\nabla u_\alpha\|_{L^2(D_1)}.
\]
Here $\alpha_0$ may also depend on $\{g_\alpha\}$.
\end{lemma}

\begin{lemma}[Boundary small-energy regularity {\cite[Lemma~2.4]{JostLiuZhu2022}}]\label{lem: boundary small}
Let $g_\alpha=e^{\varphi_\alpha}((dx^1)^2+(dx^2)^2)$ on $D^+$, with $\varphi_\alpha(0)=0$ and $g_\alpha\to g$ in $C^\infty(D^+)$ as $\alpha\searrow1$. For every $1<p<\infty$, there exist $\epsilon_0=\epsilon_0(p,g,N,\mathcal{K})>0$ and $\alpha_0>1$ such that for $1\leq\alpha\leq\alpha_0$, every $\alpha$-harmonic map $u_\alpha:(D^+,g_\alpha)\to N$ with free boundary on $\mathcal{K}$ along $\partial^0D^+$ and $E(u_\alpha)\leq\epsilon_0$ satisfies
\[
    \|\nabla u_\alpha\|_{W^{1,p}(D^+_{1/2})}\leq C(p,g,N,\mathcal{K})\|\nabla u_\alpha\|_{L^2(D^+)}.
\]
Here $\alpha_0$ may also depend on $\{g_\alpha\}$.
\end{lemma}

\subsection{Decomposition of the neck region and geodesic reflection}\label{section 2.1}

In this subsection, we consider $\alpha$-harmonic maps with free boundary on $\mathcal{K}$ and uniformly bounded $\alpha$-energy. We assume that exactly one bubble forms at an isolated boundary concentration point. Following the blow-up analysis in \cite[Theorem~3.1]{JostLiuZhu2022}, we decompose the neck into annuli and half-annuli, estimate the oscillation of $u_\alpha$ on the transition regions, and extend the map across the genuine boundary by reflection.

Choose a boundary isothermal chart in which $x_1$ is the origin and the only concentration point. On $D^+$ write $g=e^\varphi((dx^1)^2+(dx^2)^2)$ with $\varphi$ smooth up to the genuine boundary. Shrinking the chart before identifying it with $D^+$ gives $c=e^{\varphi(0)}\leq1$. Since $1+|du|_g^2=c^{-1}(c+|du|_{g/c}^2)$, the local estimates apply with metric $g/c$, normalized at the origin, and regularizing constant $c$. Let $x_\alpha\in\overline{D^+_{1/2}}$ attain the maximum in
\[
    \lambda_\alpha^{-1}=\|\nabla u_\alpha\|_{L^\infty(D^+_{1/2})} =|\nabla u_\alpha(x_\alpha)|.
\]
Since the energy concentrates at $0$, we have $\lambda_\alpha\to0$. By the smooth convergence of $u_\alpha$ away from $0$, we obtain $x_\alpha\to0$.

To compare $\lambda_\alpha$ with the scale in \cite[equation~(3.3)]{JostLiuZhu2022}, denote the center and radius chosen there by $z_\alpha\to0$ and $\ell_\alpha\to0$. The set $D^+_{\ell_\alpha}(z_\alpha)$ has prescribed small Dirichlet energy $\eta>0$, and $E(u_\alpha;D^+_q(z))\leq\eta$ whenever $q\leq\ell_\alpha$ and $D^+_q(z)\subset D^+$. By H\"older's inequality and the uniform $\alpha$-energy bound,
\[
    (2\eta)^\alpha \leq |D^+_{\ell_\alpha}(z_\alpha)|^{\alpha-1} \int_{D^+_{\ell_\alpha}(z_\alpha)}|\nabla u_\alpha|^{2\alpha}\,dx \leq C\ell_\alpha^{2\alpha-2}.
\]
Fix $p>2$ and take $\eta$ below the two small-energy thresholds for this $p$. If $x_\alpha$ is at least $\ell_\alpha/8$ from the flat boundary, use the interior disk of radius $\ell_\alpha/8$ about $x_\alpha$. Otherwise use the half-disk of radius $\ell_\alpha/2$ about its boundary projection. In both cases, the small-energy estimate after dilation and Sobolev embedding give $\ell_\alpha|\nabla u_\alpha(x_\alpha)|\leq C$. For the reverse bound, $D^+_{\ell_\alpha}(z_\alpha)\subset D^+_{1/2}$ for $\alpha$ sufficiently close to $1$, so $2\eta\leq\pi\ell_\alpha^2\lambda_\alpha^{-2}$. Thus $\ell_\alpha/\lambda_\alpha$ is bounded above and away from zero, and $\lambda_\alpha^{2\alpha-2}$ has a positive lower bound.

Set
\[
    \widetilde{D}_\alpha=\{x\in\mathbb{R}^2:x_\alpha+\lambda_\alpha x\in D^+\}, \qquad v_\alpha(x)=u_\alpha(x_\alpha+\lambda_\alpha x).
\]
On $\partial^0\widetilde{D}_\alpha=\{x:x_\alpha+\lambda_\alpha x\in\partial^0D^+\}$ the rescaled maps have free boundary on $\mathcal{K}$. Write $d_\alpha=x_\alpha^2$ for the Euclidean distance from $x_\alpha$ to $\partial^0D^+$. After passing to a subsequence, we have the following alternatives.
\begin{itemize}
    \item If $d_\alpha/\lambda_\alpha\to\infty$, every compact subset of $\mathbb{R}^2$ is eventually contained in $\widetilde{D}_\alpha$, and $v_\alpha$ converges in $C^1_{\mathrm{loc}}(\mathbb{R}^2)$ to a nonconstant harmonic map. By conformal compactification and the removable singularity theorem \cite[Theorem~3.6]{sacks1981existence}, this map extends to a harmonic sphere $\psi:\mathbb{S}^2\to N$.
    \item If $d_\alpha/\lambda_\alpha\to a\in[0,\infty)$, every compact subset of the open half-plane $\{x\in\mathbb{R}^2:x^2>-a\}$ is eventually contained in $\widetilde{D}_\alpha$. After identifying the moving flat boundary with $\{x^2=-a\}$ by vertical translation, $v_\alpha$ converges in $C^1$ on compact subsets up to this boundary to a nonconstant harmonic map with free boundary on $\mathcal{K}$. Conformal compactification and the boundary removable singularity theorem \cite[Theorem~2.12]{JostLiuZhu2022} give a harmonic disk $\phi$ with free boundary on $\mathcal{K}$.
\end{itemize}
In both cases, $u_\alpha$ converges smoothly to $u_0$ on compact subsets of $D^+\setminus\{0\}$, including its genuine boundary. The rescaled gradients are bounded by $1$ on fixed compact sets. On sufficiently small disks and boundary half-disks, Lemmas~\ref{lem:interior small} and~\ref{lem: boundary small} give uniform $W^{2,p}$ bounds for $p>2$, also after the boundary translation. Thus the convergence is locally $C^1$ and the normalization $|\nabla v_\alpha(0)|=1$ gives a nonconstant limit. In the rescaled equation \cite[(1.3)]{JostLiuZhu2022}, the term multiplied by $\alpha-1$ is bounded in local $L^p$ by $C(\|\nabla^2 v_\alpha\|_{L^p}+\|\nabla v_\alpha\|_{L^p})$, because the ratio of the squared gradient to the regularizing constant plus the squared gradient is at most one. The limit is therefore harmonic, and $C^1$ convergence passes the free boundary condition to the limit in the half-plane case. Its Dirichlet energy is finite by the uniform energy bound.

If $|x_\alpha-z_\alpha|/\lambda_\alpha$ were unbounded, then for any fixed $R>0$ the sets $D^+_{R\lambda_\alpha}(x_\alpha)$ and $D^+_{R\ell_\alpha}(z_\alpha)$ would be disjoint along a subsequence, giving two distinct nonconstant bubbles. The one-bubble assumption therefore gives $|x_\alpha-z_\alpha|=O(\lambda_\alpha)$. After passing to a further subsequence, the two rescaled limits differ only by a translation and a dilation and have the same Dirichlet energy. The two choices give the same limits $\mu,\nu$ in Subsection~\ref{subsec:annular-geodesics} and, in the sphere-bubble case, the same limiting exponent $s_0$ defined below. Indeed, the logarithms of the two scales differ by $O(1)$, and in the sphere-bubble case their distances from the flat boundary have ratio tending to $1$.

For fixed small $\delta>0$ and large $R$, consider the neck region
\[
    D^+_\delta(x_\alpha)\setminus D^+_{\lambda_\alpha R}(x_\alpha).
\]
Set $x_\alpha'=(x_\alpha^1,0)$, the Euclidean projection onto the genuine boundary. Following \cite{Jost-Liu-Zhu2019}, we separate the half-annuli centered at $x_\alpha'$ from the transition regions. For a disk bubble, the boundary half-annular neck region $\mathcal{C}_2$ lies between the two transition regions $\mathcal{C}_1$ and $\mathcal{C}_3$. As in \cite[Figure~1]{gao2025morse}, we write
\begin{align*}
    \mathcal{C}_1&=D^+_\delta(x_\alpha)\setminus D^+_{\delta/2}(x_\alpha'),\\
    \mathcal{C}_2&=D^+_{\delta/2}(x_\alpha')\setminus D^+_{2\lambda_\alpha R}(x_\alpha'),\\
    \mathcal{C}_3&=D^+_{2\lambda_\alpha R}(x_\alpha')\setminus D^+_{\lambda_\alpha R}(x_\alpha).
\end{align*}
Since $d_\alpha/\lambda_\alpha\to a<\infty$, for $R$ sufficiently large and then $\alpha$ sufficiently close to $1$ the displayed disks are nested and
\begin{align*}
    \mathcal{C}_1&\subset D^+_\delta(x_\alpha)\setminus D^+_{\delta/4}(x_\alpha),& \mathcal{C}_3&\subset D^+_{4\lambda_\alpha R}(x_\alpha)\setminus D^+_{\lambda_\alpha R}(x_\alpha).
\end{align*}
For a sphere bubble, $\mathcal{D}_1$ is the outer transition region and $\mathcal{D}_3$ joins the boundary half-annular neck region $\mathcal{D}_2$ to the interior annular neck region $\mathcal{D}_4$. As in \cite[Figure~2]{gao2025morse}, we write
\begin{align*}
    \mathcal{D}_1&=D^+_\delta(x_\alpha)\setminus D^+_{\delta/2}(x_\alpha'),\\
    \mathcal{D}_2&=D^+_{\delta/2}(x_\alpha')\setminus D^+_{2d_\alpha}(x_\alpha'),\\
    \mathcal{D}_3&=D^+_{2d_\alpha}(x_\alpha')\setminus D_{d_\alpha}(x_\alpha),\\
    \mathcal{D}_4&=D_{d_\alpha}(x_\alpha)\setminus D_{\lambda_\alpha R}(x_\alpha).
\end{align*}
Here $d_\alpha\to0$ and $d_\alpha/\lambda_\alpha\to\infty$. For each fixed $\delta,R$ and $\alpha$ sufficiently close to $1$, $D_{d_\alpha}(x_\alpha)$ lies in the interior and its circle is tangent to the genuine boundary at $x_\alpha'$, and
\begin{align*}
    \mathcal{D}_1&\subset D^+_\delta(x_\alpha)\setminus D^+_{\delta/4}(x_\alpha),& \mathcal{D}_3&\subset D^+_{4d_\alpha}(x_\alpha)\setminus D^+_{d_\alpha}(x_\alpha).
\end{align*}

Write $\operatorname{Osc}_A u=\sup_{x,y\in A}|u(x)-u(y)|$ in the fixed Euclidean embedding of $N$. We show below that the oscillation of $u_\alpha$ on $\mathcal{D}_3$ tends to zero as $\alpha\searrow1$. On $\mathcal{C}_1$ and $\mathcal{D}_1$ we let $\delta\searrow0$ after $\alpha\searrow1$, and on $\mathcal{C}_3$ we let $R\to\infty$ after $\alpha\searrow1$, to obtain the same conclusion. Thus it suffices to study $u_\alpha$ on $\mathcal{C}_2$ for a disk bubble and on $\mathcal{D}_2$ and $\mathcal{D}_4$ for a sphere bubble.

In the sphere-bubble case, the transition region $\mathcal{D}_3$ occurs at scale $d_\alpha=\lambda_\alpha^{s_\alpha}$. Since $\lambda_\alpha<d_\alpha<1$ for $\alpha$ sufficiently close to $1$, we have $0<s_\alpha<1$ and, after passing to a subsequence, $s_\alpha\to s_0\in[0,1]$.

Geodesic reflection has been used for free boundary systems of harmonic type \cite{Hamilton1975,Gulliver-Jost1987,FraserCPAM,Chen-Jost-Wang-Zhu2013,Jost-Liu-Zhu2019}. We use the reflection in \cite[equation~(1.9)]{JostLiuZhu2022}. Choose a tubular radius $\delta_0>0$ for which the nearest-point projection $\Pi_{\mathcal{K}}$ in $N$ onto $\mathcal{K}$ is smooth on $\mathcal{K}_{\delta_0}=\{y\in N:\operatorname{dist}_N(y,\mathcal{K})<\delta_0\}$. The reflection is the involution
\[
    \sigma(y)=\exp^N_{\Pi_{\mathcal{K}}(y)} \bigl(- (\exp^N_{\Pi_{\mathcal{K}}(y)})^{-1}(y)\bigr), \qquad y\in\mathcal{K}_{\delta_0},
\]
where the inverse exponential denotes the normal vector in the tubular coordinates. At $y\in\mathcal{K}$ its differential is the identity on $T_y\mathcal{K}$ and minus the identity on the orthogonal complement of $T_y\mathcal{K}$ in $T_yN$.

We take the covariant Hessian of $\sigma$ using the Levi-Civita connection $\nabla^N$ of $(N,h)$ on its source and target. For tangent fields $X,Y$ on $\mathcal{K}$, the tangential and normal components of $\nabla^N_XY$ are $\nabla^{\mathcal{K}}_XY$ and $A^{\mathcal{K}}(X,Y)$, respectively.

\begin{lemma}\label{lem:geodesic in K}
For $y\in\mathcal{K}$ and $X,Y\in T_y\mathcal{K}$, one has
\begin{equation}\label{eq:geodesic in K 1}
    \mathrm{Hess}(\sigma)_y(X,Y)=2A^{\mathcal{K}}_y(X,Y).
\end{equation}
Consequently, if a $C^2$ curve $\gamma$ in $\mathcal{K}$ satisfies
\begin{equation}\label{eq:geodesic curve equatoin}
    \nabla^N_{\dot{\gamma}}\dot{\gamma} =\frac{1}{2}\mathrm{Hess}(\sigma)_\gamma (\dot{\gamma},\dot{\gamma}),
\end{equation}
then $\gamma$ is an affinely parametrized intrinsic geodesic of $\mathcal{K}$.
\end{lemma}
\begin{proof}
Extend $X,Y$ to tangent fields on $\mathcal{K}$. The definition gives
\[
    \mathrm{Hess}(\sigma)(X,Y) =\nabla^{\sigma^*TN}_X(d\sigma(Y))-d\sigma(\nabla^N_XY).
\]
Since $\sigma$ fixes $\mathcal{K}$ and $d\sigma(Y)=Y$ there, the first term is $\nabla^N_XY$. For the second term,
\[
    d\sigma(\nabla^N_XY) =d\sigma\bigl(\nabla^{\mathcal{K}}_XY+A^{\mathcal{K}}(X,Y)\bigr) =\nabla^{\mathcal{K}}_XY-A^{\mathcal{K}}(X,Y).
\]
Taking the difference of the two terms, we obtain \eqref{eq:geodesic in K 1}. The Gauss formula reduces \eqref{eq:geodesic curve equatoin} to $\nabla^{\mathcal{K}}_{\dot{\gamma}}\dot{\gamma}=0$.
% If $A^N$ is the geometric second fundamental form of $N\subset\mathbb{R}^K$, the Euclidean acceleration is
% \[
%  \frac{d^2\gamma}{dt^2}
%   =A^N_\gamma(\dot{\gamma},\dot{\gamma})
%        +A^{\mathcal{K}}_\gamma(\dot{\gamma},\dot{\gamma}).
% \]
\end{proof}

By \cite[Lemma~2.1]{JostLiuZhu2022}, for the fixed metric $g$ and tubular radius $\delta_0$ there are $\varepsilon_1>0$ and $\alpha_1>1$ such that each $\alpha$-harmonic map with free boundary as in Lemma~\ref{lem: boundary small} with $1\leq\alpha\leq\alpha_1$ and $\|\nabla u_\alpha\|_{L^2(D^+)}\leq\varepsilon_1$ satisfies $u_\alpha(D^+_{1/2})\subset\mathcal{K}_{\delta_0}$. On such a half-disk define
\begin{equation*}
    \widehat{u}_\alpha (x ) : = \left\{
    \begin{aligned}
        & u_\alpha(x), \quad &\text{for }& x \in D^+_{1/2},\\
        & \sigma(u_\alpha(\rho(x))) &\text{for }& x \in D^-_{1/2},
    \end{aligned}
    \right.
\end{equation*}
where $\rho(x^1,x^2)=(x^1,-x^2)$. The two definitions agree on the flat boundary. The free boundary condition and the formula for $d\sigma$ there give matching tangential and normal first derivatives. The same construction defines a $C^1$ extension across the flat portions of a half-annulus whose image lies in the tubular neighborhood.

Under the one-bubble assumption, it follows from \cite[equation~(3.9)]{JostLiuZhu2022} that for each $\varepsilon>0$ we can choose $R$ sufficiently large and $\delta>0$ sufficiently small so that, for all sufficiently small $\alpha-1>0$, we have
\begin{equation}\label{eq:bounded annulas 0}
    \int_{D^+_{2t}(x_\alpha)\setminus D^+_t(x_\alpha)} |\nabla u_\alpha|^2\,dx\leq\varepsilon^2, \qquad \lambda_\alpha R/2\leq t\leq2\delta .
\end{equation}
Indeed, $|x_\alpha-z_\alpha|=O(\lambda_\alpha)$ and $\ell_\alpha/\lambda_\alpha$ is bounded above and below, so each such annulus lies in a fixed number of the annuli in that estimate. The corresponding dyadic bounds about $x_\alpha'$ follow by comparing the two centers. In the disk-bubble case choose $R$ large enough that $d_\alpha\leq\lambda_\alpha R/8$. For $\lambda_\alpha R\leq t\leq\delta$, the annulus $D^+_{2t}(x_\alpha')\setminus D^+_t(x_\alpha')$ lies between radii $t/2$ and $4t$ about $x_\alpha$. In the sphere-bubble case the same shifted annulus lies between radii $t/4$ and $4t$ about $x_\alpha$ for $3d_\alpha/2\leq t\leq\delta$. In this case $d_\alpha/\lambda_\alpha\to\infty$, so $t/4\geq\lambda_\alpha R/2$ for all sufficiently small $\alpha-1$. Applying \eqref{eq:bounded annulas 0} on these finitely many dyadic annuli gives
\begin{equation}\label{eq:annular-energy-projection}
    \int_{D^+_{2t}(x_\alpha')\setminus D^+_t(x_\alpha')} |\nabla u_\alpha|^2\,dx\leq C\varepsilon^2
\end{equation}
throughout the respective ranges. On $\mathcal{D}_4$, \eqref{eq:bounded annulas 0} applies directly with center $x_\alpha$.

We next explain why the regions $\mathcal{C}_1$, $\mathcal{C}_3$, $\mathcal{D}_1$ and $\mathcal{D}_3$ do not contribute additional connecting curves. For each fixed $\delta>0$, the regions $\mathcal{C}_1$ and $\mathcal{D}_1$ are contained in $D^+_\delta(x_\alpha)\backslash D^+_{\delta/4}(x_\alpha)$ when $\alpha-1$ is sufficiently small. Smooth convergence to $u_0$ away from $0$, followed by continuity of $u_0$ at $0$, therefore gives
\begin{align*}
    \lim_{\delta\searrow0}\limsup_{\alpha\searrow1} \operatorname{Osc}_{\mathcal{C}_1}u_\alpha&=0 &&\text{in the disk-bubble case},\\
    \lim_{\delta\searrow0}\limsup_{\alpha\searrow1} \operatorname{Osc}_{\mathcal{D}_1}u_\alpha&=0 &&\text{in the sphere-bubble case}.
\end{align*}

In the disk-bubble case, choose $R$ so large that $d_\alpha<\lambda_\alpha R/8$ for all sufficiently small $\alpha-1$. After rescaling by $\lambda_\alpha$, the region $\mathcal{C}_3$ is contained in $\{R\leq |x|\leq 3R\}$ in the coordinates centered at $x_\alpha$. Uniform convergence to the disk bubble, together with removability at its boundary point at infinity, implies
\[
    \lim_{R\to\infty}\limsup_{\alpha\searrow1} \operatorname{Osc}_{\mathcal{C}_3}u_\alpha=0.
\]

In the sphere-bubble case, rescale instead by $d_\alpha$ about $x_\alpha$. The genuine boundary then becomes the line $x^2=-1$, and the rescaled region $\mathcal{D}_3$ lies in a fixed bounded region with $1\leq|x|\leq3$. It can be covered by a fixed finite collection of interior disks and boundary half-disks. The enlarged covering disks can be chosen to stay in $\{x^2\geq-1,\;1/2<|x|<4\}$ and to cover a connected neighborhood of the rescaled transition region. In the original coordinates their union is contained in
\[
    D^+_{4d_\alpha}(x_\alpha) \backslash D^+_{d_\alpha/2}(x_\alpha).
\]
By \eqref{eq:bounded annulas 0}, the energy on this union is at most $C\varepsilon^2$ for all sufficiently small $\alpha-1$. The rescaled small-energy estimates on the covering disks give an oscillation bound $C\varepsilon$ on each member of the cover. Comparing values on overlapping members of this finite cover gives $\operatorname{Osc}_{\mathcal{D}_3}u_\alpha\leq C\varepsilon$. Since $\varepsilon>0$ is arbitrary, we conclude that
\[
    \lim_{\alpha\searrow1} \operatorname{Osc}_{\mathcal{D}_3}u_\alpha=0.
\]
The estimates in \cite[Lemmas~2.3 and~2.4]{JostLiuZhu2022} hold with uniform constants after rescaling. Indeed, the regularizing constant becomes $d_\alpha^2$, and $d_\alpha^{2\alpha-2}\geq \lambda_\alpha^{2\alpha-2}$ has a positive lower bound. The conformal factors $\varphi(x_\alpha+d_\alpha x)$ converge smoothly on every fixed covering disk.

\begin{rmk}\label{rmk: extension of u}
Cover a semicircle of radius $t$ in $\mathcal{C}_2$ or $\mathcal{D}_2$ by a fixed number of disks and boundary half-disks of radius comparable to $t$, with their enlargements between radii $3t/4$ and $5t/4$ about $x_\alpha'$. We have $3t/4\geq\lambda_\alpha R$ in $\mathcal{C}_2$ and $3t/4\geq3d_\alpha/2$ in $\mathcal{D}_2$. Thus \eqref{eq:annular-energy-projection} and Lemmas~\ref{lem:interior small} and~\ref{lem: boundary small} give
\begin{equation}\label{eq:small osc}
    \sup_{\theta_1,\theta_2\in[0,\pi]} |u_\alpha(t,\theta_1)-u_\alpha(t,\theta_2)| \leq C\|\nabla u_\alpha\|_{L^2(D^+_{5t/4}(x_\alpha')\setminus D^+_{3t/4}(x_\alpha'))} \leq C\varepsilon .
\end{equation}
Both endpoints map into $\mathcal{K}$. By compactness, $N\setminus\mathcal{K}_{\delta_0}$ has positive Euclidean distance from $\mathcal{K}$ whenever it is nonempty. Choosing $\varepsilon$ sufficiently small in \eqref{eq:small osc} ensures that $u_\alpha$ maps every such semicircle into $\mathcal{K}_{\delta_0}$. Hence we can define $\widehat{u}_\alpha$ on the reflected annulus.

\end{rmk}

\subsection{Convergence to geodesics on annular and half-annular neck regions}\label{subsec:annular-geodesics}

For a single bubble at an interior concentration point, the limiting geodesic in $N$ was described in \cite[Theorem~1.3]{li2010}. At a boundary concentration point, we use the annular estimates in \cite{JostLiuZhu2022} and the first variation of $E_\alpha$ to show that the limiting curve on a half-annulus is an intrinsic geodesic of $\mathcal{K}$. On a full annulus we recover the geodesic equation in $N$ by the same argument.

After passing to a subsequence, we assume that the following limits exist:
\[
    \mu:=\lim_{\alpha\searrow1}\lambda_\alpha^{2-2\alpha} \in[1,\mu_{\max}], \qquad \nu:=\lim_{\alpha\searrow1} \lambda_\alpha^{-\sqrt{\alpha-1}}\in[1,\infty].
\]
Here $\mu_{\max}<\infty$ is a fixed upper bound supplied by the uniform $\alpha$-energy bound. For $\nu=1$, we argue as in \cite[proof of Theorem~4.1, case~(1)]{JostLiuZhu2022} to obtain
\[
    \lim_{\delta\searrow0}\lim_{R\to\infty}\limsup_{\alpha\searrow1} \operatorname{Osc}_{D^+_\delta(x_\alpha)\setminus D^+_{\lambda_\alpha R}(x_\alpha)}u_\alpha=0.
\]
For $\nu>1$, let $w$ denote the unique bubble, equal to $\phi$ in the disk-bubble case and $\psi$ in the sphere-bubble case. In \cite{JostLiuZhu2022}, the energy of $w$ is $\int|\nabla w|^2=2E(w)$. With our normalization, the constants in the estimates for the radial derivatives are $\sqrt{4E(w)/\pi}$ on a half-annulus and $\sqrt{2E(\psi)/\pi}$ on a full annulus.

\begin{prop}[{\cite[Proposition 4.6 and Corollary 4.7]{JostLiuZhu2022}}]
\label{prop: convergence 1}
Suppose that $0\in\partial^0D^+$ is the only blow-up point, that exactly one bubble occurs, and that $\nu>1$. Let $0<t_1<t_2<1$. The polar coordinates $(r,\theta)$ and $(r^\prime,\theta^\prime)$ are centered at $x_\alpha$ and $x_\alpha^\prime$, respectively.
\begin{enumerate}
    \item If $d_\alpha/\lambda_\alpha\to a<\infty$, or if $d_\alpha/\lambda_\alpha\to\infty$ and $t_2<s_0$, then
    \begin{equation}\label{prop: convergence 1 eq 1}
        \frac{\lambda_\alpha^t}{\sqrt{\alpha-1}} \left|\frac{\partial\widehat{u}_\alpha}{\partial r^\prime} (\lambda_\alpha^t,\theta^\prime)\right| \longrightarrow\mu^{1-t}\sqrt{\frac{4E(w)}{\pi}} \quad\text{uniformly on }[t_1,t_2]\times[0,2\pi],
    \end{equation}
    and
    \begin{equation*}
        \frac{1}{\sqrt{\alpha-1}} \left|\frac{\partial\widehat{u}_\alpha}{\partial\theta^\prime} (\lambda_\alpha^t,\theta^\prime)\right| \longrightarrow0 \quad\text{uniformly on }[t_1,t_2]\times[0,2\pi].
    \end{equation*}
    For every convergent sequence $t_\alpha\in[t_1,t_2]$, there exist, after passing to a further subsequence, a point
    \[
        y_1=\lim_{\alpha\searrow1} u_\alpha(x_\alpha^\prime+(\lambda_\alpha^{t_\alpha},0)) \in\mathcal{K}
    \]
    and a vector $\xi_1\in T_{y_1}\mathcal{K}$ such that
    \[
        |\xi_1|=\mu^{1-\lim_{\alpha\searrow1}t_\alpha} \sqrt{\frac{4E(w)}{\pi}}
    \]
    and
    \begin{equation}\label{prop: convergence 1 eq 3}
        \frac{\lambda_\alpha^{t_\alpha}}{\sqrt{\alpha-1}} \frac{\partial\widehat{u}_\alpha}{\partial r^\prime} (\lambda_\alpha^{t_\alpha},\theta^\prime) \longrightarrow\xi_1 \quad\text{uniformly for }\theta^\prime\in[0,2\pi].
    \end{equation}
    \item If $d_\alpha/\lambda_\alpha\to\infty$ and $s_0<t_1$, then
    \begin{equation*}
        \frac{\lambda_\alpha^t}{\sqrt{\alpha-1}} \left|\frac{\partial u_\alpha}{\partial r} (\lambda_\alpha^t,\theta)\right| \longrightarrow\mu^{1-t}\sqrt{\frac{2E(\psi)}{\pi}} \quad\text{uniformly on }[t_1,t_2]\times[0,2\pi],
    \end{equation*}
    and
    \begin{equation*}
        \frac{1}{\sqrt{\alpha-1}} \left|\frac{\partial u_\alpha}{\partial\theta} (\lambda_\alpha^t,\theta)\right| \longrightarrow0 \quad\text{uniformly on }[t_1,t_2]\times[0,2\pi].
    \end{equation*}
    For every convergent sequence $t_\alpha\in[t_1,t_2]$, there exist, after passing to a further subsequence, a point
    \[
        y_2=\lim_{\alpha\searrow1} u_\alpha(x_\alpha+(\lambda_\alpha^{t_\alpha},0))\in N
    \]
    and a vector $\xi_2\in T_{y_2}N$ such that
    \[
        |\xi_2|=\mu^{1-\lim_{\alpha\searrow1}t_\alpha} \sqrt{\frac{2E(\psi)}{\pi}}
    \]
    and
    \begin{equation}\label{prop: convergence 1 eq 6}
        \frac{\lambda_\alpha^{t_\alpha}}{\sqrt{\alpha-1}} \frac{\partial u_\alpha}{\partial r} (\lambda_\alpha^{t_\alpha},\theta) \longrightarrow\xi_2 \quad\text{uniformly for }\theta\in[0,2\pi].
    \end{equation}
\end{enumerate}
\end{prop}
\begin{proof}
Fix a convergent sequence $t_\alpha\in[t_1,t_2]$ and set $r_\alpha=\lambda_\alpha^{t_\alpha}$. The semicircle in case~(1) lies in $\mathcal{C}_2$ or $\mathcal{D}_2$, and the circle in case~(2) lies in $\mathcal{D}_4$, for all sufficiently small $\alpha-1$. In either case, \eqref{eq:bounded annulas 0} gives vanishing energy on a fixed enlargement of the circle or semicircle at radius $r_\alpha$. In the first case, $d_\alpha=o(r_\alpha)$, so this also holds with center $x_\alpha'$. The rescaled small-energy estimates on a finite covering by disks and half-disks give vanishing oscillation on the circle or semicircle. After passing to a subsequence, we may assume that $u_\alpha$ converges at $\theta'=0$ in the first case and at $\theta=0$ in the second case. Since the oscillation tends to zero, $u_\alpha$ converges uniformly on the semicircle or circle to $y_1$ or $y_2$, respectively. Moreover, $y_1\in\mathcal{K}$ since $u_\alpha$ maps both endpoints of the semicircle into $\mathcal{K}$.

By the scale and center comparisons in Subsection~\ref{section 2.1}, $\ell_\alpha/\lambda_\alpha$ is bounded above and below by positive constants and $|x_\alpha-z_\alpha|=O(\lambda_\alpha)$. Write $r_\alpha=\ell_\alpha^{\tau_\alpha}$, where $\tau_\alpha=t_\alpha\log\lambda_\alpha/\log\ell_\alpha=t_\alpha+O(1/|\log\lambda_\alpha|)$. Thus $\tau_\alpha$ lies in a slightly larger compact interval satisfying the same strict inequalities as $[t_1,t_2]$. Moreover, $|x_\alpha-z_\alpha|/r_\alpha=O(\lambda_\alpha^{1-t_2})$, and the same estimate holds for the projections of the two centers onto the flat boundary. By \cite[Proposition~4.6]{JostLiuZhu2022}, subtracting the value of the rescaled map at $(1,0)$ and dividing by $\sqrt{\alpha-1}$ gives convergence in $C^1$ on each fixed annulus $\{b^{-1}\leq|x|\leq b\}$, $b>1$, to $\xi_i\log|x|$. Here $i=1$ for the reflected map and $i=2$ for the interior map. A translation tending to zero in these coordinates preserves the $C^1$ limit after recentering at angle zero. Differentiation on $|x|=1$ gives the radial vector $\xi_i$ and a zero angular derivative. This proves \eqref{prop: convergence 1 eq 3} and \eqref{prop: convergence 1 eq 6}. A subsequence argument on the compact interval of exponents gives the uniform scalar estimates, with the limits of the norms of the normalized radial derivatives given in \cite[Corollary~4.7]{JostLiuZhu2022}.

\end{proof}

For $0<t_1<t_2<1$, define curves from $[\lambda_\alpha^{t_2},\lambda_\alpha^{t_1}]$ into $\mathbb{R}^K$ by taking Euclidean averages in the polar coordinates of Proposition~\ref{prop: convergence 1}.
\begin{itemize}
    \item If $d_\alpha/\lambda_\alpha^{t_2}\to0$, take the reflected average
    \[
        \gamma_\alpha^1(r')=\frac{1}{2\pi}\int_0^{2\pi}\widehat{u}_\alpha(r',\theta')\,d\theta'.
    \]
    \item If $d_\alpha/\lambda_\alpha^{t_1}\to\infty$, take the interior average
    \[
        \gamma_\alpha^2(r)=\frac{1}{2\pi}\int_0^{2\pi}u_\alpha(r,\theta)\,d\theta .
    \]
\end{itemize}
We denote the traced curves by $\Gamma_\alpha^i$ and their limits by $\Gamma^i$ when these exist. Length and index are taken with the parametrization, including repeated traversals.

Fix a compact interval $[t_1,t_2]$ as in either case of Proposition~\ref{prop: convergence 1}. When $\nu>1$, averaging \eqref{prop: convergence 1 eq 3} or \eqref{prop: convergence 1 eq 6} over the unit circle, we see that the corresponding normalized speed is bounded away from zero uniformly for $t\in[t_1,t_2]$. Thus for $\alpha$ sufficiently close to $1$ we may use Euclidean arc length $s$ along the average, increasing with the radius. On $[t_1,t_2]$ we set $s=0$ at $\lambda_\alpha^{t_2}$. On overlapping intervals we use signed arc length from a common reference radius. Write the radius at arc length $s$ as $r'_\alpha(s)=\lambda_\alpha^{t_\alpha(s)}$ or $r_\alpha(s)=\lambda_\alpha^{t_\alpha(s)}$.

\begin{prop}\label{prop: convergence 2}
Let $\nu>1$ and let $[t_1,t_2]$ be as in Proposition~\ref{prop: convergence 1}. Set $i=1$ in case~(1) and $i=2$ in case~(2). After passing to a subsequence, we have the following conclusions.
\begin{enumerate}
    \item In the Euclidean arc-length parameter $s$,
    \[
        \gamma_\alpha^i(s)\longrightarrow\gamma^i(s)\quad\text{in }C^1(I,\mathbb{R}^K)
    \]
    for every compact interval $I$ contained in the arc-length domains of $\gamma_\alpha^i$ for all $\alpha$ sufficiently close to $1$.
    \item The limit is a unit-speed intrinsic geodesic of $\mathcal{K}$ if $i=1$ and a unit-speed geodesic in $N$ if $i=2$. In particular,
    \[
        \nabla^{\mathcal{K}}_{\dot{\gamma}^1}\dot{\gamma}^1=0, \qquad \nabla^N_{\dot{\gamma}^2}\dot{\gamma}^2=0.
    \]
\end{enumerate}
\end{prop}
\begin{proof}
We first take the circular averages about $z_\alpha$ in the interior case and about the projection of $z_\alpha$ onto the flat boundary in the boundary case. By \cite[Lemma~4.8]{JostLiuZhu2022}, their Euclidean curvature is uniformly bounded on a slightly larger compact interval containing $[t_1,t_2]$ in its interior and satisfying the same conditions. Their images are bounded in $\mathbb{R}^K$, so their unit-speed parametrizations have a $C^1$ convergent subsequence on compact arc-length intervals.

We prove (1) by comparing these averages with $\gamma_\alpha^2$ in the interior case and $\gamma_\alpha^1$ in the boundary case. Write $\bar{\gamma}_\alpha$ for the preceding average and $\gamma_\alpha$ for the average about $x_\alpha$ or $x_\alpha^\prime$ at the same radius $r$, using $r'$ on a half-annulus. The $C^1$ annular convergence in the proof of Proposition~\ref{prop: convergence 1} and the $o(r)$ displacement of the centers give
\[
    \sup_{t\in[t_1,t_2]} \left(|\gamma_\alpha(r)-\bar{\gamma}_\alpha(r)| +\frac{r}{\sqrt{\alpha-1}} |\partial_r\gamma_\alpha(r)-\partial_r\bar{\gamma}_\alpha(r)|\right) \longrightarrow0,\qquad r=\lambda_\alpha^t.
\]
Indeed, along any convergent sequence of exponents the two normalized gradients are evaluated on circles differing by a translation tending to zero in the fixed annulus. The normalized speeds are bounded away from zero. Hence the two unit tangents at equal radii differ by $o(1)$, and the corresponding arc lengths, with the same origin, satisfy $d\bar{s}/ds=1+o(1)$ uniformly. On bounded $s$-intervals, $\bar{s}-s=o(1)$ as well. Taking the larger interval of exponents with the same arc-length origin allows us to compare the two parametrizations up to the endpoints. The curvature bound for $\bar{\gamma}_\alpha$ thus transfers its $C^1$ convergence to $\gamma_\alpha$.

To prove (2), consider first the boundary half-annulus. The limiting curve $\gamma^1$ lies in $\mathcal{K}$ since the oscillation of $\widehat{u}_\alpha$ on each circle tends to zero and $u_\alpha$ maps both endpoints of each semicircle into $\mathcal{K}$. We now compare the reflected maps with their averages. The definition of arc length gives
\[
    \frac{ds}{dr^\prime} =\left|\frac{d\gamma_\alpha^1}{dr^\prime}\right| =\frac{1}{2\pi} \left|\int_0^{2\pi} \frac{\partial\widehat{u}_\alpha}{\partial r^\prime} \,d\theta^\prime\right|.
\]
The convergence of the normalized radial derivatives in \eqref{prop: convergence 1 eq 3} implies, uniformly for $t\in[t_1,t_2]$, that
\begin{equation}\label{eq:neck-radial-derivative}
    \max_{\theta^\prime\in[0,2\pi]} \frac{\lambda_\alpha^t}{\sqrt{\alpha-1}} \left| \frac{\partial\widehat{u}_\alpha}{\partial r^\prime} (\lambda_\alpha^t,\theta^\prime) -\frac{d\gamma_\alpha^1}{dr^\prime}(\lambda_\alpha^t) \right|\longrightarrow0.
\end{equation}
Indeed, a sequence of exponents and angles at which uniform convergence failed would, after passing to a subsequence, contradict the limit in \eqref{prop: convergence 1 eq 3}, which is independent of angle. The angular estimate in Proposition~\ref{prop: convergence 1} gives
\begin{equation}\label{eq:neck-angular-derivative}
    \sup_{t\in[t_1,t_2],\,\theta^\prime\in[0,2\pi]} \frac{|\partial_{\theta^\prime}\widehat{u}_\alpha (\lambda_\alpha^t,\theta^\prime)|} {\sqrt{\alpha-1}}\longrightarrow0.
\end{equation}
Since $|\xi_1|>0$, averaging \eqref{prop: convergence 1 eq 3} in $\theta'$ and using \eqref{prop: convergence 1 eq 1}, we obtain
\begin{equation}\label{coro: neck convergence eq 1}
    \left\| \frac{r'_\alpha(s)}{\sqrt{\alpha-1}}\frac{ds}{dr^\prime} -\mu^{1-t_\alpha(s)}\sqrt{\frac{4E(w)}{\pi}} \right\|_{C^0([0,l])}\longrightarrow0.
\end{equation}
Here $[0,l]$ is a fixed arc-length interval such that $t_\alpha(s)\in[t_1,t_2]$ for all $s\in[0,l]$ and all $\alpha$ sufficiently close to $1$, where $r'_\alpha(s)=\lambda_\alpha^{t_\alpha(s)}$. By \eqref{coro: neck convergence eq 1}, the normalized speed is bounded above and below by positive constants. Dividing the expression in \eqref{eq:neck-radial-derivative} by $r'|d\gamma_\alpha^1/dr'|/\sqrt{\alpha-1}$ yields
\begin{equation}\label{eq:neck-arclength-derivative}
    \max_{s,\theta^\prime} \left|\partial_s\widehat{u}_\alpha -\frac{d\gamma_\alpha^1}{ds}\right|\longrightarrow0.
\end{equation}
Combining \eqref{eq:neck-angular-derivative} and \eqref{eq:neck-arclength-derivative} with the $C^1$ convergence of $\gamma_\alpha^1$, we obtain $\widehat{u}_\alpha\to\gamma^1$ in $C^1([0,l]\times[0,2\pi])$.

In the original half-annulus, the identity $g=e^\varphi((dx^1)^2+(dx^2)^2)$ gives
\begin{align*}
    &(1+|\nabla_g u_\alpha|^2)^{\alpha-1}\\
    &\quad=(r^\prime)^{2-2\alpha} \left((r^\prime)^2+e^{-\varphi} \left((r^\prime)^2\left|\frac{ds}{dr^\prime}\right|^2 |\partial_su_\alpha|^2 +|\partial_{\theta^\prime}u_\alpha|^2\right) \right)^{\alpha-1}.
\end{align*}
The quantity in parentheses is bounded below by $c(\alpha-1)$ and above by $C$, because $|\partial_su_\alpha|\to1$ and the normalized speed has positive uniform upper and lower bounds. Raising this quantity to the power $\alpha-1$, we obtain uniform convergence to $1$. Since $(r^\prime)^{2-2\alpha} =(\lambda_\alpha^{2-2\alpha})^{t_\alpha(s)}$, we obtain
\begin{equation*}
    (1+|\nabla_g u_\alpha|^2)^{\alpha-1} \frac{r^\prime}{\sqrt{\alpha-1}}\frac{ds}{dr^\prime} \longrightarrow\mu\sqrt{\frac{4E(w)}{\pi}} \quad\text{uniformly on }[0,l]\times[0,\pi].
\end{equation*}
In particular, $(1+|\nabla_g u_\alpha|^2)^{\alpha-1}$ is uniformly bounded.

Let $V$ be a $C^1$ field along $\gamma^1$, tangent to $\mathcal{K}$ and compactly supported in $(0,l)$. For each $(s,\theta^\prime)$, first parallel transport $V(s)$ in $\mathcal{K}$ along its unique short geodesic from $\gamma^1(s)$ to $\Pi_{\mathcal{K}}(u_\alpha(s,\theta^\prime))$, and then parallel transport it in $N$ along the normal geodesic to $u_\alpha(s,\theta^\prime)$. Denote the resulting field by $V_\alpha$. The construction is made near the graph of $\gamma^1$, so it remains well-defined when the image of the curve intersects itself. It is linear in $V$, takes values in $u_\alpha^*TN$, and is tangent to $\mathcal{K}$ on the genuine boundary. Smooth dependence of parallel transport along short geodesics on their endpoints and the preceding $C^1$ convergence give
\[
    \nabla^N_sV_\alpha\longrightarrow\nabla^N_{\dot{\gamma}^1}V, \qquad |\nabla^N_{\theta^\prime}V_\alpha| \le C|\partial_{\theta^\prime}u_\alpha|\,|V|.
\]
The fields vanish near both semicircular ends of the half-annulus and hence extend by zero to admissible $C^1$ variation fields. Write $W_\alpha=(1+|\nabla_g u_\alpha|^2)^{\alpha-1}$. In polar coordinates the conformal factors in the gradient pairing and area element cancel. Changing from $r'$ to $s$ in the first variation and dividing by $\sqrt{\alpha-1}$ gives
\[
    0=\int_0^l\!\int_0^\pi W_\alpha\! \left(\frac{r'}{\sqrt{\alpha-1}}\frac{ds}{dr'} \big\langle\partial_s u_\alpha,\nabla^N_s V_\alpha\big\rangle +\frac{\big\langle\partial_{\theta'}u_\alpha,\nabla^N_{\theta'}V_\alpha\big\rangle} {\sqrt{\alpha-1}\, r'\,ds/dr'}\right)d\theta'\,ds .
\]
The absolute value of the angular contribution is bounded by
\[
    C\sup_{[0,l]\times[0,\pi]} \frac{|\partial_{\theta^\prime}u_\alpha|^2}{\alpha-1},
\]
which tends to zero. The radial contribution converges to
\[
    \pi\mu\sqrt{\frac{4E(w)}{\pi}} \int_0^l\left\langle \dot{\gamma}^1, \nabla^N_{\dot{\gamma}^1}V\right\rangle\,ds=0.
\]
Pairing with $\dot{\gamma}^1\in T\mathcal{K}$ retains only $\nabla^{\mathcal{K}}_{\dot{\gamma}^1}V$. Thus the last identity is the weak intrinsic geodesic equation on $\mathcal{K}$. In local coordinates the equation implies that the $C^1$ curve is smooth and satisfies $\nabla^{\mathcal{K}}_{\dot{\gamma}^1}\dot{\gamma}^1=0$. By Lemma~\ref{lem:geodesic in K} and the Gauss formula, its covariant acceleration in $N$ is $\nabla^N_{\dot{\gamma}^1}\dot{\gamma}^1=\tfrac{1}{2}\mathrm{Hess}(\sigma)(\dot{\gamma}^1,\dot{\gamma}^1)$.

In the second case, the circular averages converge to a unit-speed curve $\gamma^2$ in $N$, since the oscillation of $u_\alpha$ on each circle tends to zero and $u_\alpha$ takes values in the closed submanifold $N\subset\mathbb{R}^K$. By \eqref{prop: convergence 1 eq 6}, the limiting normalized radial vector is constant around each circle. Averaging in $\theta$ and using the angular estimate gives, uniformly for $t\in[t_1,t_2]$, $\theta\in[0,2\pi]$ and $r=\lambda_\alpha^t$,
\begin{align*}
    \frac{r}{\sqrt{\alpha-1}} \left|\partial_r u_\alpha-\frac{d\gamma_\alpha^2}{dr}\right| +\frac{|\partial_\theta u_\alpha|}{\sqrt{\alpha-1}}&=o(1),\\
    \frac{r}{\sqrt{\alpha-1}}\frac{ds}{dr} &=\mu^{1-t}\sqrt{\frac{2E(\psi)}{\pi}}+o(1).
\end{align*}
Dividing by the normalized speed gives $\partial_s u_\alpha-d\gamma_\alpha^2/ds=o(1)$. As in the half-annulus, $r^2(1+|\nabla_gu_\alpha|^2)$ lies between $c(\alpha-1)$ and $C$, so $(1+|\nabla_gu_\alpha|^2)^{\alpha-1}=\mu^t(1+o(1))$. For each $C^1$ field $V$ along $\gamma^2$, tangent to $N$ and compactly supported in $(0,l)$, parallel transport in $N$ and the first variation on the full annulus give
\[
    2\pi\mu\sqrt{\frac{2E(\psi)}{\pi}}\int_0^l\left\langle\dot{\gamma}^2,\nabla^N_{\dot{\gamma}^2}V\right\rangle\,ds=0.
\]
Taking $V$ to be a compactly supported smooth function times each vector of a parallel orthonormal frame along $\gamma^2$, we see that the components of $\dot{\gamma}^2$ in this frame have zero distributional derivative. Hence $\gamma^2$ is smooth and $\nabla^N_{\dot{\gamma}^2}\dot{\gamma}^2=0$.
\end{proof}

\begin{coro}\label{coro: neck convergence}
Under the hypotheses of Proposition~\ref{prop: convergence 2}, let $[0,l]$ be a fixed arc-length interval corresponding to $t_\alpha(s)\in[t_1,t_2]$ for all sufficiently small $\alpha-1$. Along the subsequence of that proposition, $u_\alpha(r^\prime_\alpha(s),\theta^\prime)$ converges in $C^1$ on $[0,l]\times[0,\pi]$ in the first case, and $u_\alpha(r_\alpha(s),\theta)$ converges in $C^1$ on $[0,l]\times[0,2\pi]$ in the second. In the first case, the limit is $\gamma^1$ and the normalized speed satisfies \eqref{coro: neck convergence eq 1}. In the second case, the limit is $\gamma^2$ and
\begin{equation*}
    \left\| \frac{r_\alpha(s)}{\sqrt{\alpha-1}}\frac{ds}{dr} -\mu^{1-t_\alpha(s)}\sqrt{\frac{2E(\psi)}{\pi}} \right\|_{C^0([0,l])}\longrightarrow0.
\end{equation*}
The angular derivatives divided by $\sqrt{\alpha-1}$ tend to zero uniformly on these rectangles. The products of $(1+|\nabla_g u_\alpha|^2)^{\alpha-1}$ and the corresponding normalized speeds converge uniformly to $\mu\sqrt{4E(w)/\pi}$ in the first case and to $\mu\sqrt{2E(\psi)/\pi}$ in the second case.
\end{coro}
\begin{proof}
The convergence for fixed $[t_1,t_2]$ follows from the two cases in the proof of Proposition~\ref{prop: convergence 2}. To compare the parametrizations on overlapping intervals, fix $t_*$ in the interior of the corresponding range of $t$ and measure signed arc length $s$ from $\lambda_\alpha^{t_*}$. Taking $r=\lambda_\alpha^\tau$, with $r'$ in the first case, gives
\[
    s(\lambda_\alpha^t)=\sqrt{\alpha-1}\,|\log\lambda_\alpha| \int_t^{t_*}\left.\frac{r}{\sqrt{\alpha-1}}\frac{ds}{dr}\right|_{r=\lambda_\alpha^\tau}\,d\tau .
\]
If $1<\nu<\infty$, then $\sqrt{\alpha-1}|\log\lambda_\alpha|\to\log\nu$ and $\mu=1$. On each compact subinterval of the range of $t$, $s(\lambda_\alpha^t)$ converges uniformly to $(t_*-t)\log\nu$ times $\sqrt{4E(w)/\pi}$ or $\sqrt{2E(\psi)/\pi}$, respectively. Its limiting slope is nonzero, so every compact interval in the open limiting arc is eventually covered by the image of a compact interval containing $t_*$. If $\nu=\infty$, the absolute value of the derivative of $t\mapsto s(\lambda_\alpha^t)$ is bounded below on each such interval by a positive multiple of $\sqrt{\alpha-1}|\log\lambda_\alpha|\to\infty$. Hence any fixed bounded signed arc-length interval is eventually covered by a fixed interval of exponents with $t_*$ in its interior. A diagonal subsequence gives the convergence on all these compact intervals.
\end{proof}

%%%%%%%%%%%%%%%%%%%%%%%%%%%%%%%%%%%%%%%%%%%%%%%%%%%%
\vskip0.5cm
\section{Second variation and proof of Theorem~\ref{Main Theorem 1}}\label{section 2.2}
%%%%%%%%%%%%%%%%%%%%%%%%%%%%%%%%%%%%%%%%%%%%%%%%%%%%
In this section, we derive the second variation formula for $E_\alpha$ under the free boundary condition and prove the one-bubble index estimate in Subsection~\ref{subsec:one-bubble-index}. We extend the estimate to complete bubble trees in Subsection~\ref{subsec:finite-tree}, estimate the bubble scales of global minimizers in Subsection~\ref{subsec:minimizing-scale-control}, and complete the proof of Theorem~\ref{Main Theorem 1}.

%%%%%%%%%%%%%%%%%%%%%%%%%%%%%%%%%%%%%%%%%%%%%%%%%%%%
\subsection{Lower semicontinuity of the Morse index in the one-bubble case}\label{subsec:one-bubble-index}

In this subsection, we prove Theorem~\ref{thm:morse semi}, which bounds $\liminf_{\alpha\searrow1}\mathcal{I}(u_\alpha)$ from below by the sum of the indices of the base map, the bubble, and the limiting neck geodesics in the one-bubble setting of Subsection~\ref{section 2.1}. Lower semicontinuity for the component indices of $\alpha$-harmonic maps from the $2$-sphere was proved in \cite{Moore-Ream-MathZ}. For variation fields transported from a compact segment of the limiting geodesic in $\mathcal{K}$, the rescaled Hessian of $E_\alpha$ converges to a positive multiple of the intrinsic index form in $\mathcal{K}$.

Throughout the proof, we use the geometric second fundamental forms
\[
    A^N(X,Y)=\nabla_X^{\mathbb{R}^K}Y-\nabla_X^NY, \qquad A^{\mathcal{K}}(X,Y)=\nabla_X^NY-\nabla_X^{\mathcal{K}}Y,
\]
where $X,Y$ are tangent to $N$ in the first identity and to $\mathcal{K}$ in the second. Our curvature convention is
\[
    R(X,Y,Z,W) =\left\langle \left(\nabla_X^N\nabla_Y^N- \nabla_Y^N\nabla_X^N-\nabla_{[X,Y]}^N\right)W,Z\right\rangle,
\]
so that $R(X,Y,X,Y)>0$ for linearly independent tangent vectors on a round sphere. We write $\nabla$ for the pullback connection induced by $\nabla^N$.

In taking variations of the map, we fix $\alpha$, the metrics $g$ and $h$, and the supporting submanifold $\mathcal{K}$. Along the genuine boundary the map may move in $\mathcal{K}$. On the local half-disk we prescribe the trace of the map on the artificial boundary $\partial^+D^+$. The space of variation fields is
\[
    \mathcal{T}_{u_\alpha} :=\left\{V\in W^{1,2\alpha}(D^+,u_\alpha^*TN):
    \begin{array}{l}
        \operatorname{Tr}V(x)\in T_{u_\alpha(x)}\mathcal{K} \text{ for a.e. }x\in\partial^0D^+,\\
        \operatorname{Tr}V=0\text{ on }\partial^+D^+
    \end{array}\right\}.
\]
We first use smooth fields supported away from $\partial^+D^+$ and then pass to this Sobolev space by density. In the global problem on $M$ there is no artificial boundary, and only the tangency condition on $\partial M$ is imposed.

Every smooth field tangent to $\mathcal{K}$ along the free boundary and supported away from the artificial boundary in the local problem is realized by an admissible variation. Choose a smooth auxiliary metric on $N$ equal to $(h+\sigma^*h)/2$ in a smaller tubular neighborhood of $\mathcal{K}$. There the reflection $\sigma$ is an isometry. Its fixed point set $\mathcal{K}$ is totally geodesic for this auxiliary metric, by uniqueness of geodesics with a given initial velocity. The exponential map for this auxiliary metric therefore realizes the variation, and fixes every point where the field vanishes. The energy, connections and curvature in the following calculation are still those of the original metric $h$.

Let $F_t$ be a smooth admissible variation of $F_0=u_\alpha$, with $V=\partial_tF_t|_{t=0}$. The first variation is
\[
    \left.\frac{d}{dt}E_\alpha(F_t)\right|_{t=0} =\alpha\int_{D^+} \left(1+\left\vert \nabla_g u_\alpha\right\vert^2\right)^{\alpha-1} \left\langle \nabla u_\alpha,\nabla V\right\rangle\,dx.
\]
For a critical map the interior equation is $\operatorname{tr}_g\nabla((1+|\nabla_gu_\alpha|^2)^{\alpha-1}du_\alpha)=0$, and $du_\alpha(n_g)\perp T\mathcal{K}$ on the genuine boundary, where $n_g$ is the outward unit conormal. Put $Z=\nabla_t\partial_tF_t|_{t=0}$. Metric compatibility and the curvature commutation formula give
\begin{align*}
    \left.\partial_t|\nabla_g F_t|^2\right|_{t=0} &=2\left\langle du_\alpha,\nabla V\right\rangle_g,\\
    \left.\partial_t\left\langle dF_t,\nabla\partial_tF_t\right\rangle_g\right|_{t=0} &=|\nabla V|_g^2-R(du_\alpha,V,du_\alpha,V)_g +\left\langle du_\alpha,\nabla Z\right\rangle_g .
\end{align*}
Integrating $(1+|\nabla_g u_\alpha|^2)^{\alpha-1}\langle du_\alpha,\nabla Z\rangle_g$ by parts and using the Euler--Lagrange equation, we obtain only the boundary integral over $\partial^0D^+$. On $\partial^0D^+$ the component of $Z$ normal to $\mathcal{K}$ equals $A^{\mathcal{K}}(V,V)$ because $F_t(x)\in\mathcal{K}$. The tangential component of $Z$ is orthogonal to $du_\alpha(n_g)$. Since $g=e^\varphi((dx^1)^2+(dx^2)^2)$ and the outward unit conormal on $\partial^0D^+$ is $-e^{-\varphi/2}\partial_{x^2}$, polarization yields
\begin{align}
    \label{eq: second vari} \delta^2E_\alpha(u_\alpha)(V,W) &=\alpha\int_{D^+} \left(1+\left\vert \nabla_g u_\alpha\right\vert^2\right)^{\alpha-1} \bigl(\left\langle \nabla V,\nabla W\right\rangle -R(\nabla u_\alpha,V,\nabla u_\alpha,W)\bigr)\,dx \nonumber\\
    &\quad+2\alpha(\alpha-1)\int_{D^+} \left(1+\left\vert \nabla_g u_\alpha\right\vert^2\right)^{\alpha-2}e^{-\varphi} \left\langle \nabla u_\alpha,\nabla V\right\rangle \left\langle \nabla u_\alpha,\nabla W\right\rangle\,dx \nonumber\\
    &\quad-\alpha\int_{\partial^0D^+} \left(1+\left\vert \nabla_g u_\alpha\right\vert^2\right)^{\alpha-1} \left\langle A^{\mathcal{K}}(V,W), \frac{\partial u_\alpha}{\partial x^2}\right\rangle\,dx^1.
\end{align}
In the coordinate formulas for both variations, unmarked contractions over the domain use the flat metric. In particular, $R(\nabla u_\alpha,V,\nabla u_\alpha,W)=\sum_{i=1}^2R(u_{\alpha,x^i},V,u_{\alpha,x^i},W)$ in \eqref{eq: second vari}.

The Morse index $\mathcal{I}(u_\alpha)$ is the maximal dimension of a subspace of $\mathcal{T}_{u_\alpha}$ on which $\delta^2E_\alpha(u_\alpha)$ is negative definite. We use the same domain and boundary conditions for the Dirichlet index $\mathcal{I}(u_0)$ of the base map, with fields in $W^{1,2}$. The indices $\mathcal{I}(\phi)$ and $\mathcal{I}(\psi)$ are defined in the same way with $\alpha=1$ on the disk and the sphere, respectively, with boundary tangency along the entire boundary of the disk. Smooth admissible fields give the same indices. Indeed, in a smooth local frame adapted to $T\mathcal{K}$ on the genuine boundary, components with prescribed zero trace are approximated by odd reflection and mollification. For components with unrestricted trace use even reflection. At a corner straighten the two boundary arcs to coordinate axes and reflect across each axis with the corresponding parity, using a mollifier even in each coordinate. A partition of unity gives the approximation in $W^{1,2\alpha}$, also for $\alpha=1$. Each smooth field vanishing on the artificial boundary can in turn be cut off near that boundary, as in the proof of Theorem~\ref{thm:morse semi}. For each fixed smooth critical map the Hessian is continuous in $W^{1,2}$. The trace inequality bounds its boundary term by an arbitrarily small multiple of $\|\nabla V\|_2^2$ plus a constant times $\|V\|_2^2$. Thus the $W^{1,2}$ norm of an $L^2$-unit vector in any subspace on which the Hessian is negative definite is bounded by a constant depending only on the critical map, the metrics and $\alpha$. Compactness of $W^{1,2}\hookrightarrow L^2$ bounds the number of $L^2$-orthonormal vectors in every such subspace, proving finiteness.

We consider the Morse indices of the limiting geodesics in $N$ and $\mathcal{K}$ with fixed endpoints. For a unit-speed geodesic $\gamma^2:[0,l]\to N$, the admissible fields form the space
\begin{equation*}
    \mathcal{V}_0(\gamma^2) = \left\{ V \in \Gamma((\gamma^2)^*TN) \mid V(0) = 0, \ V(l) = 0 \right\}.
\end{equation*}
The \textit{index form} $I_{\gamma^2}$ is the Hessian at $\gamma^2$ of the curve energy $\tfrac{1}{2}\int_0^l|\dot{c}|^2\,ds$ for curves $c$ with fixed endpoints on the fixed parameter interval $[0,l]$. For $V,W\in\mathcal{V}_0(\gamma^2)$,
\begin{equation*}
    I_{\gamma^2}(V, W) = \int_0^l  \bigl(\left\langle \nabla_{\dot{\gamma}^2} V,\nabla_{\dot{\gamma}^2} W\right\rangle - R\left( \dot{\gamma}^2,V,\dot{\gamma}^2, W \right)\bigr)\,ds.
\end{equation*}
The Morse index of $\gamma^2$, denoted $\operatorname{Ind}(\gamma^2)$, is the maximal dimension of a linear subspace of $\mathcal{V}_0(\gamma^2)$ on which the index form $I_{\gamma^2}$ is negative definite.
% \begin{equation}
%     \operatorname{Ind}(\gamma^1) = \sup \left\{ \dim(S) \mid S \subset \mathcal{V}_0(\gamma^1), \ I_{\gamma^1}(V, V) < 0 \text{ for all } V \in S \setminus \{0\} \right\}.
% \end{equation}
For a unit-speed geodesic $\gamma^2$ of infinite length, $\operatorname{Ind}(\gamma^2)$ is the supremum of the fixed-endpoint indices of its compact subsegments.

% Let $\gamma^2$ be a geodesic lying entirely within the submanifold $\mathcal{K} \subset N$. Variations are constrained to be tangent to $\mathcal{K}$.

Let $\gamma^1:[0,l]\to\mathcal{K}$ be a unit-speed geodesic for the metric induced on $\mathcal{K}$. Its admissible variation fields are the sections
\begin{equation*}
    \mathcal{V}_0^{\mathcal{K}}(\gamma^1) = \left\{ V \in \Gamma((\gamma^1)^*TN) \mid V(s) \in T_{\gamma^1(s)}\mathcal{K}, \ V(0) = 0, \ V(l) = 0 \right\}.
\end{equation*}
For $V,W\in\mathcal{V}_0^{\mathcal{K}}(\gamma^1)$ the Gauss equation and the decomposition of $\nabla_{\dot{\gamma}^1}V$ into its tangential and normal components give the intrinsic index form
\begin{align}\label{eq:index form gamma1}
    I_{\gamma^1}(V, W) &= \int_0^l \bigl(\left\langle \nabla^{\mathcal{K}}_{\dot{\gamma}^1}V, \nabla^{\mathcal{K}}_{\dot{\gamma}^1}W\right\rangle - R^{\mathcal{K}}\left(\dot{\gamma}^1,V,\dot{\gamma}^1,W\right)\bigr)\,ds \nonumber\\
    &=\int_0^l \bigl(\left\langle \nabla_{\dot{\gamma}^1} V, \nabla_{\dot{\gamma}^1} W \right\rangle-R\left( \dot{\gamma}^1,V,\dot{\gamma}^1, W \right)\nonumber\\
    &\hspace{36mm} -\left\langle A^{\mathcal{K}}(V,W),A^{\mathcal{K}}(\dot{\gamma}^1,\dot{\gamma}^1)\right\rangle\bigr)\,ds,
\end{align}
where $R^{\mathcal{K}}$ is the curvature tensor of $\mathcal{K}$ with its induced metric. The Morse index of $\gamma^1$ as an intrinsic geodesic of $\mathcal{K}$, denoted by $\operatorname{Ind}_{\mathcal{K}}(\gamma^1)$, is the maximal dimension of a subspace of $\mathcal{V}_0^{\mathcal{K}}(\gamma^1)$ on which $I_{\gamma^1}$ is negative definite.
% \begin{equation}
%     \operatorname{Ind}_{\mathcal{K}}(\gamma^1) = \sup \left\{ \dim(S) \mid S \subset \mathcal{V}_0^{\mathcal{K}}(\gamma^1), \ I_{\gamma^1}(V, V) < 0 \text{ for all } V \in S \setminus \{0\} \right\}.
% \end{equation}
For $l<\infty$ both geodesic indices are finite by boundedness of curvature and compactness of $W^{1,2}_0((0,l))\hookrightarrow L^2((0,l))$ in a parallel frame for the respective tangent bundle. For a unit-speed geodesic $\gamma^1$ of infinite length in $\mathcal{K}$, $\operatorname{Ind}_{\mathcal{K}}(\gamma^1)$ is likewise the supremum over its compact subsegments.

\begin{theorem}\label{thm:morse semi}
Assume the one-bubble setting of Subsection~\ref{section 2.1}. Let $w$ be the nonconstant bubble, identified with the harmonic sphere $\psi$ or the free boundary harmonic disk $\phi$ by conformal compactification. Denote the parametrized limiting geodesics in $\mathcal{K}$ and $N$ by $\Gamma^1$ and $\Gamma^2$, respectively. After passing to a subsequence, we have the following conclusions.
\begin{enumerate}
    \item If $\nu=1$, the images of the base map and the bubble form a connected set, and
    \[
        \mathcal{I}(u_0)+\mathcal{I}(w) \leq\liminf_{\alpha\searrow1}\mathcal{I}(u_\alpha).
    \]
    \item Suppose $1<\nu<\infty$.
    \begin{itemize}
        \item If $d_\alpha/\lambda_\alpha\to a<\infty$, the base map and the disk bubble are joined by an intrinsic geodesic $\Gamma^1$ of $\mathcal{K}$ of length
        \[
            L(\Gamma^1)=\sqrt{\frac{4E(\phi)}{\pi}}\log\nu.
        \]
        \item If $d_\alpha/\lambda_\alpha\to\infty$, the base map and the sphere bubble are joined by the concatenation of an intrinsic geodesic $\Gamma^1$ of $\mathcal{K}$ and a geodesic $\Gamma^2$ in $N$, with
        \[
            L(\Gamma^1)=s_0\sqrt{\frac{4E(\psi)}{\pi}}\log\nu, \qquad L(\Gamma^2)=(1-s_0)\sqrt{\frac{2E(\psi)}{\pi}}\log\nu.
        \]
    \end{itemize}
    We omit segments of zero length. If both segments have positive length, they meet at a common endpoint in $\mathcal{K}$.
    \item Suppose $\nu=\infty$. For a disk bubble, $L(\Gamma^1)=\infty$. For a sphere bubble,
    \[
        L(\Gamma^1)=\infty\quad\text{if }0<s_0\leq1,\qquad L(\Gamma^2)=\infty\quad\text{if }0\leq s_0<1.
    \]
    These limiting geodesics have unit speed. For a sphere bubble, additional limiting pieces are not excluded on boundary half-annular neck regions with $t$-intervals shrinking to $0$ if $s_0=0$, or on interior annular neck regions with $t$-intervals shrinking to $1$ if $s_0=1$.
\end{enumerate}
In cases~(2) and~(3),
\[
    \mathcal{I}(u_0)+\mathcal{I}(w) +\operatorname{Ind}_{\mathcal{K}}(\Gamma^1)+\operatorname{Ind}(\Gamma^2) \leq\liminf_{\alpha\searrow1}\mathcal{I}(u_\alpha),
\]
where an absent geodesic contributes zero. On each finite segment we fix both endpoints, including the common endpoint of $\Gamma^1$ and $\Gamma^2$ when they are concatenated.
\end{theorem}

For $\alpha$-harmonic maps on closed surfaces, the argument in \cite[Lemma~2.7]{Li-Liu-Wang2017} uses an unstable segment of a limiting geodesic to construct a negative direction for the second variation of $E_\alpha$. In the following lemma, we compute the limit of the rescaled second variation on both annuli and half-annuli.
\begin{lemma}\label{lem: to thm morse semi}
Assume the one-bubble setting of Subsection~\ref{section 2.1} and $\nu>1$. Fix $0<t_1<t_2<1$ and a compact arc-length interval $[0,l]$ on which Corollary~\ref{coro: neck convergence} applies. Measure $s$ from radius $\lambda_\alpha^{t_2}$, increasing with the radius, and define $t_\alpha^l$ by $s(\lambda_\alpha^{t_\alpha^l})=l$. In cases~(1) and~(2) below, one can choose smooth admissible variation fields $V_\alpha$ along $u_\alpha$ depending linearly on $V$.
\begin{enumerate}
    \item\label{lem: to thm morse semi case 1} Suppose $d_\alpha/\lambda_\alpha\to a<\infty$, or $d_\alpha/\lambda_\alpha\to\infty$ and $t_2<s_0$. For $V,W\in C_c^\infty((0,l),(\gamma^1)^*T\mathcal{K})$, we have
    \[
        \operatorname{supp} V_\alpha\subset D^+_{\lambda_\alpha^{t_\alpha^l}}(x_\alpha') \backslash D^+_{\lambda_\alpha^{t_2}}(x_\alpha'),
    \]
    with $V_\alpha$ tangent to $\mathcal{K}$ on the genuine boundary and zero near both semicircular ends, and
    \begin{equation}\label{eq:to thm morse semi goal}
        \frac{\delta^2E_\alpha(u_\alpha)(V_\alpha,W_\alpha)} {\sqrt{\alpha-1}} \longrightarrow \pi\mu\sqrt{\frac{4E(w)}{\pi}}\,I_{\gamma^1}(V,W).
    \end{equation}
    \item\label{lem: to thm morse semi case 2} Suppose $d_\alpha/\lambda_\alpha\to\infty$ and $s_0<t_1$. For $V,W\in C_c^\infty((0,l),(\gamma^2)^*TN)$, the fields $V_\alpha,W_\alpha$ are compactly supported in
    \[
        D_{\lambda_\alpha^{t_\alpha^l}}(x_\alpha) \backslash D_{\lambda_\alpha^{t_2}}(x_\alpha),
    \]
    and
    \[
        \frac{\delta^2E_\alpha(u_\alpha)(V_\alpha,W_\alpha)} {\sqrt{\alpha-1}} \longrightarrow 2\pi\mu\sqrt{\frac{2E(\psi)}{\pi}}\,I_{\gamma^2}(V,W).
    \]
    \item Both limits are uniform for $V,W$ in bounded subsets of any fixed finite-dimensional space of the indicated fields. They also hold on any translated compact interval $[a,b]$ as in Subsection~\ref{subsec:annular-geodesics}, with supports between the radii corresponding to $s=a$ and $s=b$. For every finite-dimensional subspace on which the index form is negative definite, the corresponding fields span a space of the same dimension on which $\delta^2 E_\alpha(u_\alpha)$ is negative definite for all sufficiently small $\alpha-1$.
\end{enumerate}
\end{lemma}
\begin{proof}
We first prove part~(\ref{lem: to thm morse semi case 1}). For each $\alpha$ we use the arc length $s=s(r')$ of $\gamma_\alpha^1$ as a fixed coordinate on $\lambda_\alpha^{t_2}\leq r'\leq\lambda_\alpha^{t_\alpha^l}$, where $0\leq s\leq l$. For each $(s,\theta')\in[0,l]\times[0,\pi]$, parallel transport $V(s)$ within $\mathcal{K}$ along the unique short geodesic from $\gamma^1(s)$ to $\Pi_{\mathcal{K}}(u_\alpha(s,\theta'))$, and then within $N$ along the short normal geodesic from this projection to $u_\alpha(s,\theta')$. Denote the resulting field by $V_\alpha$, and use the same construction for $W_\alpha$. Corollary~\ref{coro: neck convergence} ensures that both short geodesics are well-defined for all sufficiently small $\alpha-1$. This construction is smooth, linear in the field, and preserves its pointwise norm. On $\theta'=0,\pi$, the normal geodesic is constant, so the resulting field is tangent to $\mathcal{K}$. Since $V,W$ vanish near $0,l$, the fields extend smoothly by zero outside the half-annulus.

For the calculation below, extend $A^{\mathcal{K}}$ smoothly to the normal tubular neighborhood in $N$ as follows. At a point $p$ in the tubular neighborhood, transport both arguments to $\Pi_{\mathcal{K}}(p)$ along the normal geodesic, project them onto $T_{\Pi_{\mathcal{K}}(p)}\mathcal{K}$, apply $A^{\mathcal{K}}$, and transport its value back to $p$. We keep the notation $A^{\mathcal{K}}$ for this extension. In particular, $A^{\mathcal{K}}(V_\alpha,W_\alpha)$ is a section of $u_\alpha^*TN$, and on the genuine boundary it is exactly the original second fundamental form applied to the boundary traces. Together with its zero extension outside the half-annulus this section is smooth, since the fields vanish near its semicircular ends.

Smooth dependence of geodesics and parallel transport, together with the chain rule, gives
\begin{align}
    |\nabla_sV_\alpha| &\le C\bigl(|\nabla_s^{\mathcal{K}}V| +(1+|u_{\alpha,s}|)|V|\bigr),\notag\\
    |\nabla_{\theta'}V_\alpha| &\le C|u_{\alpha,\theta'}|\,|V|, \label{eq:to thm morse semi 6}\\
    |\nabla_s(A^{\mathcal{K}}(V_\alpha,W_\alpha))| &\le C\bigl(|\nabla_s^{\mathcal{K}}V|\,|W| +|V|\,|\nabla_s^{\mathcal{K}}W| +(1+|u_{\alpha,s}|)|V|\,|W|\bigr),\notag\\
    |\nabla_{\theta'}(A^{\mathcal{K}}(V_\alpha,W_\alpha))| &\le C|u_{\alpha,\theta'}|\,|V|\,|W|. \label{eq:to thm morse semi 7}
\end{align}
The analogous estimates hold for $W_\alpha$. By the $C^1$ convergence in Corollary~\ref{coro: neck convergence}, these constructions also give, uniformly on the fixed rectangle,
\begin{align*}
    V_\alpha&\to V,& \nabla_sV_\alpha&\to\nabla_{\dot{\gamma}^1}V,\\
    A^{\mathcal{K}}(V_\alpha,W_\alpha)&\to A^{\mathcal{K}}(V,W),& \nabla_s(A^{\mathcal{K}}(V_\alpha,W_\alpha)) &\to\nabla_{\dot{\gamma}^1}(A^{\mathcal{K}}(V,W)).
\end{align*}

We next compute the boundary term in \eqref{eq: second vari}. The intrinsic Euler--Lagrange equation is
\[
    \operatorname{tr}_g\nabla\bigl( (1+|\nabla_gu_\alpha|^2)^{\alpha-1}du_\alpha\bigr)=0.
\]
Pairing the interior equation with $A^{\mathcal{K}}(V_\alpha,W_\alpha)$ and integrating by parts, we obtain
\begin{align}
    &-\int_{\partial^0D^+} (1+|\nabla_gu_\alpha|^2)^{\alpha-1} \left\langle A^{\mathcal{K}}(V_\alpha,W_\alpha),u_{\alpha,x^2}\right\rangle\,dx^1 \notag\\
    &\qquad=\int_{D^+} (1+|\nabla_gu_\alpha|^2)^{\alpha-1} \sum_{i=1}^2 \left\langle \nabla_i(A^{\mathcal{K}}(V_\alpha,W_\alpha)),u_{\alpha,x^i}\right\rangle \,dx. \label{eq:to thm morse semi 1}
\end{align}
Here $A^{\mathcal{K}}(V_\alpha,W_\alpha)$ is normal to $\mathcal{K}$ on $\partial^0D^+$. There is no boundary term on the two semicircles since $V_\alpha$ and $W_\alpha$ vanish near them.

Use polar coordinates about $x_\alpha'$ and write the Hessian as
\begin{equation*}
    \delta^2E_\alpha(u_\alpha)(V_\alpha,W_\alpha) =\mathbf{I}_{r'}+\mathbf{I}_{\theta'}+\mathbf{II},
\end{equation*}
where $\mathbf{I}_{r'}$ and $\mathbf{I}_{\theta'}$ contain, respectively, the radial and angular parts of the first volume integral of \eqref{eq: second vari} and of $\alpha$ times the right-hand side of \eqref{eq:to thm morse semi 1}. The term $\mathbf{II}$ is the additional volume integral with coefficient $2\alpha(\alpha-1)$. Changing variables from $r'$ to $s$ gives
\begin{align*}
    \frac{\mathbf{I}_{r'}}{\sqrt{\alpha-1}} =\alpha\int_0^l\int_0^\pi &(1+|\nabla_gu_\alpha|^2)^{\alpha-1} \frac{r'}{\sqrt{\alpha-1}}\frac{ds}{dr'}\notag\\
    {}\cdot\bigl(&\left\langle \nabla_sV_\alpha,\nabla_sW_\alpha\right\rangle -R(u_{\alpha,s},V_\alpha,u_{\alpha,s},W_\alpha)\notag\\
    &+\left\langle \nabla_s(A^{\mathcal{K}}(V_\alpha,W_\alpha)), u_{\alpha,s}\right\rangle\bigr)\,d\theta'\,ds.
\end{align*}
By Corollary~\ref{coro: neck convergence}, $(1+|\nabla_g u_\alpha|^2)^{\alpha-1}(r'/\sqrt{\alpha-1})\,ds/dr'$ converges uniformly to $\mu\sqrt{4E(w)/\pi}$. Hence
\begin{align}\label{eq:to thm morse semi 11}
    \frac{\mathbf{I}_{r'}}{\sqrt{\alpha-1}} \longrightarrow\pi\mu\sqrt{\frac{4E(w)}{\pi}} \int_0^l\bigl(&\left\langle \nabla_{\dot{\gamma}^1}V, \nabla_{\dot{\gamma}^1}W\right\rangle -R(\dot{\gamma}^1,V,\dot{\gamma}^1,W)\notag\\
    &+\left\langle \nabla_{\dot{\gamma}^1}(A^{\mathcal{K}}(V,W)), \dot{\gamma}^1\right\rangle\bigr)\,ds =\pi\mu\sqrt{\frac{4E(w)}{\pi}}I_{\gamma^1}(V,W).
\end{align}
Indeed, $\left\langle A^{\mathcal{K}}(V,W),\dot{\gamma}^1\right\rangle=0$ and $\nabla_{\dot{\gamma}^1}\dot{\gamma}^1 =A^{\mathcal{K}}(\dot{\gamma}^1,\dot{\gamma}^1)$ imply
\[
    \left\langle \nabla_{\dot{\gamma}^1}(A^{\mathcal{K}}(V,W)),\dot{\gamma}^1\right\rangle =-\left\langle A^{\mathcal{K}}(V,W), A^{\mathcal{K}}(\dot{\gamma}^1,\dot{\gamma}^1)\right\rangle,
\]
and the last equality follows from \eqref{eq:index form gamma1}.

For the angular part, \eqref{eq:to thm morse semi 6} and \eqref{eq:to thm morse semi 7} bound the absolute value of the quadratic expression in the angular derivatives by $C|u_{\alpha,\theta'}|^2\|V\|_{C^1}\|W\|_{C^1}$. Since
\[
    \frac{dr'}{r'} =\frac{ds}{\sqrt{\alpha-1} \bigl((r'/\sqrt{\alpha-1})(ds/dr')\bigr)},
\]
and the weight and normalized speed are uniformly bounded above, with the latter bounded away from zero, we obtain
\begin{equation}\label{eq:to thm morse semi 9}
    \frac{|\mathbf{I}_{\theta'}|}{\sqrt{\alpha-1}} \le C\|V\|_{C^1}\|W\|_{C^1} \int_0^l\int_0^\pi \frac{|u_{\alpha,\theta'}|^2}{\alpha-1}\,d\theta'\,ds \longrightarrow0.
\end{equation}
Here and below the norms are taken on $[0,l]$. The last limit follows from the uniform angular derivative estimate in Corollary~\ref{coro: neck convergence}.

The same change of variables and the derivative estimates give
\[
    \int_{D^+}(1+|\nabla_gu_\alpha|^2)^{\alpha-1} |\nabla_gV_\alpha|^2\,dV_g \le C\sqrt{\alpha-1}\,\|V\|_{C^1}^2,
\]
and similarly for $W_\alpha$. In fact, the radial contribution is bounded by $C\sqrt{\alpha-1}$ times the squared norm, and the angular contribution is bounded by the right-hand side of \eqref{eq:to thm morse semi 9} times $\sqrt{\alpha-1}$ with $W=V$. Cauchy--Schwarz and the pointwise inequality
\[
    (1+|\nabla_gu_\alpha|^2)^{\alpha-2} |\nabla_gu_\alpha|^2 \le (1+|\nabla_gu_\alpha|^2)^{\alpha-1}
\]
therefore imply
\begin{equation}\label{eq:to thm morse semi 10}
    |\mathbf{II}| \le C(\alpha-1)^{3/2}\|V\|_{C^1}\|W\|_{C^1}.
\end{equation}
Combining \eqref{eq:to thm morse semi 11}, \eqref{eq:to thm morse semi 9}, and \eqref{eq:to thm morse semi 10} proves \eqref{eq:to thm morse semi goal}.

For part~(\ref{lem: to thm morse semi case 2}), transport fields along the unique short geodesic in $N$ from $\gamma^2(s)$ to $u_\alpha(s,\theta)$. There is no genuine boundary, so the term involving $A^{\mathcal{K}}$ is absent. As in the proof of Proposition~\ref{prop: convergence 2},
\[
    (1+|\nabla_g u_\alpha|^2)^{\alpha-1}\frac{r}{\sqrt{\alpha-1}}\frac{ds}{dr}\longrightarrow\mu\sqrt{\frac{2E(\psi)}{\pi}}
\]
uniformly on $[0,l]\times[0,2\pi]$. Integration in $\theta$ gives the factor $2\pi$ in (2). The estimates \eqref{eq:to thm morse semi 9} and \eqref{eq:to thm morse semi 10} for the angular term and $\mathbf{II}$ hold with $0\leq\theta\leq2\pi$.

For (3), the change of variable $s\mapsto s-a$ reduces $[a,b]$ to $[0,b-a]$, with the two radii now determined by $s=a$ and $s=b$. Applying the preceding estimates to each pair of basis fields in a fixed finite-dimensional space, we obtain entrywise convergence of the matrices. Hence the bilinear forms converge uniformly on bounded subsets of this space. If the limiting matrix is negative definite, the matrix of the rescaled Hessian on the transported basis is negative definite for all sufficiently small $\alpha-1$. The transport is injective because it preserves pointwise norms.

Finally, the fixed-endpoint index of a finite geodesic segment can be realized by compactly supported smooth fields. Use a frame parallel in $\mathcal{K}$ along $\gamma^1$ or in $N$ along $\gamma^2$, and the density of $C_c^\infty((0,l))$ in $W^{1,2}_0((0,l))$ to approximate a basis of any finite-dimensional negative space. Continuity of the index form in $W^{1,2}$ preserves strict negativity of its matrix. For a geodesic of infinite length, we apply the preceding argument on each fixed compact segment before taking the supremum of the indices of these segments. This proves the last assertion.
\end{proof}

\begin{proof}[\textbf{Proof of Theorem~\ref{thm:morse semi}}]
Choose a subsequence along which $\mathcal{I}(u_\alpha)$ converges to $\liminf_{\alpha\searrow1}\mathcal{I}(u_\alpha)$. All subsequent subsequences are taken from this one. We first consider the contributions of the base map and the bubble for all $\nu\geq1$.

Recall that $u_\alpha\to u_0$ smoothly away from $0$. The rescaled maps $v_\alpha$ converge in $C^1$ on compact subsets of the plane or half-plane to $w$. In the disk-bubble case we use the center $p_\alpha=x_\alpha'$ to fix the genuine boundary at $x^2=0$. In the sphere-bubble case we use $p_\alpha=x_\alpha$. In both cases
\[
    v_\alpha(x)=u_\alpha(p_\alpha+\lambda_\alpha x), \qquad D_\alpha=\left\{x:p_\alpha+\lambda_\alpha x\in D^+\right\}, \qquad g_\alpha(x)=e^{\varphi(p_\alpha+\lambda_\alpha x)} \left((dx^1)^2+(dx^2)^2\right).
\]
The two-dimensional Dirichlet energy and its Hessian are invariant under conformal reparametrization, so the translated half-plane parametrization gives the same disk index. For a sphere bubble every fixed compact subset of the plane lies in the interior of $D_\alpha$ for small $\alpha-1$, since $d_\alpha/\lambda_\alpha\to\infty$. In both cases $g_\alpha$ converges smoothly on compact subsets to $e^{\varphi(0)}((dx^1)^2+(dx^2)^2)$, a constant multiple of the Euclidean metric.

We may choose negative spaces for $u_0$ and $w$ whose fields vanish near the concentration point and the compactifying point, respectively. In a conformal disk or half-disk about each prescribed point, choose smooth radial cutoffs which vanish for $r\leq\delta^2$, equal one for $r\geq\delta$, and have radial derivative bounded by $C/(r|\log\delta|)$. Their Dirichlet energies are at most $C/|\log\delta|$. The products of a fixed smooth field with these cutoffs therefore converge to the field in $W^{1,2}$ and preserve the boundary tangency condition. The coefficients of the harmonic-map Hessian are smooth and bounded; its boundary term also converges, since the affected boundary arcs shrink and the fields remain uniformly bounded. Applying this to a basis shows convergence of the entire finite Hessian matrix. Consequently, negative definiteness and dimension are preserved for small enough $\delta$. On the local half-disk, multiply the smooth base fields also by a cutoff which vanishes for $1-|x|\leq\eta$, equals one for $1-|x|\geq2\eta$, and has derivative bounded by $C/\eta$. The zero trace on $\partial^+D^+$ gives $|V(x)|\leq C(1-|x|)$ on $\{x\in D^+:1-|x|\leq2\eta\}$. Since its area is $O(\eta)$, multiplication changes a fixed smooth field by $O(\eta^{1/p})$ in $W^{1,p}$ for every fixed $1<p<\infty$. Taking $p=2$ preserves negative definiteness on the span for small $\eta$, and the scalar cutoff preserves boundary tangency.

For these negative spaces, choose bases $V_1,\ldots,V_m$ along $u_0$ and $W_1,\ldots,W_k$ along $w$, where $m=\mathcal{I}(u_0)$ and $k=\mathcal{I}(w)$.

Use parallel transport for the auxiliary metric constructed before \eqref{eq: second vari} to compare these fields with fields along $u_\alpha$ and $v_\alpha$. Denote the resulting transports by $P_{u_\alpha}$ and $P_{v_\alpha}$, with reference maps $u_0$ and $w$, respectively. On a relatively compact neighborhood of each support in the region of convergence, the two maps are uniformly close, so their values are joined by unique short geodesics. We transport the fields on these neighborhoods and extend them by zero elsewhere. At a genuine boundary point the two values lie in $\mathcal{K}$ and are uniformly close. The short intrinsic geodesic of $\mathcal{K}$ joining them is also the unique short auxiliary geodesic in $N$ by total geodesicity. Parallel transport along it preserves $T\mathcal{K}$. Hence the transported fields are admissible. The transports are linear and preserve support, and $C^1$ convergence of the maps gives $P_{u_\alpha}(V_i)\to V_i$ and $P_{v_\alpha}(W_i)\to W_i$ in $C^1$ on their fixed supports. Derivatives may be taken with the original connection, since the difference of two smooth connections is a smooth tensor.

Define
\[
    V_\alpha^i=P_{u_\alpha}(V_i),\qquad W_\alpha^i(x)=P_{v_\alpha}(W_i) \left(\frac{x-p_\alpha}{\lambda_\alpha}\right).
\]
We extend $W_\alpha^i$ by zero outside the image of $\operatorname{supp}W_i$ under $x\mapsto p_\alpha+\lambda_\alpha x$. To prove that $\delta^2E_\alpha(u_\alpha)$ is negative definite on the span of the $W_\alpha^i$, we consider an arbitrary linear combination $W=\sum_{i=1}^k c_iW_i$.

The pullback of the original metric under the dilation is $\lambda_\alpha^2g_\alpha$. The invariant form of \eqref{eq: second vari} therefore gives the exact identity
\begin{align*}
    &\delta^2E_\alpha(u_\alpha) \left(\sum_i c_iW_\alpha^i,\sum_i c_iW_\alpha^i\right)\\
    &=\alpha\lambda_\alpha^{2-2\alpha}\int_{D_\alpha} \left(\lambda_\alpha^2+\left\vert \nabla_{g_\alpha}v_\alpha\right\vert^2\right)^{\alpha-1} \bigl(\left\vert \nabla P_{v_\alpha}(W)\right\vert_{g_\alpha}^2 -R(\nabla v_\alpha,P_{v_\alpha}(W), \nabla v_\alpha,P_{v_\alpha}(W))_{g_\alpha}\bigr) \,dV_{g_\alpha}\\
    &\quad+2\alpha(\alpha-1)\lambda_\alpha^{2-2\alpha} \int_{D_\alpha} \left(\lambda_\alpha^2+\left\vert \nabla_{g_\alpha}v_\alpha\right\vert^2\right)^{\alpha-2} \left\langle \nabla v_\alpha,\nabla P_{v_\alpha}(W)\right\rangle_{g_\alpha}^2 \,dV_{g_\alpha}\\
    &\quad-\alpha\lambda_\alpha^{2-2\alpha} \int_{\partial^0D_\alpha} \left(\lambda_\alpha^2+\left\vert \nabla_{g_\alpha}v_\alpha\right\vert^2\right)^{\alpha-1} \left\langle A^{\mathcal{K}}(P_{v_\alpha}(W),P_{v_\alpha}(W)), \frac{\partial v_\alpha}{\partial x^2}\right\rangle\,dx^1.
\end{align*}
Here the subscript $g_\alpha$ means that the indicated contraction uses $g_\alpha$. The boundary term has been written in flat coordinates, where its conformal factors cancel. It vanishes on the fixed supports in the sphere-bubble case. In particular, the scale $\lambda_\alpha^{2-2\alpha}$ occurs in every term.

On the fixed union of the supports of the $W_i$, $C^1$ convergence of $v_\alpha$ implies
\[
    0<\left(\lambda_\alpha^2+ \left\vert \nabla_{g_\alpha}v_\alpha\right\vert^2\right)^{\alpha-1} \leq 1+o(1)
\]
uniformly. At points where $\nabla w\neq0$ this weight tends to one. Where $\nabla w=0$, the limiting curvature and conormal derivative terms vanish. Boundedness and dominated convergence therefore give convergence of the curvature and boundary terms, including at zeros of the differential. For the nonnegative derivative term, the uniform upper bound for the weight and $C^1$ convergence of the fields give the required upper estimate. Finally,
\begin{align*}
    &\left(\lambda_\alpha^2+ \left\vert \nabla_{g_\alpha}v_\alpha\right\vert^2\right)^{\alpha-2} \left\langle \nabla v_\alpha,\nabla P_{v_\alpha}(W)\right\rangle_{g_\alpha}^2\leq \left(\lambda_\alpha^2+ \left\vert \nabla_{g_\alpha}v_\alpha\right\vert^2\right)^{\alpha-1} \left\vert \nabla P_{v_\alpha}(W)\right\vert_{g_\alpha}^2.
\end{align*}
Thus the additional term is bounded by $C(\alpha-1)\sum_i c_i^2$. Since $\lambda_\alpha^{2-2\alpha}\to\mu\in[1,\infty)$, we conclude that
\begin{equation}\label{eq:bubble-second-variation-bound}
    \delta^2E_\alpha(u_\alpha) \left(\sum_i c_iW_\alpha^i,\sum_i c_iW_\alpha^i\right) \leq\mu\,\delta^2E(w) \left(\sum_i c_iW_i,\sum_i c_iW_i\right) +o(1)\sum_i c_i^2.
\end{equation}
Indeed, the curvature and boundary integrals converge for every pair of basis fields. The derivative integral is bounded above, for every $c=(c_i)$, by $1+o(1)$ times its unweighted value, whose matrix converges entry by entry. These bounds give the displayed error uniformly for $\sum_i c_i^2=1$. The right-hand side is strictly negative for nonzero coefficients when $\alpha-1$ is small enough.

On the fixed supports of $V_i$, the original weights converge uniformly to one, and the additional term in \eqref{eq: second vari} tends to zero. Hence, for every $1\leq i,j\leq m$,
\begin{equation*}
    \lim_{\alpha\searrow1} \delta^2E_\alpha(u_\alpha)(V_\alpha^i,V_\alpha^j) =\delta^2E(u_0)(V_i,V_j).
\end{equation*}
Thus $\delta^2E_\alpha(u_\alpha)$ is negative definite on the span of the transported base fields for all sufficiently small $\alpha-1$.

For suitable $R_0>0$ and $\delta_0>0$, and all sufficiently small $\alpha-1$, the supports of the $W_\alpha^i$ lie in $D^+_{\lambda_\alpha R_0}(x_\alpha)$, whereas the supports of the $V_\alpha^i$ lie outside $D^+_{\delta_0}(x_\alpha)$. Indeed, the fields $W_i$ have compact support, $|p_\alpha-x_\alpha|=O(\lambda_\alpha)$ in both cases, and the $V_i$ vanish in a fixed neighborhood of $0$. Consequently, the two families have disjoint supports, all mixed Hessian entries vanish, and $\delta^2E_\alpha(u_\alpha)$ is negative definite on their direct sum. We obtain
\[
    \mathcal{I}(u_0)+\mathcal{I}(w) \leq\liminf_{\alpha\searrow1}\mathcal{I}(u_\alpha).
\]

For $\nu=1$, connectedness follows from \cite[Theorem~4.1(1)]{JostLiuZhu2022}.

For $1<\nu<\infty$, we have $\mu=1$. Averaging the estimates for the radial derivatives of Proposition~\ref{prop: convergence 1} as in the proof of Proposition~\ref{prop: convergence 2} gives uniform convergence of the normalized speed on each compact subinterval of the corresponding range of $t$. Integrating as in the proof of Corollary~\ref{coro: neck convergence}, we obtain, in cases~(1) and~(2) of Proposition~\ref{prop: convergence 1}, respectively,
\begin{align*}
    \lim_{\alpha\searrow1}L(\gamma_\alpha^1;\lambda_\alpha^{t_2}<r'<\lambda_\alpha^{t_1})&=(t_2-t_1)\sqrt{\frac{4E(w)}{\pi}}\log\nu,\\
    \lim_{\alpha\searrow1}L(\gamma_\alpha^2;\lambda_\alpha^{t_2}<r<\lambda_\alpha^{t_1})&=(t_2-t_1)\sqrt{\frac{2E(\psi)}{\pi}}\log\nu.
\end{align*}
The endpoint oscillation estimates in \cite[equations~(4.49)--(4.51) and Theorem~4.1(2)]{JostLiuZhu2022} identify the outer and inner attachment values and, in the mixed case, the common point in $\mathcal{K}$. For a disk bubble, we exhaust $(0,1)$ in $\mathcal{C}_2$. For a sphere bubble, we exhaust $(0,s_0)$ in $\mathcal{D}_2$ and $(s_0,1)$ in $\mathcal{D}_4$, omitting an empty interval. This gives the length formulas in \cite{JostLiuZhu2022} with our energy normalization. Proposition~\ref{prop: convergence 2} identifies the nonconstant limiting curve on a boundary half-annulus as an intrinsic geodesic of $\mathcal{K}$.

By the compact-support approximation in the proof of Lemma~\ref{lem: to thm morse semi}, choose finite-dimensional spaces of smooth, compactly supported variation fields realizing the indices of the nonconstant geodesics $\Gamma^1$ and $\Gamma^2$. The fields vanish near the endpoints, including the common endpoint when both geodesics occur. By Corollary~\ref{coro: neck convergence}, their supports correspond to compact subintervals of the respective ranges of $t$. By Lemma~\ref{lem: to thm morse semi}, $\delta^2E_\alpha(u_\alpha)$ is negative definite on each of the resulting spaces of variation fields along $u_\alpha$ for all sufficiently small $\alpha-1$.

The variation fields obtained from the limiting geodesics are supported between $D^+_{\lambda_\alpha R_0}(x_\alpha)$ and $D^+_{\delta_0}(x_\alpha)$. When both geodesics occur, $t_2<s_0$ for $\Gamma^1$ and $s_0<t_1$ for $\Gamma^2$ on the respective intervals. Thus, for $\alpha$ sufficiently close to $1$, the fields obtained from $\Gamma^1$ are supported outside $D^+_{2d_\alpha}(x_\alpha')$ and those from $\Gamma^2$ inside $D_{d_\alpha/2}(x_\alpha)$. Consequently, the different families have pairwise disjoint supports. The Hessian \eqref{eq: second vari}, including its boundary term, is local, so all mixed entries between distinct families vanish. The Hessian is negative definite on their direct sum, which gives the asserted inequality.

Finally, suppose $\nu=\infty$. Averaging the radial derivative estimates of Proposition~\ref{prop: convergence 1} gives a uniform positive lower bound for the normalized speed on each compact interval $[t_1,t_2]$ with $t_1<t_2$ in the corresponding range of $t$. The length of the corresponding segment is therefore bounded below by
\[
    C^{-1}(t_2-t_1)\sqrt{\alpha-1}\,|\log\lambda_\alpha|\longrightarrow\infty.
\]
For a disk bubble we may take $[t_1,t_2]\subset(0,1)$ in $\mathcal{C}_2$. For a sphere bubble we may take $[t_1,t_2]\subset(0,s_0)$ in $\mathcal{D}_2$ if $s_0>0$ and $[t_1,t_2]\subset(s_0,1)$ in $\mathcal{D}_4$ if $s_0<1$. The compactness proved in Proposition~\ref{prop: convergence 2} gives, by a diagonal subsequence, the asserted limiting geodesics of infinite length. On each limiting geodesic, fix a compact segment and choose a space of smooth variation fields supported in its interior realizing the fixed-endpoint index. By Lemma~\ref{lem: to thm morse semi} and the disjointness of the supports, $\delta^2E_\alpha(u_\alpha)$ is negative definite on the direct sum of the resulting spaces and the spaces spanned by the $V_\alpha^i$ and $W_\alpha^i$. Taking the lower limit as $\alpha\searrow1$ and then the supremum over the compact segments gives the contribution of each geodesic, even if its index is infinite. This proves the last inequality and completes the proof of Theorem~\ref{thm:morse semi}.
\end{proof}

% Since $E_\alpha$ fails to be conformally invariant, to avoid repeatedly modifying the formulation of $E_\alpha$ during the rescaling process, we consider the following more general $\alpha$-energy functional
% \begin{equation}
%     \label{eq:alpha energy 2}
%     E_{\alpha,\eta_\alpha} : W^{1,2\alpha}(M,N;\mathcal{K}) \rightarrow \mathbb{R}, \quad u \mapsto \int_{M}\left( \left(\eta_\alpha + \left\vert \nabla_{g_\alpha} u\right\vert^2\right)^\alpha - \eta_\alpha^\alpha\right) dV_{g_\alpha} 
% \end{equation}
% where $ 0< \eta_\alpha \leq 1$ satisfies $0 < \eta_0 \leq \liminf_{\alpha \searrow 1} \eta_\alpha^{\alpha - 1} \leq 1$ for some $0 < \eta_0 < 1$ and
% \begin{equation*}
%     g_\alpha : = \mathrm{e}^{\varphi_\alpha} \left(\left(dx^1\right)^2 + \left(dx^2\right)^2\right)
% \end{equation*}
% with $\varphi_\alpha(0) = 0$ and $\varphi_\alpha$ converges strongly to $\varphi$ in $C^\infty(D^+)$ as $\alpha \searrow 1$. 

%%%%%%%%%%%%%%%%%%%%%%%%%%%%%%%%%%%%%%%%%%%%%%%%%%%%%%%%%
% \vskip2cm
% \subsection{Proof of Theorem \ref{Main Theorem 1}}
%%%%%%%%%%%%%%%%%%%%%%%%%%%%%%%%%%%%%%%%%%%%%%%%%%%%%%%%
\subsection{Limiting geodesics and the Morse index estimate for a finite bubble tree}
\label{subsec:finite-tree}

In this subsection, we extend the one-bubble analysis to the neck regions of a finite bubble tree in Lemma~\ref{lem:general-collar}. In Proposition~\ref{prop:finite-tree-index}, we combine the index contributions from the base map, the bubbles and the limiting geodesics.

By \cite[Theorem 1.1]{JostLiuZhu2022}, after passing to a subsequence, we obtain the base map and finitely many nonconstant sphere and disk components. At each rescaling, retain all further concentration points. For a cluster at one attachment point, we take the maximum of the bubble scales and the distances between the centers as the new scale. A bubble at that scale is retained. If all the bubble scales are smaller by a factor tending to zero, at least two centers separate in the new coordinates. Repeat at each remaining concentration point. When an interior cluster approaches the genuine boundary and its scale is negligible compared with its distance to the boundary, also rescale by that distance about the nearest boundary point. Retain the base map and all nonconstant limits. Among the other components, retain a constant map when it separates child clusters or records the transition from a half-annulus to a full annulus. Each branching separates nonempty sets of the finitely many bubbles, and each path from the base to a bubble changes from boundary to interior scales at most once. Thus the resulting tree is finite.

For two consecutive components, let $\lambda_\alpha$ be the ratio of the child scale to the parent scale. In the coordinates of the parent component, the intervening neck region is given in polar coordinates by
\[
    R\lambda_\alpha<r<\delta,\qquad \theta\in\Theta,
\]
where $\Theta=[0,2\pi]$ on an interior annulus and $\Theta=[0,\pi]$ on a boundary half-annulus. We take the center of one of the bubbles in the child cluster as the origin for an annulus and its projection onto the genuine boundary for a half-annulus. By the choice of the child scale, including the scale given by the distance to the boundary when necessary, all the centers in this cluster lie within $O(\lambda_\alpha)$ of the chosen center. For every $r_\alpha\to0$ with $r_\alpha/\lambda_\alpha\to\infty$, the Dirichlet energy on each fixed enlargement of $\{r_\alpha<r<2r_\alpha\}$ tends to zero. Otherwise rescaling at $r_\alpha$ gives either a nonconstant limit or a further concentration point in that enlarged annulus. A nonconstant limit would give an intermediate bubble. In the second case, the new concentration point is separated from the child cluster, which shrinks to the origin at this scale. Even if the limit were constant, we would retain it to separate the two branches. Both cases contradict the choice of consecutive components. By the small-energy estimates, the oscillation of $u_\alpha$ on the circles or semicircles of radius $r=\lambda_\alpha^t$ tends to zero uniformly for $t$ in compact subintervals of $(0,1)$. The supremum of these oscillations over $R\lambda_\alpha<r<\delta$ tends to zero as we let $\alpha\searrow1$, then $R\nearrow\infty$ and finally $\delta\searrow0$. Otherwise we could choose $r_\alpha\to0$ with $r_\alpha/\lambda_\alpha\to\infty$ for which the oscillation stays bounded away from zero, contrary to the preceding energy estimate. Since $u_\alpha$ maps the endpoints of each semicircle into $\mathcal{K}$, we may apply the reflection in Subsection~\ref{section 2.1}. Each remaining transition region of bounded modulus can be covered by finitely many compact subsets of the corresponding constant component away from the attachment points. Uniform convergence to a constant on these subsets gives vanishing oscillation, as for $\mathcal{D}_3$.

Let $\rho_\alpha$ be the parent scale and $\ell_\alpha$ the absolute scale of a nonconstant descendant. On a fixed disk in the rescaled descendant where the limiting differential is nonzero, the original $\alpha$-energy is at least $c\ell_\alpha^{2-2\alpha}$. The uniform upper bound on the total $\alpha$-energy therefore gives $\ell_\alpha^{2\alpha-2}\ge c>0$. In the coordinates of the parent component the regularizing constant is $\rho_\alpha^2$, and the radii $\rho_\alpha r$ in the original coordinates are bounded below by a fixed multiple of $\ell_\alpha$. The small-energy estimates on dyadic annuli give $|\nabla u_\alpha|\le C/r$ in these coordinates. Together these bounds give positive uniform upper and lower bounds for the rescaled weight. For $r=\lambda_\alpha^t$ with $t$ in a compact subinterval of $(0,1)$, the disk or half-disk of radius $r$ in parent coordinates contains the fixed disk chosen on the rescaled bubble. Convergence on that disk and the lower bound for the weight give a uniform positive lower bound for the enclosed weighted Dirichlet integral.

% Generalization needed before summing neck contributions over the full tree.
% This passage deliberately does not name new weight/flux functions or tensors.
% It uses the local notation already present in the single-neck analysis.

\begin{lemma}\label{lem:general-collar}
Let $u_\alpha$ be the maps on a neck region between consecutive components of the finite bubble tree, rescaled by the outer scale $\rho_\alpha$. Constant components are allowed at branches and at the transition from a half-annulus to a full annulus. Suppose that the neck region is either a full annulus whose fixed enlargements lie in the interior or a half-annulus centered on the genuine boundary. Assume the dyadic energy bound above and the existence of a nonconstant descendant on the inner side. Let $\lambda_\alpha\to0$ be the ratio of the inner to the outer scale. Suppose that
\[
    \lambda_\alpha^{2-2\alpha}\longrightarrow\mu<\infty,\qquad \lambda_\alpha^{-\sqrt{\alpha-1}}\longrightarrow\nu\in[1,\infty],
\]
and that the rescaled weight satisfies
\[
    C^{-1}\leq W_\alpha=\bigl(\rho_\alpha^2+e^{-\varphi_\alpha}|\nabla u_\alpha|^2\bigr)^{\alpha-1}\leq C,
\]
where $\varphi_\alpha$ is the original conformal factor evaluated in the rescaled coordinates. Denote by $\gamma_\alpha$ the Euclidean circular average of $u_\alpha$, taken after reflection on a half-annulus. Fix $t_*\in(0,1)$. After passing to a subsequence, we have the following conclusions.
\begin{enumerate}
    \item Suppose $\nu>1$. For $r=\lambda_\alpha^t$ and $0<t_1<t_2<1$,
    \[
        C^{-1}\leq\frac{r|\partial_r\gamma_\alpha|}{\sqrt{\alpha-1}}\leq C,\qquad
        \frac{\partial_\theta u_\alpha}{\sqrt{\alpha-1}}\longrightarrow0,\qquad
        W_\alpha\frac{r|\partial_r\gamma_\alpha|}{\sqrt{\alpha-1}}\longrightarrow c>0
    \]
    uniformly on $[t_1,t_2]\times\Theta$. Let $s$ be signed arc length along $\gamma_\alpha$, increasing with $r$ and vanishing at $r=\lambda_\alpha^{t_*}$. On each compact subinterval $J$ of the open limiting arc-length interval,
    \[
        u_\alpha(s,\theta)\longrightarrow\gamma(s)\quad\text{in }C^1(J\times\Theta),
    \]
    where $\gamma$ is a unit-speed geodesic in $N$ on a full annulus and a unit-speed intrinsic geodesic of $\mathcal{K}$ on a half-annulus. Let $V$ be a smooth field along $\gamma$ compactly supported in the open interval, tangent to $N$ in the first case and to $\mathcal{K}$ in the second. With $V_\alpha$ as in Lemma~\ref{lem: to thm morse semi},
    \[
        \frac{\delta^2 E_\alpha(u_\alpha)(V_\alpha,V_\alpha)}{\sqrt{\alpha-1}}\longrightarrow C I_\gamma(V,V),\qquad C>0,
    \]
    uniformly on bounded subsets of each fixed finite-dimensional space of such fields. The same convergence holds for the associated bilinear forms. The Hessian includes the factor $\rho_\alpha^{2-2\alpha}$.
    \item Suppose $\nu<\infty$. For fixed truncations $R,\delta$, we have $L(\gamma_\alpha;R\lambda_\alpha<r<\delta)\leq C$. Denote the outer and inner attachment values by $v_{\mathrm{out}}(0)$ and $v_{\mathrm{in}}(\infty)$, respectively.
    \begin{itemize}
        \item If $\nu=1$, then
        \[
            \lim_{\delta\searrow0}\lim_{R\nearrow\infty}\limsup_{\alpha\searrow1} L(\gamma_\alpha;R\lambda_\alpha<r<\delta)=0,\qquad v_{\mathrm{out}}(0)=v_{\mathrm{in}}(\infty).
        \]
        \item If $1<\nu<\infty$, the segments corresponding to $\tau\leq t\leq1-\tau$ exhaust a geodesic of finite length joining $v_{\mathrm{in}}(\infty)$ to $v_{\mathrm{out}}(0)$. The endpoint limits are taken in the order $\alpha\searrow1$, $R\nearrow\infty$, $\delta\searrow0$, $\tau\searrow0$.
    \end{itemize}
    \item If $\nu=\infty$, then $L(\gamma)=\infty$. For each finite-dimensional space of compactly supported fields on which $I_\gamma$ is negative definite, $\delta^2 E_\alpha(u_\alpha)$ is negative definite on the transported space of the same dimension for all sufficiently small $\alpha-1$.
\end{enumerate}
\end{lemma}
\begin{proof}
Put $\epsilon=\alpha-1$ and $T=-\log\lambda_\alpha$. In the coordinates of the parent component, the rescaled functional is
\[
    \frac{\rho_\alpha^{2-2\alpha}}{2} \int\left[ \left(\rho_\alpha^2+e^{-\varphi_\alpha}|\nabla u|^2\right)^\alpha -\rho_\alpha^{2\alpha}\right] e^{\varphi_\alpha}\,dx.
\]
We retain the factor $\rho_\alpha^{2-2\alpha}$ in the second variation. Since $C^{-1}\leq\rho_\alpha^{2-2\alpha}\leq C$, we may assume that it converges to a positive limit. Write
\[
    q_\alpha=e^{-\varphi_\alpha}|\nabla u_\alpha|^2, \qquad W_\alpha=(\rho_\alpha^2+q_\alpha)^\epsilon.
\]
Thus $|\nabla\varphi_\alpha|\le C\rho_\alpha$, and the equation is
\[
    \operatorname{div}(W_\alpha\nabla u_\alpha) =W_\alpha A^N(u_\alpha)(\nabla u_\alpha,\nabla u_\alpha), \qquad \Delta u_\alpha=A^N(u_\alpha)(\nabla u_\alpha,\nabla u_\alpha) -\epsilon\frac{\partial_iq_\alpha}{\rho_\alpha^2+q_\alpha} \partial_i u_\alpha.
\]
Here $A^N(X,Y)=(D_XY)^\perp$. Throughout this proof, $\int_A|\nabla u_\alpha|^2\,dx=2E(u_\alpha;A)$.

Write $D_r$ for the enclosed disk or half-disk, respectively. Define
\[
    H_\alpha(r)=-\int_{D_r} \frac{\partial_iq_\alpha}{\rho_\alpha^2+q_\alpha} \langle\partial_i u_\alpha,x^j\partial_j u_\alpha\rangle\,dx, \qquad F_\alpha(r)=\int_{D_r}W_\alpha|\nabla u_\alpha|^2\,dx.
\]
Integration against $x\cdot\nabla u_\alpha$ gives the unweighted and weighted Pohozaev identities
\begin{equation}\label{eq:general-collar-unweighted}
    \int_\Theta\bigl(|r\partial_ru_\alpha|^2 -|\partial_\theta u_\alpha|^2\bigr)\,d\theta =2\epsilon H_\alpha(r)
\end{equation}
and
\begin{equation}\label{eq:general-collar-weighted}
    \begin{split}
        &(2\alpha-1)\int_\Theta W_\alpha|r\partial_ru_\alpha|^2\,d\theta -\int_\Theta W_\alpha|\partial_\theta u_\alpha|^2\,d\theta =2\epsilon F_\alpha(r)+G_\alpha(r),\\
        &G_\alpha(r)=\rho_\alpha^2r^2 \int_\Theta W_\alpha e^{\varphi_\alpha}\,d\theta\\
        &\qquad-2\rho_\alpha^2\int_{D_r}W_\alpha e^{\varphi_\alpha} \left(1+\frac{x\cdot\nabla\varphi_\alpha}{2}\right)dx\\
        &\qquad+\epsilon\int_{D_r}W_\alpha|\nabla u_\alpha|^2 x\cdot\nabla\varphi_\alpha\,dx.
    \end{split}
\end{equation}
On the straight boundary of a half-disk, $x\cdot n=0$ and $\langle\partial_nu_\alpha,x\cdot\nabla u_\alpha\rangle=0$ by the free boundary condition. There is therefore no additional term in either identity. These are the identities in \cite[Lemmas~2.6, 2.8, 2.10 and~2.11]{JostLiuZhu2022} with $\sigma_\alpha=\rho_\alpha^2$, written using $d\theta$ on the circular boundary. By the bounds for $W_\alpha$ on the neck region, the uniform $\alpha$-energy bound and H\"older's inequality on $D_r$, we obtain
\begin{equation}\label{eq:general-collar-remainder}
    |G_\alpha(r)|\le C\rho_\alpha^2r^{2/\alpha} +C\epsilon\rho_\alpha r.
\end{equation}
Indeed, $\int_{D_r}W_\alpha\le Cr^{2/\alpha}$ follows from the bounded rescaled $\alpha$-energy.

Let $A$ be a dyadic annulus of radius $r$ and let $A'$ be its fixed enlargement. Apply Lemmas~\ref{lem:interior small} and~\ref{lem: boundary small} on a finite cover of the dilated annulus by disks or half-disks. The coefficients of the second-order perturbation in the rescaled equation are bounded by $C\epsilon$ independently of $\rho_\alpha$, since $q_\alpha/(\rho_\alpha^2+q_\alpha)\le1$. Taking $p=2$ and scaling back gives
\begin{equation}\label{eq:annular-hessian-bound}
    r\|\nabla^2u_\alpha\|_{L^2(A)} \le C\|\nabla u_\alpha\|_{L^2(A')}.
\end{equation}
In particular, Cauchy--Schwarz bounds $\int_A r|\nabla^2u_\alpha|\,|\nabla u_\alpha|\,dx$ by $C\int_{A'}|\nabla u_\alpha|^2\,dx$. Since
\[
    \frac{|\nabla q_\alpha|\,|\nabla u_\alpha|} {\rho_\alpha^2+q_\alpha} \le C|\nabla^2u_\alpha|+C\rho_\alpha|\nabla u_\alpha|,
\]
summing over annuli with bounded overlap yields
\begin{equation}\label{eq:general-collar-scalar-oscillation}
    |H_\alpha(r_+)-H_\alpha(r_-)| \le C\int_{r_-/2<r<2r_+}|\nabla u_\alpha|^2\,dx.
\end{equation}
The constant is independent of $r_+/r_-$.

Fix $R\lambda_\alpha<r_0<\delta$, put $y=\log(r/r_0)$, and define the unweighted integrals
\[
    \mathcal{E}_\alpha(h)=\int_{-h}^h\int_\Theta (|\partial_yu_\alpha|^2+|\partial_\theta u_\alpha|^2)\,d\theta\,dy, \qquad Q_\alpha(h)=\int_{-h}^h\int_\Theta |\partial_\theta u_\alpha|^2\,d\theta\,dy.
\]
On a full annulus set
\[
    B_\alpha(h)=2\left[ \int_0^{2\pi}\langle\partial_yu_\alpha,u_\alpha-\gamma_\alpha(r_0e^y)\rangle \,d\theta \right]_{y=-h}^{y=h}.
\]
On a half-annulus use the same expression for the reflected map $\widehat{u}_\alpha$ and its circular average $\gamma_\alpha(r_0e^y)$, omitting the factor $2$. By the oscillation estimate preceding the lemma, the reflection is well defined for $R$ sufficiently large, $\delta$ sufficiently small and $\alpha$ sufficiently close to $1$. Testing the equation against the difference between the map and its circular average gives, for a fixed enlargement $c_0$ in the logarithmic coordinate,
\begin{equation}\label{eq:general-collar-test}
    (2-\eta_\alpha)\mathcal{E}_\alpha(h) \le(2+\eta_\alpha)(\mathcal{E}_\alpha(h)-Q_\alpha(h))+B_\alpha(h) +C\epsilon \mathcal{E}_\alpha(h+c_0).
\end{equation}
Here $\eta_\alpha\to0$ uniformly for $h$ such that the values of $t$ corresponding to $|y|\leq h+c_0$ lie in a fixed compact subinterval of $(0,1)$. The integral of the term involving $A^N$ is bounded by the product of the maximum oscillation on the circles and the Dirichlet energy, up to a constant factor. The same estimate holds for the reflected equation. The energies of the reflected map differ from twice the half-annular energies by a relative error of this size. On each $A$, the Poincar\'e inequality on circles gives $\|u_\alpha-\gamma_\alpha(r)\|_{L^2(A)}\le Cr\|\nabla u_\alpha\|_{L^2(A)}$. On a half-annulus the same inequality on the reflected full annulus bounds $\|\widehat{u}_\alpha-\gamma_\alpha(r)\|_{L^2}$ by $Cr\|\nabla u_\alpha\|_{L^2(A)}$, since the differential of the reflection is bounded. The chain rule multiplies the quasilinear term on the reflected half by this bounded differential. The term containing the second derivative of the reflection is quadratic in $\nabla u_\alpha$ and satisfies the same estimate as the term involving $A^N$. Thus, by the pointwise estimate for $|\nabla q_\alpha||\nabla u_\alpha|/(\rho_\alpha^2+q_\alpha)$ and \eqref{eq:annular-hessian-bound}, the absolute value of the quasilinear term paired with the test function is at most
\[
    C\epsilon\bigl(\|\nabla^2u_\alpha\|_{L^2(A)} +\rho_\alpha\|\nabla u_\alpha\|_{L^2(A)}\bigr) r\|\nabla u_\alpha\|_{L^2(A)} \le C\epsilon(1+\rho_\alpha r)\int_{A'}|\nabla u_\alpha|^2\,dx .
\]
The factor $1+\rho_\alpha r$ is uniformly bounded, and the enlarged annuli have bounded overlap. Summing over the dyadic annuli gives the last term in \eqref{eq:general-collar-test}. Here we have adapted the test function in the proof of \cite[Lemma~3.3]{JostLiuZhu2022} to the present neck region. The Poincar\'e inequality on circles and $2ab\le a^2+b^2$ give, for almost every $h$,
\begin{equation}\label{eq:general-collar-boundary-test}
    \begin{split}
        |B_\alpha(h)|&\le(1+\eta_\alpha)\mathcal{E}_\alpha'(h),\\
        |B_\alpha(h)|&\le C\sum_{y=\pm h} \left(\int_\Theta|\partial_yu_\alpha|^2\right)^{1/2} \left(\int_\Theta|\partial_\theta u_\alpha|^2\right)^{1/2}.
    \end{split}
\end{equation}

For $0<t_1<t_2<1$, we apply the coarea formula on annuli of fixed modulus just outside the two ends of $\lambda_\alpha^{t_2}<r<\lambda_\alpha^{t_1}$ to choose the inner and outer circles. Since the energy on each of these annuli tends to zero, the boundary terms tend to zero by \eqref{eq:general-collar-boundary-test}. The other errors in \eqref{eq:general-collar-test} tend to zero by the uniform energy bound. Since $C^{-1}\leq W_\alpha\leq C$, we obtain
\[
    \int_{\lambda_\alpha^{t_2}<r<\lambda_\alpha^{t_1}}W_\alpha r^{-2}|\partial_\theta u_\alpha|^2\,dx\longrightarrow0.
\]
Integrating \eqref{eq:general-collar-weighted} from $r=\lambda_\alpha^{t_1}$ to $r=\lambda_\alpha^{t_2}$ with respect to $dr/r$, we obtain
\[
    \begin{split}
        &(2\alpha-1)\bigl[F_\alpha(\lambda_\alpha^{t_2}) -F_\alpha(\lambda_\alpha^{t_1})\bigr]\\
        &=2\epsilon\log\lambda_\alpha \int_{t_1}^{t_2}F_\alpha(\lambda_\alpha^t)\,dt -2\alpha\int_{\lambda_\alpha^{t_2}<r<\lambda_\alpha^{t_1}} W_\alpha r^{-2}|\partial_\theta u_\alpha|^2\,dx +\log\lambda_\alpha\int_{t_1}^{t_2}G_\alpha(\lambda_\alpha^t)\,dt.
    \end{split}
\]
By \eqref{eq:general-collar-remainder} the last term is bounded in absolute value by $C\rho_\alpha^2\lambda_\alpha^{2t_1/\alpha} +C\epsilon\rho_\alpha\lambda_\alpha^{t_1}$. Since $2\epsilon|\log\lambda_\alpha|\to\log\mu$, the bounded functions $t\mapsto F_\alpha(\lambda_\alpha^t)$ are asymptotically equicontinuous on compact subintervals of $(0,1)$. After passing to a subsequence, $F_\alpha(\lambda_\alpha^t)$ converges uniformly on every such interval to a function $F$. Passing to the limit, we obtain
\begin{equation}\label{eq:limit-enclosed-energy}
    F(t_2)-F(t_1)=-\log\mu\int_{t_1}^{t_2}F(t)\,dt, \qquad F(t)=C_*\mu^{-t},\qquad C_*>0.
\end{equation}
Here $C_*>0$ since $D_{\lambda_\alpha^t}$ contains the fixed disk on which the limiting bubble has positive energy, and $W_\alpha$ has a uniform positive lower bound. Let $r_0=\lambda_\alpha^{t_\alpha}$, with $t_\alpha$ in a fixed compact subinterval of $(0,1)$. Take $2\tau$ smaller than the distance of this subinterval to $\{0,1\}$. By the lower weight bound, the Dirichlet energy $\Omega_\alpha(\tau)$ on $t_\alpha-2\tau<t<t_\alpha+2\tau$ satisfies
\[
    \limsup_{\alpha\searrow1}\Omega_\alpha(\tau)\le C\tau
\]
uniformly in $t_\alpha$.

To estimate $H_\alpha$ when $D_{r_0}$ contains several bubbles, write $H_0=H_\alpha(r_0)$ and $n_\alpha=\epsilon(1+|H_0|)$. By \eqref{eq:general-collar-scalar-oscillation}, the oscillation of $H_\alpha$ for $|t-t_\alpha|\leq\tau$ is at most $C\Omega_\alpha(\tau)$. The identity \eqref{eq:general-collar-unweighted} gives
\begin{equation}\label{eq:general-collar-signed-annulus}
    \mathcal{E}_\alpha(h)-Q_\alpha(h) =\frac{\mathcal{E}_\alpha(h)}{2} +\epsilon\int_{-h}^hH_\alpha(r_0e^y)\,dy, \qquad Q_\alpha(h)=\frac{\mathcal{E}_\alpha(h)}{2} -\epsilon\int_{-h}^hH_\alpha(r_0e^y)\,dy.
\end{equation}
For $\alpha$ sufficiently close to $1$, take $L=\tau T-c_0$. Since $|y|\leq h+c_0$ implies $|t-t_\alpha|\leq\tau$ for $0\leq h\leq L$, we may take the same $\eta_\alpha$ in \eqref{eq:general-collar-test} and \eqref{eq:general-collar-boundary-test} for all such $h$. Set $a_\alpha=1-3\eta_\alpha/2$ and $\zeta_\alpha=a_\alpha/(1+\eta_\alpha)$. Combining \eqref{eq:general-collar-test}, \eqref{eq:general-collar-boundary-test}, and \eqref{eq:general-collar-signed-annulus} yields
\begin{equation}\label{eq:collar-differential-inequality}
    \mathcal{E}_\alpha'(h)-\zeta_\alpha \mathcal{E}_\alpha(h) \ge-\frac{4+2\eta_\alpha}{1+\eta_\alpha}\epsilon H_0h -C\epsilon\Omega_\alpha(\tau)(h+1), \qquad \zeta_\alpha\to1.
\end{equation}
Integrating \eqref{eq:collar-differential-inequality} from a fixed $k$ to $L$ against $e^{-\zeta_\alpha h}$ and subtracting the signed integral in \eqref{eq:general-collar-signed-annulus}, we obtain
\begin{equation}\label{eq:general-collar-preliminary-angular}
    \begin{split}
        \frac{Q_\alpha(k)}{n_\alpha} &\le\frac{\mathcal{E}_\alpha(L)}{2n_\alpha} e^{-\zeta_\alpha(L-k)} +\frac{H_0}{1+|H_0|} \left[\left(\frac{2+\eta_\alpha}{a_\alpha}-2\right)k +\frac{(2+\eta_\alpha)(1+\eta_\alpha)}{a_\alpha^2}\right]\\
        &\quad+C(L+1)e^{-\zeta_\alpha(L-k)} +C\Omega_\alpha(\tau)(k+1).
    \end{split}
\end{equation}
The third term bounds the error from the upper integration limit $L$, for either sign of $H_0$.

We first prove (1). Since $\nu>1$, $T\sqrt{\epsilon}$ is bounded below, and $e^{-c\tau T}/\epsilon\to0$ for every fixed $\tau>0$. Since $n_\alpha\ge\epsilon$, first taking $\alpha\searrow1$ and then $\tau\searrow0$ in \eqref{eq:general-collar-preliminary-angular} shows that
\begin{equation}\label{eq:general-collar-fixed-ratio-bound}
    \limsup_{\alpha\searrow1}\frac{Q_\alpha(k)}{n_\alpha}\le C_0 \quad\text{for every fixed }k>0,
\end{equation}
where $C_0$ is independent of $k$, since the coefficient of $kH_0/(1+|H_0|)$ tends to zero for every fixed $k$.

Fix $k_*>0$ and $\kappa>0$. Choose a finite $K>k_*+1$ with $(C_0+1)/K<\kappa$. By \eqref{eq:general-collar-fixed-ratio-bound} with $k=2K$, the coarea formula gives $h_\alpha\in[K,2K]$ for which
\[
    \sum_{y=\pm h_\alpha}\int_\Theta|\partial_\theta u_\alpha|^2 \le\kappa n_\alpha.
\]
Using \eqref{eq:general-collar-weighted}, the uniform bound for $F_\alpha$ and \eqref{eq:general-collar-remainder} on the circles $y=\pm h_\alpha$, we obtain
\[
    \sum_{y=\pm h_\alpha}\int_\Theta|\partial_yu_\alpha|^2 \le C\kappa n_\alpha+C\epsilon +C\rho_\alpha^2(r_0e^{2K})^{2/\alpha} +C\epsilon\rho_\alpha r_0e^{2K} \le Cn_\alpha+o_{\alpha,K}(n_\alpha).
\]
Thus \eqref{eq:general-collar-boundary-test} bounds $|B_\alpha(h_\alpha)|$ by $C\sqrt{\kappa}\,n_\alpha+o_{\alpha,K}(n_\alpha)$, with no factor $K$. Put $J_\alpha=\int_{-h_\alpha}^{h_\alpha} H_\alpha(r_0e^y)\,dy$. Substituting $\mathcal{E}_\alpha(h_\alpha)=2Q_\alpha(h_\alpha)+2\epsilon J_\alpha$ from \eqref{eq:general-collar-signed-annulus} into \eqref{eq:general-collar-test}, we obtain
\begin{equation}\label{eq:angular-energy-selected-annulus}
    2a_\alpha Q_\alpha(h_\alpha) \le4\eta_\alpha\epsilon J_\alpha+B_\alpha(h_\alpha) +C\epsilon \mathcal{E}_\alpha(h_\alpha+c_0).
\end{equation}
For this fixed $K$, the vanishing of the energy on fixed enlargements of the annulus and \eqref{eq:general-collar-scalar-oscillation} give $\mathcal{E}_\alpha(h_\alpha+c_0)\to0$ and $|J_\alpha|\le4K(|H_0|+o_\alpha(1))$. Divide \eqref{eq:angular-energy-selected-annulus} by $n_\alpha$, take $\alpha\searrow1$ with $\kappa,K$ fixed, and then let $\kappa\searrow0$. Since $Q_\alpha(k_*)\le Q_\alpha(h_\alpha)$, we obtain
\begin{equation}\label{eq:general-collar-normalized-angular}
    \frac{1}{\epsilon(1+|H_\alpha(r_0)|)} \int_{r_0e^{-k_*}<r<r_0e^{k_*}} r^{-2}|\partial_\theta u_\alpha|^2\,dx\to0.
\end{equation}

If $|H_\alpha(r_0)|\to\infty$, fix its sign $\sigma\in\{-1,1\}$ by a subsequence. Integrating \eqref{eq:general-collar-weighted} on $r_0<r<2r_0$, and using \eqref{eq:general-collar-normalized-angular}, gives
\[
    \frac{\int_{r_0<r<2r_0}|\nabla u_\alpha|^2\,dx} {\epsilon|H_\alpha(r_0)|}\to0.
\]
The integral of $G_\alpha(r)$ with respect to $dr/r$ over $[r_0,2r_0]$, divided by $\epsilon|H_\alpha(r_0)|$, tends to zero by \eqref{eq:general-collar-remainder}. In contrast, \eqref{eq:general-collar-unweighted} gives for the same quotient
\[
    \frac{2\int_{r_0<r<2r_0}r^{-2}|\partial_\theta u_\alpha|^2\,dx} {\epsilon|H_\alpha(r_0)|} +\frac{2}{|H_\alpha(r_0)|}\int_0^{\log2}H_\alpha(r_0e^y)\,dy \longrightarrow2\sigma\log2,
\]
because \eqref{eq:general-collar-scalar-oscillation} gives $\sup_{r_0\leq r\leq 2r_0}|H_\alpha(r)-H_\alpha(r_0)|=o(1)$. This contradiction proves that $H_\alpha$ is bounded on compact subintervals of $(0,1)$ when $\nu>1$. Hence \eqref{eq:general-collar-normalized-angular} holds with denominator $\epsilon$, and \eqref{eq:general-collar-weighted} bounds the total energy of each fixed-ratio annulus by $C\epsilon$.

Dilate such an annulus to a fixed annulus and consider
\[
    \frac{u_\alpha(r_0x)-u_\alpha(r_0,0)}{\sqrt{\epsilon}},
\]
using the reflected extension in the half-annular case. Small-energy regularity gives uniform $W^{2,p}$ bounds on smaller fixed annuli for each finite $p$. After division by $\sqrt{\epsilon}$, the quadratic terms in the dilated equations tend to zero in $L^p$. The quasilinear term is bounded there by $C\epsilon$ times the normalized $W^{2,p}$ bound. These estimates hold on both sides of the reflected annulus, and the first derivatives match across the straight boundary by the free boundary condition. Thus every limit is harmonic. Its angular energy vanishes, and the normalization at $(r,\theta)=(1,0)$ shows that it is a constant vector times $\log r$. Convergence is strong in $C^1$ on smaller annuli. To see that the radial vector is nonzero, take any sequence of exponents $t_\alpha\to t\in(0,1)$ and put $r_0=\lambda_\alpha^{t_\alpha}$. If the vector vanished, the left-hand side of \eqref{eq:general-collar-weighted} at $r_0$, divided by $\epsilon$, would tend to zero by $C^1$ convergence and the upper bound for $W_\alpha$. After division by $\epsilon$, the right-hand side tends to $2C_*\mu^{-t}>0$, since \eqref{eq:general-collar-remainder} gives $G_\alpha(r_0)/\epsilon\to0$ when $T\sqrt{\epsilon}$ is bounded below. Thus the normalized radial derivative is bounded away from zero, uniformly on each compact subinterval of $(0,1)$ by the same subsequence argument.

We next bound the second derivatives of the normalized maps. In Fermi coordinates about $\mathcal{K}$ in $N$, the free boundary conditions are homogeneous Dirichlet conditions in the normal coordinates and homogeneous Neumann conditions in the tangential coordinates. On the fixed annulus the denominators in the principal perturbation, after division by $\epsilon$, have the form
\[
    (\rho_\alpha r_0)^2/\epsilon+ e^{-\varphi_\alpha(r_0x)}\bigl|d_x[u_\alpha(r_0x)]/\sqrt{\epsilon}\bigr|_h^2 .
\]
The radial derivative bound makes them uniformly positive. The $W^{2,p}$ estimates with $p>2$ then give $C^{0,\beta}$ bounds of order $\epsilon$ for the perturbation, for $0<\beta<1-2/p$. The Dirichlet and Neumann boundary conditions continue to satisfy the complementing condition uniformly under this perturbation. On a full annulus, interior Schauder estimates give a uniform $C^{2,\beta}$ bound on a smaller annulus. In the half-annular case, boundary Schauder estimates give this bound up to the straight boundary on each side separately. Since the first derivatives agree across the straight boundary, integration by parts in $\theta$ produces no boundary term there.

Since the radial derivative of each limiting map on the fixed annulus is independent of $\theta$ and its angular derivative vanishes, the $C^1$ convergence gives, for $r=\lambda_\alpha^t$,
\[
    \frac{r}{\sqrt{\epsilon}}\left|\partial_r u_\alpha-\partial_r\gamma_\alpha\right|+\frac{|\partial_\theta u_\alpha|}{\sqrt{\epsilon}}\longrightarrow0
\]
uniformly on $[t_1,t_2]\times\Theta$ for every $0<t_1<t_2<1$. On a half-annulus we use the same convergence for $\widehat{u}_\alpha$ to take the circular average.

At $r=\lambda_\alpha^t$ write
\[
    W_\alpha=r^{-2\epsilon} \bigl(\rho_\alpha^2r^2+ e^{-\varphi_\alpha}(|r\partial_ru_\alpha|^2+ |\partial_\theta u_\alpha|^2)\bigr)^\epsilon .
\]
The factor in parentheses lies between $c\epsilon$ and $C$ on compact subintervals of $(0,1)$. Raised to the power $\epsilon$, this factor tends uniformly to $1$, so $W_\alpha/\mu^t\to1$. Divide \eqref{eq:general-collar-weighted} by $\epsilon$. Since the angular term tends to zero and $F_\alpha(\lambda_\alpha^t)\to C_*\mu^{-t}$, we obtain uniformly on compact subintervals of $(0,1)$
\[
    \frac{r|\partial_r\gamma_\alpha|}{\sqrt{\epsilon}} =\sqrt{\frac{2C_*}{|\Theta|}}\,\mu^{-t}+o(1), \qquad W_\alpha\frac{r|\partial_r\gamma_\alpha|}{\sqrt{\epsilon}} \longrightarrow\sqrt{\frac{2C_*}{|\Theta|}}.
\]
Thus the constant in (1) is $c=\sqrt{2C_*/|\Theta|}$. Taking $s=0$ at $r=\lambda_\alpha^{t_*}$ and $ds/dr=|\partial_r\gamma_\alpha|$, we obtain
\[
    s(\lambda_\alpha^t)=T\sqrt{\epsilon}\int_t^{t_*}\left.\frac{r|\partial_r\gamma_\alpha|}{\sqrt{\epsilon}}\right|_{r=\lambda_\alpha^\tau}\,d\tau.
\]
For $1<\nu<\infty$, $\mu=1$ and $s(\lambda_\alpha^t)\to(t_*-t)c\log\nu$ uniformly on compact subintervals of $(0,1)$. For $\nu=\infty$ and $0<t_1<t_*<t_2<1$, $s(\lambda_\alpha^{t_1})\to+\infty$ and $s(\lambda_\alpha^{t_2})\to-\infty$. Thus the open limiting arc-length interval is $((t_*-1)c\log\nu,t_*c\log\nu)$ if $1<\nu<\infty$ and $\mathbb{R}$ if $\nu=\infty$.

Averaging the equation in $\theta$ and projecting onto the orthogonal complement of $\partial_r\gamma_\alpha$, we eliminate the term $-r^{-1}\partial_r\gamma_\alpha$. The remaining quadratic terms are $O(\epsilon/r^2)$, and the additional quasilinear term is $O(\epsilon^{3/2}/r^2)$. Dividing by the squared radial speed, which is comparable to $\epsilon/r^2$, gives a uniform curvature bound for the circular averages. By a diagonal argument, $\gamma_\alpha\to\gamma$ in $C^1(J)$ for every compact subinterval $J$ of the open limiting arc-length interval. Since $r|\partial_r\gamma_\alpha|\geq C^{-1}\sqrt{\epsilon}$ on the corresponding range of $t$,
\[
    \partial_s u_\alpha-\frac{d\gamma_\alpha}{ds}=\frac{\partial_r u_\alpha-\partial_r\gamma_\alpha}{|\partial_r\gamma_\alpha|}\longrightarrow0
\]
uniformly on $J\times\Theta$. Together with the angular estimate and the vanishing oscillation on circles or semicircles, this gives $u_\alpha\to\gamma$ in $C^1(J\times\Theta)$ and $|\dot\gamma|=1$. On a half-annulus, $u_\alpha(s,0),u_\alpha(s,\pi)\in\mathcal{K}$, so $\gamma$ lies in $\mathcal{K}$.

Since $W_\alpha\frac{r}{\sqrt{\epsilon}}\frac{ds}{dr}\to c$, the first variation argument in Proposition~\ref{prop: convergence 2} gives $\nabla^N_{\dot\gamma}\dot\gamma=0$ on a full annulus and $\nabla^{\mathcal{K}}_{\dot\gamma}\dot\gamma=0$ on a half-annulus. For $V$ supported in the interior of $J$, take $V_\alpha$ as in Lemma~\ref{lem: to thm morse semi}. Retaining the factor $\rho_\alpha^{2-2\alpha}$ in the calculation of the second variation there, we obtain
\[
    \frac{\delta^2 E_\alpha(u_\alpha)(V_\alpha,V_\alpha)}{\sqrt{\epsilon}}\longrightarrow
    |\Theta|\,c\left(\lim_{\alpha\searrow1}\rho_\alpha^{2-2\alpha}\right) I_\gamma(V,V).
\]
Polarization gives the bilinear formula in (1). Applying it to pairs of basis fields gives uniform convergence on bounded subsets of each fixed finite-dimensional space.

We next prove (2). Suppose $\nu<\infty$ and fix $R$ large and $\delta>0$ small. To estimate the length of $\gamma_\alpha$ on $R\lambda_\alpha<r<\delta$, choose $c_1>e^{1+c_0}$ large enough to include the enlarged intervals in \eqref{eq:general-collar-test}, and set
\[
    A_\alpha^*=\{R\lambda_\alpha/c_1<r<c_1\delta\},\qquad \mathcal{E}_\alpha^*=\int_{A_\alpha^*}|\nabla u_\alpha|^2\,dx .
\]
Choose $c>c_1$ large enough that the artificial end circles can be taken outside $A_\alpha^*$ with their fixed enlargements inside $\{R\lambda_\alpha/c<r<c\delta\}$. Write
\[
    e_{\mathrm{out},\alpha}(\delta) =\int_{\delta/c<r<c\delta}|\nabla u_\alpha|^2\,dx, \qquad e_{\mathrm{in},\alpha}(R) =\int_{R\lambda_\alpha/c<r<cR\lambda_\alpha} |\nabla u_\alpha|^2\,dx.
\]
$C^1$ convergence on the fixed component annuli gives the respective limits
\[
    \int_{\delta/c<r<c\delta}|\nabla v_{\mathrm{out}}|^2\,dx, \qquad \int_{R/c<r<cR}|\nabla v_{\mathrm{in}}|^2\,dx.
\]
The first tends to zero as $\delta\searrow0$, and the second as $R\nearrow\infty$, by removable extension of the adjacent components; a constant branching component contributes zero. If $\omega_\alpha(R,\delta)$ denotes the maximum energy of the enlarged dyadic annuli used in the test, including the annuli at both ends, then
\[
    \lim_{\delta\searrow0}\lim_{R\nearrow\infty} \limsup_{\alpha\searrow1}\omega_\alpha(R,\delta)=0.
\]
Choosing the artificial circles by coarea in the two end annuli and applying the same test gives
\begin{equation}\label{eq:general-collar-whole-angular}
    \int_{A_\alpha^*}r^{-2}|\partial_\theta u_\alpha|^2\,dx \le C\bigl[e_{\mathrm{out},\alpha}(\delta) +e_{\mathrm{in},\alpha}(R) +\sqrt{\omega_\alpha(R,\delta)}+\epsilon\bigr].
\end{equation}
Coarea bounds the two boundary terms by the two end energies. The quadratic target and reflection terms are bounded by $C\sqrt{\omega_\alpha}$ times the Dirichlet integral on the larger testing annulus, and the quasilinear error by $C\epsilon$ times the integral on its fixed enlargement. Both integrals are uniformly bounded.

For an upper estimate in \eqref{eq:general-collar-weighted}, drop the nonpositive integral over $D_r$ in $G_\alpha$ involving $\rho_\alpha^2W_\alpha e^{\varphi_\alpha}$, taking $\delta$ small enough that $1+x\cdot\nabla\varphi_\alpha/2>0$. The remaining errors are bounded by $C\rho_\alpha^2r^2+C\epsilon\rho_\alpha r$. Integrating in $dr/r$ and using the weight bounds yields, for $a<b$ with $\{a<r<b\}\subset A_\alpha^*$,
\begin{equation}\label{eq:general-collar-whole-energy}
    \int_{a<r<b}|\nabla u_\alpha|^2\,dx \le C\int_{a<r<b}r^{-2}|\partial_\theta u_\alpha|^2\,dx +C\epsilon\log(b/a)+C\rho_\alpha^2b^2 +C\epsilon\rho_\alpha b.
\end{equation}
Since $\nu<\infty$, $\epsilon T\to0$ and $\mu=1$. Apply \eqref{eq:general-collar-whole-energy} on $A_\alpha^*$ and use \eqref{eq:general-collar-whole-angular}. Since $\epsilon\log(c_1^2\delta/(R\lambda_\alpha))\to0$ for fixed $R,\delta$, the two end-energy limits give
\begin{equation}\label{eq:collar-vanishing}
    \lim_{\delta\searrow0}\lim_{R\nearrow\infty} \limsup_{\alpha\searrow1}\mathcal{E}_\alpha^*=0 .
\end{equation}
For any fixed $0<a<b<1$, the energy of $u_\alpha$ on $\lambda_\alpha^b<r<\lambda_\alpha^a$ tends to zero as $\alpha\searrow1$. Indeed, $\mu=1$, so $F$ is constant by \eqref{eq:limit-enclosed-energy}, and $W_\alpha$ is bounded below by a positive constant.

To estimate $L(\gamma_\alpha;R\lambda_\alpha<r<\delta)$, take $n_\alpha=\epsilon(1+|H_\alpha(\sqrt{\lambda_\alpha})|)$, independently of the center $r_0$ of each testing interval. By \eqref{eq:general-collar-scalar-oscillation}, $\epsilon\sup|H_\alpha|\le Cn_\alpha$ on $A_\alpha^*$. Taking the annular smallness threshold sufficiently small, \eqref{eq:general-collar-test} and \eqref{eq:general-collar-signed-annulus} imply, on every symmetric logarithmic interval,
\begin{equation}\label{eq:log-interval-differential}
    \mathcal{E}_\alpha(h)\le C \mathcal{E}_\alpha'(h)+Cn_\alpha(h+1).
\end{equation}
Let $L$ be the distance in the $y$-coordinate from $0$ to the nearer end of $A_\alpha^*$, minus $c_0$. Multiplying \eqref{eq:log-interval-differential} by an integrating factor and integrating from $k$ to $L$, we obtain
\begin{equation}\label{eq:log-interval-energy}
    \mathcal{E}_\alpha(k)\le C e^{-c(L-k)}\mathcal{E}_\alpha^*+Cn_\alpha(k+1).
\end{equation}
For $R\lambda_\alpha\leq r_0\leq\delta$ we have $L>1$. By Jensen's inequality, the Cauchy--Schwarz inequality and \eqref{eq:log-interval-energy} with $k=1$,
\[
    L(\gamma_\alpha;r_0e^{-1}<r<r_0e)\leq C\sqrt{\mathcal{E}_\alpha(1)}
    \leq C e^{-c(L-1)/2}\sqrt{\mathcal{E}_\alpha^*}+C\sqrt{n_\alpha}.
\]
Covering $R\lambda_\alpha<r<\delta$ by such intervals with centers one unit apart in the logarithmic coordinate and summing the geometric series from both ends, we obtain
\begin{equation}\label{eq:general-collar-whole-length}
    L(\gamma_\alpha;R\lambda_\alpha<r<\delta) \le C\sqrt{\mathcal{E}_\alpha^*}+CT\sqrt{n_\alpha}.
\end{equation}
On a half-annulus the same estimate follows from $|\partial_r\widehat{u}_\alpha(r,2\pi-\theta)|\leq C|\partial_r u_\alpha(r,\theta)|$ for $0\leq\theta\leq\pi$.

Suppose $\nu=1$. We claim that $T\sqrt{n_\alpha}\to0$. Otherwise, along a subsequence, $T\sqrt{n_\alpha}\ge c>0$, so $n_\alpha\ge c^2/T^2$. Since $T\sqrt{\epsilon}\to0$, the same subsequence satisfies $|H_\alpha(\sqrt{\lambda_\alpha})|\to\infty$. On each annulus or half-annulus $\lambda_\alpha^b<r<\lambda_\alpha^a$ with $0<a<b<1$ fixed, the energy tends to zero, as just proved, and \eqref{eq:general-collar-scalar-oscillation} gives $o(1)$ oscillation of $H_\alpha$ there. The argument leading to \eqref{eq:general-collar-preliminary-angular}--\eqref{eq:general-collar-normalized-angular} therefore applies at $r_0=\sqrt{\lambda_\alpha}$, since each exponential endpoint or metric error divided by $n_\alpha$ is at most $CT^2e^{-c'T}\to0$. As in the proof for $\nu>1$, the weighted and unweighted identities \eqref{eq:general-collar-weighted} and \eqref{eq:general-collar-unweighted} give incompatible limits for the energy on $r_0<r<2r_0$ divided by $\epsilon|H_\alpha(r_0)|$. Hence $T\sqrt{n_\alpha}\to0$. By \eqref{eq:general-collar-whole-length} and \eqref{eq:collar-vanishing},
\[
    \lim_{\delta\searrow0}\lim_{R\nearrow\infty}\limsup_{\alpha\searrow1}L(\gamma_\alpha;R\lambda_\alpha<r<\delta)=0.
\]
Since $|\gamma_\alpha(\delta)-\gamma_\alpha(R\lambda_\alpha)|$ is bounded by this length before passage to the limit, convergence on the two truncation circles and removable extension give $v_{\mathrm{out}}(0)=v_{\mathrm{in}}(\infty)$.

If $1<\nu<\infty$, the bound for $H_\alpha$ at $r=\sqrt{\lambda_\alpha}$ and \eqref{eq:general-collar-scalar-oscillation} give $\sup|H_\alpha|\le C$ on $A_\alpha^*$. Since $T\sqrt{\epsilon}\to\log\nu$, \eqref{eq:general-collar-whole-length} gives a uniform bound for the length of $\gamma_\alpha$. For $0<\tau<1/2$, write
\[
    L_{\mathrm{out},\alpha}=L(\gamma_\alpha;\lambda_\alpha^\tau<r<\delta),\qquad
    L_{\mathrm{in},\alpha}=L(\gamma_\alpha;R\lambda_\alpha<r<\lambda_\alpha^{1-\tau}).
\]
Summing \eqref{eq:log-interval-energy} as above on each of these two regions gives
\begin{equation}\label{eq:general-collar-end-lengths}
    L_{\mathrm{out},\alpha}+L_{\mathrm{in},\alpha} \le C\sqrt{\mathcal{E}_\alpha^*} +C\bigl(\tau T+O_{R,\delta}(1)\bigr)\sqrt{\epsilon}.
\end{equation}
By \eqref{eq:general-collar-end-lengths} and \eqref{eq:collar-vanishing},
\[
    \limsup_{\delta\searrow0}\limsup_{R\nearrow\infty}\limsup_{\alpha\searrow1}
    (L_{\mathrm{out},\alpha}+L_{\mathrm{in},\alpha})\leq C\tau\log\nu\longrightarrow0\quad\text{as }\tau\searrow0.
\]
Thus the segments corresponding to $\tau\leq t\leq1-\tau$ exhaust the limiting geodesic.

We estimate the distances from the averaged curve at $r=\lambda_\alpha^\tau$ and $r=\lambda_\alpha^{1-\tau}$ to $v_{\mathrm{out}}(0)$ and $v_{\mathrm{in}}(\infty)$, respectively, in the ambient Euclidean space. Uniform convergence on the fixed truncation circles gives the respective bounds
\[
    \left|\frac{1}{2\pi}\int_0^{2\pi} v_{\mathrm{out}}(\delta,\theta)\,d\theta-v_{\mathrm{out}}(0)\right| +o_\alpha(1)+L_{\mathrm{out},\alpha},
\]
\[
    \left|\frac{1}{2\pi}\int_0^{2\pi} v_{\mathrm{in}}(R,\theta)\,d\theta-v_{\mathrm{in}}(\infty)\right| +o_\alpha(1)+L_{\mathrm{in},\alpha}.
\]
On a half-annulus, we take the circular averages of the reflected component maps. The limiting values are the same points of $\mathcal{K}$. The two Euclidean norms tend to zero by removable extension. Taking $\alpha\searrow1$, then $R\nearrow\infty$, $\delta\searrow0$, and finally $\tau\searrow0$ in \eqref{eq:general-collar-end-lengths} identifies the outer and inner geodesic endpoints with $v_{\mathrm{out}}(0)$ and $v_{\mathrm{in}}(\infty)$, respectively.

In both cases of (2), changing the fixed truncations $R,\delta$ adds at most a uniformly bounded length by $C^1$ convergence on the intervening component annuli.

Finally, suppose $\nu=\infty$. By (1) and the limits of $s(\lambda_\alpha^{t_1})$ and $s(\lambda_\alpha^{t_2})$ for $t_1<t_*<t_2$, $\gamma$ is defined on $\mathbb{R}$ and $L(\gamma)=\infty$. Fix a finite-dimensional space of compactly supported fields on which $I_\gamma$ is negative definite. The supports of a basis lie in a common compact interval $J$. By (1), the matrix of $\delta^2 E_\alpha(u_\alpha)/\sqrt{\alpha-1}$ on the transported fields converges to a positive multiple of the matrix of $I_\gamma$. Hence the transported fields are linearly independent and span a negative space for all sufficiently small $\alpha-1$. This proves (3).
\end{proof}

\begin{prop}\label{prop:finite-tree-index}
Along the subsequence $u_{\alpha_k}$ for which bubble tree convergence holds, let $\{\gamma_p^1\}_p$ and $\{\gamma_q^2\}_q$ be finite families of compact segments of the limiting geodesics in $\mathcal{K}$ and $N$, respectively, given by Lemma~\ref{lem:general-collar}. Suppose that on each neck region the corresponding parameter intervals are pairwise disjoint.
\begin{enumerate}
    \item With the sums over all nonconstant sphere and disk bubbles, we have
    \[
        \mathcal{I}(u_0) +\sum_{i,j}\mathcal{I}(\psi_i^j) +\sum_{i,l}\mathcal{I}(\phi_i^l) +\sum_p\operatorname{Ind}_{\mathcal{K}}(\gamma_p^1) +\sum_q\operatorname{Ind}(\gamma_q^2) \leq\liminf_{k\to\infty}\mathcal{I}(u_{\alpha_k}).
    \]
    \item The same estimate holds for the full limiting geodesics of finite length obtained by exhaustion in Lemma~\ref{lem:general-collar}. For a concatenation, the common endpoint is fixed in both index forms.
\end{enumerate}
\end{prop}
\begin{proof}
For each component, choose a space of smooth variation fields on which the Hessian is negative definite and whose dimension equals the Morse index of the component map. Apply logarithmic cutoffs near every marked point, including child attachment points and the compactification point of each bubble. The cutoff argument in the proof of Theorem~\ref{thm:morse semi} preserves their dimensions and strict negativity. On each geodesic segment, density of compactly supported smooth fields in the fixed-endpoint $W^{1,2}$ space and continuity of the index form give a space of compactly supported smooth fields realizing the index of the segment. Fix all these spaces, cutoffs, and supports before letting $k\to\infty$.

By the calculation for the base map and the bubbles in the proof of Theorem~\ref{thm:morse semi} and the construction of variation fields in Lemma~\ref{lem:general-collar}, the pullback of $\delta^2 E_{\alpha_k}(u_{\alpha_k})$ by each transport is negative definite on its fixed finite-dimensional space for all sufficiently large $k$. The factors arising from dilation and the factor $\sqrt{\alpha_k-1}$ in the estimates on the neck regions are positive. For the bubbles, the upper bound in \eqref{eq:bubble-second-variation-bound} suffices even at branch points. Negative definiteness implies that each of the linear maps on variation fields is injective. By the separation of the scales and the choice of cutoffs, the fields associated with distinct components and geodesic segments have disjoint supports in $M$. Thus all mixed terms in \eqref{eq: second vari}, including the boundary integral, vanish. The Hessian is therefore negative definite on the direct sum of the transported spaces, whose dimension is the sum of the chosen dimensions. The resulting eventual lower bound for $\mathcal{I}(u_{\alpha_k})$ proves (1).

For (2), approximate a basis realizing the fixed-endpoint index of each finite geodesic by smooth fields compactly supported in its interior. The index form remains negative definite on their span. Applying (1) to compact segments containing these supports gives (2), with the common endpoint fixed in both index forms when two segments meet.
\end{proof}

\subsection{Bubble scales of global minimizers in a fixed homotopy class}
\label{subsec:minimizing-scale-control}

In Proposition~\ref{prop:minimizing-scale-control}, we estimate the rate at which the bubble scales of global minimizers tend to zero and show that all the limiting geodesics have finite length. To construct the comparison maps in Lemma~\ref{lem:minimizing-recovery-rate}, we join the limiting component maps by fixed smooth paths so that the resulting maps represent the prescribed homotopy class.

\begin{lemma}\label{lem:minimizing-recovery-rate}
Suppose the base map together with a fixed finite collection of sphere and disk bubbles, joined by fixed smooth paths, represents a homotopy class of maps $(M,\partial M)\to(N,\mathcal{K})$. The paths used on half-annuli are assumed to lie in $\mathcal{K}$.
\begin{enumerate}
    \item For every sufficiently small $\delta>0$, that class contains a smooth map $v$ satisfying
    \begin{align*}
        E(v)&\leq E(u_0)+\sum_{i,j}E(\psi_i^j) +\sum_{i,l}E(\phi_i^l)+C\delta,\\
        \log\bigl(1+\|\nabla_gv\|_{L^\infty}^2\bigr)&\leq C/\delta.
    \end{align*}
    Here the sums run over the fixed nonconstant components.
    \item In particular, for each $\alpha>1$ sufficiently close to $1$, there is a smooth competitor in the same class with
    \[
        E_\alpha(v)\leq E(u_0)+\sum_{i,j}E(\psi_i^j) +\sum_{i,l}E(\phi_i^l)+C\sqrt{\alpha-1}.
    \]
\end{enumerate}
The constant depends on the fixed component maps and paths.
\end{lemma}
\begin{proof}
Choose disjoint conformal disks or half-disks about the finitely many attachment points of each component. Use the auxiliary target metric constructed before \eqref{eq: second vari}. In its exponential coordinates about the value at an attachment point, cut the component map off to this value on the disk of radius $\delta/2$, keeping it unchanged outside radius $\delta$. The cutoff has derivative at most $C/\delta$. At distance $r$ from the attachment point, the expression of the smooth component map in these exponential coordinates has norm at most $Cr$ and bounded derivative. Thus the modified derivative is uniformly bounded, and the change in Dirichlet energy is at most $C\delta^2$. At a boundary attachment, $\mathcal{K}$ is totally geodesic for the auxiliary metric, so radial contraction in these coordinates keeps the boundary values in $\mathcal{K}$ throughout the cutoff homotopy. In the coordinate at the root of a sphere or disk component, the same construction makes the map constant outside radius $2/\delta$ in its plane or half-plane parametrization, with the same energy error.

Give the base scale one and choose each child scale smaller than its parent scale by the factor $e^{-1/\delta}$. Since the tree is finite, every scale lies between $e^{-C/\delta}$ and one. A connecting annulus has outer radius comparable to the parent scale times $\delta$, and inner radius comparable to the child scale divided by $\delta$. Its logarithmic modulus is therefore $\delta^{-1}+2\log\delta+O(1)\geq(2\delta)^{-1}$ for small $\delta$. Choose a smooth parametrization $\gamma:[0,1]\to N$ of the fixed attaching path that is constant near both endpoints. On a full annulus with radii $r_0<r_1$, use $\gamma(\log(r/r_0)/\log(r_1/r_0))$. Its Dirichlet energy is
\[
    \frac{\pi}{\log(r_1/r_0)}\int_0^1|\dot{\gamma}|^2\,ds \leq C\delta.
\]
On a half-annulus, the coefficient is $\pi/2$ in place of $\pi$ and the path lies in $\mathcal{K}$. Since the paths are constant near their endpoints, they join smoothly to the modified component maps.

When a sphere is attached at a boundary point, insert a constant half-disk component with value in $\mathcal{K}$. A half-annulus carries its path in $\mathcal{K}$, and a full annulus about an interior point of that half-disk carries the path in $N$ leading to the sphere component. The intervening region is constant. Further constant components separate clusters with several children. Each insertion uses disjoint full disks or half-disks and an additional exponential scale, so the same modulus estimate applies. These insertions retain the original surface $M$ and realize the prescribed component maps and paths in their original homotopy class.

Conformal invariance of the Dirichlet energy identifies the energy on each rescaled component with its energy in the component coordinates. There are finitely many cutoff errors and annular energies, which proves the first estimate. The derivatives of the rescaled maps away from the connecting annuli are bounded by a fixed power of $\delta^{-1}$ divided by the corresponding scale. Derivatives of a path on an annulus are bounded by $C/(r\log(r_1/r_0))$. The smallest scale is at least $e^{-C/\delta}$, so all these derivatives are bounded by $e^{C/\delta}$. The conformal factors of the fixed source metric are uniformly bounded on the chosen coordinates. Thus $\log(1+\|\nabla_g v\|_{L^\infty}^2)\leq C/\delta$, which completes the proof of (1).

For every $t\geq0$, the elementary inequality
\[
    (1+t)^\alpha-1 =\alpha\int_0^t(1+s)^{\alpha-1}\,ds \leq\alpha(1+t)^{\alpha-1}t
\]
therefore gives
\[
    E_\alpha(v)\leq\alpha e^{C(\alpha-1)/\delta}E(v).
\]
Taking $\delta=\sqrt{\alpha-1}$ in this inequality and using (1), we obtain (2).
\end{proof}

\begin{prop}\label{prop:minimizing-scale-control}
Suppose that each $u_\alpha$ globally minimizes $E_\alpha$ in a fixed nonempty homotopy class of smooth maps $(M,\partial M)\to(N,\mathcal{K})$. Along any subsequence for which bubble tree convergence holds, we have the following conclusions, where the limits $\nu$ are taken along a common further subsequence.
\begin{enumerate}
    \item For every nonconstant bubble of scale $\lambda_\alpha$ in the original surface coordinates,
    \[
        \sqrt{\alpha-1}\,\log\frac{1}{\lambda_\alpha}\leq C,\qquad \nu=\lim_{\alpha\searrow1}\lambda_\alpha^{-\sqrt{\alpha-1}}<\infty,
    \]
    with $C$ independent of $\alpha$ and the bubble.
    \item All limiting neck geodesics have finite length.
    \item The energy identity \eqref{eq:Main Theorem 1 ide} holds.
\end{enumerate}
\end{prop}

\begin{proof}
Write $\mathfrak{c}$ for the fixed homotopy class of smooth maps $(M,\partial M)\to(N,\mathcal{K})$. For every $v\in\mathfrak{c}$,
\[
    \inf_{w\in\mathfrak{c}}E(w)\leq E(u_\alpha)\leq E_\alpha(u_\alpha)\leq E_\alpha(v).
\]
Since $E_\alpha(v)\to E(v)$, taking the upper limit and then the infimum over these competitors gives
\begin{equation}\label{eq:minimizing-basic-limit}
    E(u_\alpha),\ E_\alpha(u_\alpha) \longrightarrow\inf_{v\in\mathfrak{c}}E(v).
\end{equation}

We first choose the fixed finite tree required by Lemma~\ref{lem:minimizing-recovery-rate}. Consider the finite bubble tree in Subsection~\ref{subsec:finite-tree}, including the constant components. Choose fixed truncations of the component maps so that their traces are contained in small normal balls about their attachment values. By the small-energy estimates on the neck regions, the oscillation of $u_\alpha$ on each circle or semicircle is uniformly small. Fix one such $u_\alpha$ with $\alpha$ sufficiently close to $1$. Contract the image of each circle in an annulus to $u_\alpha(r,0)$, using short geodesics. On a half-annulus, contract the image of each semicircle to $u_\alpha(r,0)\in\mathcal{K}$. Use the auxiliary target metric constructed before \eqref{eq: second vari}; its short geodesics between nearby points of $\mathcal{K}$ remain in $\mathcal{K}$. The contractions therefore preserve the condition $u(\partial M)\subset\mathcal{K}$ at both endpoints of each semicircle. The remaining radial path lies in $N$ on an annulus and in $\mathcal{K}$ on a half-annulus. At the transition from a half-annulus to an annulus, contract the image of the transition region in a small normal ball. Equivalently, retain a constant disk component there.

On each end annulus the chosen map and the limiting component take values in one small convex ball about the attachment value. Cut the component off to that value there, as in Lemma~\ref{lem:minimizing-recovery-rate}, and join it to the endpoint of the radial path by a short geodesic in the same ball. At an end of a half-annulus both points lie in $\mathcal{K}$, as does their joining path. The resulting map on $M$ is uniformly close to the chosen map. On the truncated components this follows from uniform convergence, on the neck regions from the oscillation estimate on circles and semicircles, and on the end annuli and transition regions from the diameters of their normal balls. Compactness and total geodesy give a uniform closeness threshold under which the short auxiliary geodesic joining two points of $\mathcal{K}$ lies in $\mathcal{K}$. With all the preceding errors below this threshold and the injectivity radius of $N$, the pointwise short-geodesic homotopy on $M$ preserves the boundary constraint. Smoothing the finitely many path corners relative to their endpoints gives fixed smooth paths representing $\mathfrak{c}$ together with the limiting component maps.

Applying Lemma~\ref{lem:minimizing-recovery-rate}(1) to this fixed tree and letting $\delta$ tend to zero shows that $\inf_{v\in\mathfrak{c}}E(v)$ is at most the sum of its limiting component energies. Conversely, we choose compact subsets of the component domains away from the attachment points whose images under the rescalings are pairwise disjoint in $M$. By $C^1$ convergence on these subsets and \eqref{eq:minimizing-basic-limit}, we obtain the reverse inequality by exhaustion. Hence
\[
    \inf_{v\in\mathfrak{c}}E(v)=E(u_0)+\sum_{i,j}E(\psi_i^j)+\sum_{i,l}E(\phi_i^l).
\]
Lemma~\ref{lem:minimizing-recovery-rate}(2) provides competitors in the same class whose $\alpha$-energy is at most $\inf_{v\in\mathfrak{c}}E(v)+C\sqrt{\alpha-1}$. Global minimality and $E(u_\alpha)\geq\inf_{v\in\mathfrak{c}}E(v)$ therefore yield the quantitative estimate
\begin{equation}\label{eq:minimizing-energy-excess}
    0\leq E_\alpha(u_\alpha)-E(u_\alpha) \leq C\sqrt{\alpha-1}.
\end{equation}

Fix a nonconstant bubble and denote its rescaling center and scale in the original coordinates by $x_\alpha$ and $\lambda_\alpha$. Choose a disk $D_r(x)$ compactly contained in the rescaled domain, away from all further concentration points and from the boundary if it is a disk bubble, on which the norm of the differential of the limiting bubble is bounded below by a positive constant. $C^1$ convergence on the rescaled disk and the bounded conformal factor imply, on the corresponding region $x_\alpha+\lambda_\alpha D_r(x)$ of $M$,
\[
    |\nabla_g u_\alpha|^2\geq c\lambda_\alpha^{-2}, \qquad E(u_\alpha;x_\alpha+\lambda_\alpha D_r(x))\geq c
\]
for a fixed $c>0$. Such a disk also exists for a disk bubble, since its differential is nonzero at some interior point.

For every $e\geq0$,
\begin{align*}
    (1+e)^\alpha-1-e &=(1+e)\big((1+e)^{\alpha-1}-1\big)\\
    &\geq(\alpha-1)(1+e)\log(1+e)\\
    &\geq(\alpha-1)e\log(1+e).
\end{align*}
Taking $e=|\nabla_g u_\alpha|^2$ and integrating over $x_\alpha+\lambda_\alpha D_r(x)$, we obtain
\begin{align*}
    E_\alpha(u_\alpha)-E(u_\alpha) &\geq(\alpha-1) \left(2\log\frac{1}{\lambda_\alpha}-C\right) E(u_\alpha;x_\alpha+\lambda_\alpha D_r(x))\\
    &\geq c(\alpha-1)\log\frac{1}{\lambda_\alpha}-C(\alpha-1).
\end{align*}
Together with \eqref{eq:minimizing-energy-excess}, this proves
\[
    \sqrt{\alpha-1}\,\log\frac{1}{\lambda_\alpha}\leq C.
\]
In particular $\lambda_\alpha^{-\sqrt{\alpha-1}}\leq e^C$. Since there are only finitely many bubbles, the estimate holds simultaneously for all their scales after increasing $C$. Passing to a common subsequence, we obtain $\nu\leq e^C$ at every nonconstant bubble scale. This proves (1).

After successively deleting terminal constant components other than the base, choose a nonconstant descendant of each edge, allowing the child itself. With base scale one, its absolute scale is no larger than the absolute child scale, which is no larger than the child-to-parent scale ratio. Hence the bound on $\sqrt{\alpha-1}\log(1/\lambda_\alpha)$ also holds for each relative scale. Lemma~\ref{lem:general-collar}(2) then gives finite length for each limiting geodesic, including both segments of a concatenation. Combining the formula for $\inf_{v\in\mathfrak{c}}E(v)$ above with \eqref{eq:minimizing-basic-limit} gives \eqref{eq:Main Theorem 1 ide}.
\end{proof}

\subsection{Finite length of the limiting geodesics and the energy identity}\label{subsec:minimizing proof}

Under either of the two additional hypotheses of Theorem~\ref{Main Theorem 1}, we prove that all the limiting geodesics have finite length and obtain the energy identity~\eqref{eq:Main Theorem 1 ide}.

\begin{proof}[\textbf{Proof of Theorem~\ref{Main Theorem 1}}]
The convergence to the base map and the formation of finitely many bubbles follow from \cite[Theorem~1.1]{JostLiuZhu2022}. The construction in Subsection~\ref{subsec:finite-tree} gives finitely many neck regions. On each of these neck regions we first fix $t_*\in(0,1)$ as in Lemma~\ref{lem:general-collar} and then pass to a common subsequence for the limits $\mu,\nu$ and the limiting curves. By Lemma~\ref{lem:general-collar}, on each annulus or half-annulus with nonconstant limit the maps converge in $C^1$ on compact subintervals of the open arc-length interval to a unit-speed geodesic in $N$ or an intrinsic unit-speed geodesic of $\mathcal{K}$, respectively. The endpoints of each finite-length geodesic are the attachment values of the adjacent components. Thus, when the limiting geodesics on a boundary half-annulus and the adjacent interior annulus both have finite length, they meet at the value of the intervening constant disk in $\mathcal{K}$. If the concentration set is empty, smooth convergence on the whole surface proves the energy identity directly. We therefore consider the two alternatives in the theorem when bubbling occurs.

\noindent\textbf{Case (1): Global minimizers in a fixed homotopy class.}\par
\noindent By Proposition~\ref{prop:minimizing-scale-control}(2)--(3), all limiting neck geodesics have finite length and the energy identity \eqref{eq:Main Theorem 1 ide} holds.

\noindent\textbf{Case (2): Uniformly bounded Morse index and positive Ricci curvature.}\par
\noindent We have $k\geq2$, since the Ricci tensor vanishes in dimension one. By compactness, choose $\kappa>0$ such that both Ricci tensors are bounded below by $\kappa$ times their respective metrics. Along a unit-speed geodesic $\gamma:[0,l]\to N$, choose parallel orthonormal normal fields $V_1,\ldots,V_{n-1}$. The index forms satisfy
\begin{align*}
    \sum_{i=1}^{n-1}I_\gamma \bigl(\sin(\pi s/l)V_i,\sin(\pi s/l)V_i\bigr) &=(n-1)\int_0^l\left|\frac{d}{ds}\sin(\pi s/l)\right|^2\,ds\\
    &\quad-\int_0^l\sin^2(\pi s/l) \operatorname{Ric}_N(\dot{\gamma},\dot{\gamma})\,ds\\
    &\leq\frac{(n-1)\pi^2}{2l}-\frac{\kappa l}{2}.
\end{align*}
Thus a segment longer than $\pi\sqrt{(n-1)/\kappa}$ has a negative direction. By density it can be chosen smooth and compactly supported in the open segment. The same argument in $\mathcal{K}$ uses $k-1$ normal fields and the threshold $\pi\sqrt{(k-1)/\kappa}$.

Suppose $\nu=\infty$ on some neck region. Lemma~\ref{lem:general-collar}(3) gives a geodesic of infinite length in $N$ or an intrinsic geodesic of infinite length in $\mathcal{K}$. Choose pairwise disjoint compact intervals in the arc-length parameter, each longer than the corresponding threshold, with the number of intervals exceeding the uniform Morse index bound. Choosing on each segment a compactly supported variation field on which the index form is negative and applying Proposition~\ref{prop:finite-tree-index}(1), we obtain a lower bound for $\liminf_{\alpha\searrow1}\mathcal{I}(u_\alpha)$ equal to the number of segments. This contradicts the uniform index bound.

Consequently $\nu<\infty$ for the ratio of the two scales on each neck region. The scale of each nonconstant bubble is, up to a bounded positive factor, the product of the relative scales on its finite path from the base. Taking $-\sqrt{\alpha-1}$ times the logarithm shows that its absolute parameter $\nu$ is finite as well. Hence $\mu=1$ at every bubble scale. In the generalized energy identity \cite[Theorem 1.1]{JostLiuZhu2022}, the coefficient of each bubble energy is $\mu^2=1$. With the normalization \eqref{eq:alpha energy 1}, the domain-area term is subtracted and the identity gives the limit of $E_\alpha(u_\alpha)$ in \eqref{eq:Main Theorem 1 ide}. The Dirichlet energies have the same limit. Exhausting the components away from their attachment points and using $C^1$ convergence on the corresponding disjoint regions in the rescaled coordinates, we obtain the corresponding lower bound for $\liminf E(u_\alpha)$, and $E(u_\alpha)\le E_\alpha(u_\alpha)$ gives the upper bound. Lemma~\ref{lem:general-collar}(2) implies that every limiting geodesic has finite length.
\end{proof}

%%%%%%%%%%%%%%%%%%%%%%%%%%%%%%%%%%%%%%%%%%%%%%%%%%%%
\vskip0.5cm
\section{Energy loss and limiting geodesics of infinite length}
\label{sec:energy-loss-infinite-necks}
%%%%%%%%%%%%%%%%%%%%%%%%%%%%%%%%%%%%%%%%%%%%%%%%%%%%
In this section, we prove Theorem~\ref{thm:energy-loss-and-infinite-necks} by constructing examples on the unit round upper hemisphere, with a fixed target manifold and supporting submanifold in each example. In Subsection~\ref{subsec:examples-reflected}, the energy identity fails, while in Subsection~\ref{subsec:ambient-infinite-neck}, the energy identity holds and the limiting geodesic in $N$ has infinite length. In Subsection~\ref{subsec:examples-support}, at least one limiting intrinsic geodesic of $\mathcal{K}$ has infinite length and no interior annular neck region occurs after the deletions described in the footnote to Theorem~\ref{thm:energy-loss-and-infinite-necks}(2)(b). In Subsection~\ref{subsec:examples-both}, both types of limiting geodesics of infinite length occur in the same bubble tree. We use the energy normalization in \eqref{eq:alpha energy 1} and the generalized energy identity in \cite[Theorem~1.1]{JostLiuZhu2022}.

\subsection{Location of a single concentration point on the hemisphere}
\label{subsec:hemisphere-single-concentration}

We consider a sequence of $\alpha$-harmonic maps from the unit round upper hemisphere with free boundary on $\mathcal{K}$. We assume that the base map is constant and that there is exactly one concentration point. A domain variation of $E_\alpha$ locates this point at the north pole.

\begin{lemma}\label{lem:hemisphere-single-concentration}
Let $M=\{(x,y,z)\in\mathbb{S}^2:z\geq0\}$ carry the unit round metric $g$, and let $\mathcal{K}$ be a closed smooth submanifold of a closed Riemannian manifold $N$. Suppose that $\alpha_j>1$, $\alpha_j\to1$, and that $u_j:(M,\partial M)\to(N,\mathcal{K})$ are smooth $\alpha_j$-harmonic maps with free boundary on $\mathcal{K}$ and $\sup_j E_{\alpha_j}(u_j)<\infty$. If the base map is constant and $\mathscr{S}=\{p\}$ with a nonconstant bubble at $p$, then $p=(0,0,1)$.
\end{lemma}

\begin{proof}
For $\alpha>1$, put $\epsilon=\alpha-1$ and define, for $s\geq0$,
\[
    P_\alpha(s) =\alpha s(1+s)^{\alpha-1}-\bigl((1+s)^\alpha-1\bigr) =\epsilon s(1+s)^\epsilon-\bigl((1+s)^\epsilon-1\bigr).
\]
Let $u$ be a critical point of $E_\alpha$ with free boundary on $\mathcal{K}$, and write $e=|du|_{g}^2$. If $X$ is a conformal vector field tangent to $\partial M$, its flow $\phi_t$ preserves $\partial M$, so $u\circ\phi_t$ is an admissible variation. Differentiation and integration by parts give
\[
    0=\left.\frac{d}{dt}E_\alpha(u\circ\phi_t)\right|_{t=0} =\frac{1}{2}\int_M P_\alpha(e)\operatorname{div}_{g}X\,dV_{g}.
\]
Here the boundary term vanishes because $X$ is tangent to $\partial M$, and the conformal identity $\mathcal{L}_Xg=(\operatorname{div}_{g}X)g$ gives the last expression. The vector fields $\nabla_{g}x$ and $\nabla_{g}y$ are tangent to the equator and satisfy
\[
    \nabla_{g}^2x=-xg,\qquad \nabla_{g}^2y=-yg.
\]
Consequently, setting $e_j=|du_j|_g^2$, we obtain
\begin{equation}\label{eq:hemisphere-moments}
    \int_M x\,\frac{P_{\alpha_j}(e_j)}{\alpha_j-1}\,dV_{g} =\int_M y\,\frac{P_{\alpha_j}(e_j)}{\alpha_j-1}\,dV_{g}=0.
\end{equation}

Since $P_\alpha(0)=0$ and $P_\alpha'(s)=\alpha\epsilon s(1+s)^{\epsilon-1}\geq0$, we obtain
\[
    0\leq\frac{P_\alpha(s)}{\epsilon} \leq s(1+s)^\epsilon\leq(1+s)^\alpha-1.
\]
Thus the positive measures
\[
    d\eta_j=\frac{P_{\alpha_j}(e_j)}{\alpha_j-1}\,dV_{g}
\]
have uniformly bounded mass. After passing to a subsequence, they converge weakly to a positive measure $\eta$ on $M$. Smooth convergence to the constant base map on compact subsets of $M\setminus\{p\}$, including the boundary, implies that $\eta=m\delta_p$ for some $m\geq0$.

To see that $m>0$, choose a compact subset of positive area in the interior of the domain of a nonconstant bubble, away from further concentration points, on which the norm of the differential of the bubble is bounded away from zero. The rescaled maps converge in $C^1$ there. If $\lambda_j\to0$ is the bubble scale and $\Omega_j$ is the corresponding subset in $M$, then
\[
    e_j\geq C^{-1}\lambda_j^{-2}\quad\hbox{on }\Omega_j, \qquad \lim_j\int_{\Omega_j}e_j\,dV_{g}>0.
\]
For $s>0$,
\[
    \frac{P_\alpha(s)}{\epsilon s(1+s)^\epsilon} =1-\frac{1-(1+s)^{-\epsilon}}{\epsilon s} \geq1-\frac{\log(1+s)}{s}.
\]
The right-hand side tends uniformly to $1$ on $\Omega_j$ for $s=e_j$, since $e_j\geq C^{-1}\lambda_j^{-2}\to\infty$ there. Together with $(1+e_j)^{\alpha_j-1}\geq1$, this gives
\[
    \liminf_j\eta_j(\Omega_j) \geq\lim_j\int_{\Omega_j}e_j\,dV_{g}>0.
\]
Since $\eta_j(M)\to m$, we conclude that $m>0$. Passing to the limit in \eqref{eq:hemisphere-moments}, we obtain $mx(p)=my(p)=0$. Hence $x(p)=y(p)=0$, and the only such point in $M$ is $(0,0,1)$.
\end{proof}

\subsection{Failure of the energy identity for minimizers in distinct homotopy classes}
\label{subsec:examples-reflected}

In this subsection, we construct a sequence of $\alpha$-harmonic maps with free boundary for which the energy identity fails as $\alpha\searrow1$. We minimize $E_\alpha$ in distinct free homotopy classes of maps into the double of a punctured flat torus.

Let $Y=\mathbb{R}^3/(2\pi\mathbb{Z})^3$ be flat, choose $0<r<\pi/(4\sqrt{3}+2)$, and let $N$ be the double of $Y\setminus B_r(p)$. Following \cite[Section~3A]{Li2015107}, we write a tubular neighborhood of the common boundary as
\[
    T=\mathbb{S}^2\times\left(-\log(\pi/r),\log(\pi/r)\right), \qquad h=\psi(t)\left(g_{\mathbb{S}^2}+dt^2\right),
\]
where $\psi$ is smooth, positive and even, $\psi(t)=r^2e^{2|t|}$ for $|t|\geq\log2$, and $\psi'(t)>0$ for $0<t<\log2$. Outside $T$, retain the flat metrics. The map $\rho$ interchanging the two copies is an isometric involution, with $\rho(y,t)=(y,-t)$ on $T$. Its fixed set $\mathcal{K}=\mathbb{S}^2\times\{0\}$ is a closed, totally geodesic surface with round metric $\psi(0)g_{\mathbb{S}^2}$. Put
\[
    c=4\pi\psi(0),\qquad H=\pi(\pi-2r)^2.
\]
Then $3c<48\pi r^2<H$. By \cite[Lemmas~3.2--3.3]{Li2015107}, every nonconstant harmonic sphere with energy less than $H$ meets $\mathbb{S}^2\times(-\log2,\log2)$ and misses the outer boundary of $T$. Its image therefore lies in $T$, and hence in $\mathcal{K}$ by \cite[Lemma~3.1]{Li2015107}. Its energy is a positive integral multiple of $c$ by \cite[Corollary~3.4]{Li2015107}. Throughout this subsection, $M$ is the fixed round upper hemisphere.

\begin{prop}\label{prop:reflected-target-classes}
Every harmonic disk in $N$ with free boundary on $\mathcal{K}$ and energy less than $H/2$ is constant. Moreover, there are distinct free homotopy classes $C_j$ of maps $(M,\partial M)\to(N,\mathcal{K})$ such that
\[
    \inf\{E(w):w\in C_j\text{ is smooth}\}\leq c.
\]
\end{prop}

\begin{proof}
Let $v$ be such a disk, and let $R$ denote equatorial reflection of $\mathbb{S}^2$. Define the double of $v$ by $V=v$ on $M$ and $V=\rho\circ v\circ R$ on the lower hemisphere. Along the equator, $dv(T\partial M)\subset T\mathcal{K}$ and $dv(\nu)\perp T\mathcal{K}$. Since $d\rho$ is $+1$ on $T\mathcal{K}$ and $-1$ on its normal bundle, the first derivatives match. Integration by parts shows that $V$ is weakly harmonic. Thus $V$ is a smooth harmonic sphere with $E(V)=2E(v)<H$. If $V$ is nonconstant, the classification of harmonic spheres of energy less than $H$ gives $V(\mathbb{S}^2)\subset \mathcal{K}$. Hence $V\circ R=V$, so its degree into $\mathcal{K}$ is zero. A nonconstant harmonic map between round $2$-spheres is a branched conformal covering and has nonzero degree, a contradiction.

To construct the free homotopy classes, set $G=\pi_1(N)=\mathbb{Z}^3*\mathbb{Z}^3$ and choose an infinite-order element $a$ in the first factor. Fix a lift $\mathcal{K}_0$ of $\mathcal{K}$ in the universal cover $\widetilde{N}$ and write $\mathcal{K}_g=g\mathcal{K}_0$ for its deck translates, so $\mathcal{K}_{\mathrm{id}}=\mathcal{K}_0$. These lifts have trivial stabilizers, and
\[
    H_2(\widetilde{N};\mathbb{Z})=\bigoplus_{g\in G}\mathbb{Z} e_g, \qquad H_2(\widetilde{N},\mathcal{K}_0;\mathbb{Z}) =\left(\bigoplus_{g\in G}\mathbb{Z} e_g\right)/\mathbb{Z} e_{\mathrm{id}}, \qquad e_g=[\mathcal{K}_g].
\]
Indeed, each lifted punctured torus is $\mathbb{R}^3$ with a locally finite family of open balls removed. Excision for the pair consisting of $\mathbb{R}^3$ and this complement identifies the relative $H_3$ with the direct sum of the groups $H_3(\overline{B},\partial B;\mathbb{Z})$ of the removed balls. The boundary homomorphism therefore identifies the $H_2$ of the complement with the free abelian group on its boundary sphere classes. The adjacency graph of the lifts is the tree of the free product $\mathbb{Z}^3*\mathbb{Z}^3$. Mayer--Vietoris identifies the two boundary generators at each joining sphere and imposes no relation between distinct spheres; compact chains involve only finitely many pieces. The formula for the relative homology group follows from the long exact sequence of the pair $(\widetilde{N},\mathcal{K}_0)$.

Every map $w:(M,\partial M)\to(N,\mathcal{K})$ has a unique lift whose boundary lies in $\mathcal{K}_0$, since $M$ is simply connected and $\mathcal{K}_0\to\mathcal{K}$ is a diffeomorphism. Thus
\[
    I(w)=\widetilde{w}_*[M,\partial M] \in H_2(\widetilde{N},\mathcal{K}_0;\mathbb{Z})
\]
is invariant under homotopies through maps $(M,\partial M)\to(N,\mathcal{K})$, since the lift of each such homotopy maps $\partial M\times[0,1]$ into $\mathcal{K}_0$. Fix $q\in\mathcal{K}$ and its lift $\widetilde{q}\in\mathcal{K}_0$. For $j\geq1$, choose a smooth loop $\gamma_j$ in $N$ based at $q$, constant near its endpoints, whose lift from $\widetilde{q}$ ends at $a^j\widetilde{q}$. Attach a degree-one sphere in $\mathcal{K}$ to the inner end of a radial annulus following $\gamma_j$, and keep the outer boundary constant at $q$. The lifted sphere has degree one in $\mathcal{K}_{a^j}$, oriented by projection to $\mathcal{K}$. Thus the resulting homotopy class $C_j$ satisfies $I(C_j)=e_{a^j}$ modulo $\mathbb{Z} e_{\mathrm{id}}$. The invariants are nonzero and distinct. For $L>0$, map the annulus $e^{-L}\leq|z|\leq1$ in conformal disk coordinates by $\gamma_j(\log(1/|z|)/L)$. Its energy is
\[
    \frac{\pi}{L}\int_0^1|\gamma_j'(s)|^2\,ds.
\]
Let $F:\mathbb{S}^2\to\mathcal{K}$ be a degree-one conformal diffeomorphism. In a stereographic chart centered at $F^{-1}(q)$, write $F=\exp_q X$ using the exponential map of $\mathcal{K}$. Multiply $X$ by a smooth radial cutoff that vanishes on the coordinate disk of radius $\varepsilon$, equals one outside the disk of radius $2\varepsilon$, and has gradient bounded by $C/\varepsilon$. On the latter disk $|X|\leq C\varepsilon$ and $|dX|\leq C$. The modified map therefore has uniformly bounded derivative, and its energy differs from $E(F)=c$ by $O(\varepsilon^2)$. Remove the concentric disk of radius $\varepsilon/2$ and conformally identify its complement in $\mathbb{S}^2$ with the inner disk of the annulus. Both maps equal $q$ near the joining circle, and the cutoff preserves the degree. The resulting smooth map belongs to $C_j$. Consequently,
\[
    \inf\{E(w):w\in C_j\text{ is smooth}\}\leq c+C\varepsilon^2+\frac{\pi}{L}\int_0^1|\gamma_j'(s)|^2\,ds.
\]
Letting $L\to\infty$ and then $\varepsilon\to0$ gives the desired bound.
\end{proof}

For $\alpha>1$, write
\[
    m_j(\alpha)=\inf_{w\in C_j\cap W^{1,2\alpha}(M,N;\mathcal{K})}E_\alpha(w),
\]
and denote a minimizer by $u_{\alpha,j}$.

\begin{theorem}\label{thm:free-boundary-energy-defect}
There exist $\alpha_j\searrow1$ and strictly increasing integers $k_j$ such that the minimizers $u_{\alpha_j}:=u_{\alpha_j,k_j}$ have the following properties.
\begin{enumerate}
    \item Each $u_{\alpha_j}$ is a smooth $\alpha_j$-harmonic map from $M$ to $N$ with free boundary on $\mathcal{K}$, and
    \[
        \mathcal{I}(u_{\alpha_j})=0,\qquad E_{\alpha_j}(u_{\alpha_j})=\frac{3c}{2}.
    \]
    \item After passing to a subsequence, $u_0$ is constant and the only nonconstant bubble is a sphere bubble $\psi_1^1$ with $E(\psi_1^1)=c$. In particular,
    \begin{align*}
        \lim_{j\to\infty}E_{\alpha_j}(u_{\alpha_j})-E(u_0)-E(\psi_1^1)&=\frac{c}{2},\\
        \liminf_{j\to\infty}E(u_{\alpha_j})-E(u_0)-E(\psi_1^1)&\geq\left(\sqrt{3/2}-1\right)c>0.
    \end{align*}
\end{enumerate}
\end{theorem}

\begin{proof}
For fixed $\alpha>1$, a minimizing sequence is bounded in $W^{1,2\alpha}$. A subsequence converges weakly in $W^{1,2\alpha}$ and uniformly on $M$. Two sufficiently close maps $(M,\partial M)\to(N,\mathcal{K})$ are homotopic through short geodesics, which stay in $\mathcal{K}$ on the boundary because $\mathcal{K}$ is totally geodesic. The limit therefore lies in $C_j$, and weak lower semicontinuity gives $u_{\alpha,j}$. Every admissible variation stays in $C_j$ for small parameter values. Hence $u_{\alpha,j}$ is critical and has Morse index zero among all free boundary variations. Double $u_{\alpha,j}$ by equatorial reflection on $\mathbb{S}^2$ and the target involution $\rho$ of Proposition~\ref{prop:reflected-target-classes}. Both are isometries, and the fixed subspace of $d\rho$ on $\mathcal{K}$ is $T\mathcal{K}$. The first variation of the double is invariant under simultaneous reflection. Averaging an arbitrary variation field with its reflection gives a field tangent to $\mathcal{K}$ on the equator, and its first variation is twice that of its restriction to $M$. Thus the double is weakly $\alpha$-harmonic and is smooth by \cite[Proposition~2.3]{sacks1981existence}. Its restriction satisfies $du_{\alpha,j}(\nu)\perp T\mathcal{K}$.

Smooth comparison maps from Proposition~\ref{prop:reflected-target-classes} give $\limsup_{\alpha\searrow1}m_j(\alpha)\leq c$. For fixed $\alpha>1$, we have $m_j(\alpha)\to\infty$ as $j\to\infty$. Otherwise the corresponding minimizers would be bounded in $W^{1,2\alpha}$ along a subsequence and have a uniformly convergent subsequence, contradicting the distinctness of the classes $C_j$. Each $m_j$ is continuous on $(1,\infty)$. Indeed, for $\alpha_*>1$, the smoothness of $u_{\alpha_*,j}$ gives $m_j(\alpha)\leq E_\alpha(u_{\alpha_*,j})\to m_j(\alpha_*)$ as $\alpha\to\alpha_*$. For lower semicontinuity at $\alpha_*>1$, take $\alpha_i\to\alpha_*$ realizing a finite lower limit of the minimum values. For fixed $1<\beta_0<\alpha_*$ and all large $i$, $E_{\beta_0}(u_{\alpha_i,j})\leq m_j(\alpha_i)$. Hence a subsequence converges weakly in $W^{1,2\beta_0}$ and uniformly on $M$ to a map $w\in C_j$. For every $\beta_0<\beta<\alpha_*$, monotonicity and weak lower semicontinuity give $E_\beta(w)\leq\liminf_i m_j(\alpha_i)$. Letting $\beta\uparrow\alpha_*$ by monotone convergence gives $m_j(\alpha_*)\leq E_{\alpha_*}(w)\leq\liminf_i m_j(\alpha_i)$.

Set $\tau=3c/2$. Choose $1<b_j<1+1/j$ and an integer $k_j$ with $m_{k_j}(b_j)>\tau$, requiring also $b_j<\alpha_{j-1}$ and $k_j>k_{j-1}$ when $j>1$. Since $\limsup_{\alpha\searrow1}m_{k_j}(\alpha) \leq c<\tau$, continuity gives $\alpha_j\in(1,b_j)$ with $m_{k_j}(\alpha_j)=\tau$. Thus $u_{\alpha_j}=u_{\alpha_j,k_j}$ satisfies $\mathcal{I}(u_{\alpha_j})=0$ and $E_{\alpha_j}(u_{\alpha_j})=3c/2$.

Applying the bubble tree convergence theorem \cite[Theorem~1.1]{JostLiuZhu2022}, we obtain smooth convergence to $u_0$ away from the concentration points on $M$ and $C^1$ convergence of the rescaled maps on compact subsets away from the concentration points. Exhausting the base and the bubbles away from the attachment points by compact subsets whose corresponding regions in $M$ are mutually disjoint, we obtain
\[
    E(u_0)+\sum_{i,j}E(\psi_i^j)+\sum_{i,l}E(\phi_i^l) \leq\liminf_{j\to\infty}E(u_{\alpha_j})\leq\tau.
\]
Since $3c<H$ by the choice of $r$, we have $\tau<H/2$. By Proposition~\ref{prop:reflected-target-classes}, the base map is constant and there are no nonconstant disk bubbles. By \cite[Corollary~3.4]{Li2015107}, the energy of each nonconstant sphere bubble is a positive integral multiple of $c$. Hence there is at most one such bubble, of energy $c$. If no bubble occurred, convergence would be smooth on all of $\overline{M}$, contradicting the fact that the maps are pairwise nonhomotopic. Thus $E(\psi_1^1)=c$ and $\tau-E(u_0)-E(\psi_1^1)=c/2$. Every concentration point produces a nonconstant bubble. Hence there is exactly one concentration point, and Lemma~\ref{lem:hemisphere-single-concentration} places it at the north pole.

For the Dirichlet energy, set $L_j=\|du_{\alpha_j}\|_{L^\infty(M)}$ and $\lambda_j=L_j^{-1}$. Necessarily $L_j\to\infty$. A point $x_j$ attaining $L_j$ tends to the north pole by smooth convergence away from it. In an interior chart about the north pole, choose $\ell_j$ so that the maximum Dirichlet energy on disks of radius at most $\ell_j$ in the chart equals a fixed threshold for the interior small-energy estimate. Here we apply the criterion in \cite[equation~(3.3)]{JostLiuZhu2022} to full disks. As in Subsection~\ref{section 2.1}, the prescribed energy gives $\ell_j L_j\geq C^{-1}$, and H\"older's inequality and $E_{\alpha_j}(u_{\alpha_j})=\tau$ give $\ell_j^{2\alpha_j-2}\geq C^{-1}$. Applying the rescaled interior estimate of Lemma~\ref{lem:interior small} on the disk of radius $\ell_j/2$ about $x_j$ gives $\ell_j L_j\leq C$. Thus $\ell_j/\lambda_j$ is bounded above and below by positive constants. After passing to a subsequence, the two scales give the same finite limit $\mu=\lim_j\ell_j^{2-2\alpha_j}=\lim_j\lambda_j^{2-2\alpha_j}$. The generalized energy identity \cite[Theorem~1.1, equation~(1.8)]{JostLiuZhu2022} gives
\[
    \tau=\mu^2c,\qquad \mu=\sqrt{3/2}.
\]
In the normalization \eqref{eq:alpha energy 1}, the area term is subtracted and all energies are divided by $2$. The choice $\lambda_j=L_j^{-1}$ gives the global bound
\[
    \sup_M(1+|du_{\alpha_j}|^2)^{\alpha_j-1} =(1+L_j^2)^{\alpha_j-1} =\lambda_j^{2-2\alpha_j}(1+\lambda_j^2)^{\alpha_j-1}\longrightarrow\mu.
\]
Since $(1+s)^\alpha-1\leq\alpha(1+s)^{\alpha-1}s$ for $s\geq0$,
\[
    \tau=E_{\alpha_j}(u_{\alpha_j}) \leq\alpha_j(1+L_j^2)^{\alpha_j-1}E(u_{\alpha_j}).
\]
It follows that $\liminf_jE(u_{\alpha_j})\geq\tau/\mu =\sqrt{3/2}\,c$, which gives the lower bound in (2) since $E(u_0)+E(\psi_1^1)=c$.
\end{proof}

\subsection{A limiting geodesic of infinite length in \texorpdfstring{$N$}{N}}
\label{subsec:ambient-infinite-neck}

In this subsection, we use the same pair $(N,\mathcal{K})$ to construct minimizers in pairwise distinct free homotopy classes for which the energy identity holds and the limiting geodesic on the interior annular neck region associated with the unique sphere bubble has infinite length.

\begin{theorem}\label{thm:ambient-infinite-neck}
Let $(N,\mathcal{K})$, $c$, and $C_j$ be as in Proposition~\ref{prop:reflected-target-classes}, and let $M=\mathbb{S}^2_+$ be the unit round upper hemisphere. There are $\alpha_j\searrow1$ and smooth $\alpha_j$-harmonic maps $u_j$ from $M$ to $N$ with free boundary on $\mathcal{K}$ such that the following assertions hold.
\begin{enumerate}
    \item Each $u_j$ globally minimizes $E_{\alpha_j}$ in $C_j$, and
    \[
        \mathcal{I}(u_j)=0, \qquad \lim_{j\to\infty}E(u_j) =\lim_{j\to\infty}E_{\alpha_j}(u_j)=c.
    \]
    \item After passing to a subsequence, $u_0$ is constant, $\mathscr{S}=\{x_1\}$ with $x_1=(0,0,1)$, and the only nonconstant bubble is a sphere bubble $\psi_1^1$ with $E(\psi_1^1)=c$.
    \item Along this subsequence, the limiting geodesic in $N$ on the interior annular neck region at $x_1$ has infinite length and its image meets $N\setminus\mathcal{K}$.
\end{enumerate}
\end{theorem}

\begin{proof}
Write
\[
    d_j=\inf_{v\in C_j\cap C^\infty(M,N;\mathcal{K})}E(v).
\]
The comparison maps of Proposition~\ref{prop:reflected-target-classes} give $d_j\leq c$. For each fixed $j$, let $u_{\alpha,j}$ achieve the minimum $m_j(\alpha)$ of $E_\alpha$ in $C_j$ as in Subsection~\ref{subsec:examples-reflected}. For $\varepsilon>0$, fix a smooth $v\in C_j$ with $E(v)<d_j+\varepsilon$. Since $d_j\leq E(u_{\alpha,j})\leq m_j(\alpha)\leq E_\alpha(v)$ and $E_\alpha(v)\to E(v)$ as $\alpha\searrow1$, letting $\varepsilon\downarrow0$ gives
\[
    \lim_{\alpha\searrow1}m_j(\alpha)=d_j, \qquad \lim_{\alpha\searrow1}E(u_{\alpha,j})=d_j.
\]
For fixed $j$, apply \cite[Theorem~1.1]{JostLiuZhu2022} to $u_{\alpha,j}$ as $\alpha\searrow1$. The sum of the component energies is at most $d_j\leq c$. Since $c<H/2$, the base map and every disk bubble are constant by Proposition~\ref{prop:reflected-target-classes}. If there were no sphere bubble, small-energy regularity would give smooth convergence on all of $M$ to a constant. Sufficiently close maps $(M,\partial M)\to(N,\mathcal{K})$ are homotopic through maps satisfying the same boundary constraint, so $C_j$ would be trivial, contrary to $I(C_j)=e_{a^j}\ne0$. Hence there is a nonconstant sphere bubble. Its energy is at least $c$ by the classification of harmonic spheres of energy less than $H$, and the upper bound for the sum of the component energies gives $d_j\geq c$. Consequently $d_j=c$ for every $j$.

We can now choose the exponents successively so that
\[
    1<\alpha_j<1+\frac{1}{j}, \qquad \alpha_j<\alpha_{j-1}\quad(j\geq2), \qquad m_j(\alpha_j)\leq c+\frac{1}{j}.
\]
Set $u_j=u_{\alpha_j,j}$. Since $u_j$ is smooth and belongs to $C_j$,
\[
    c\leq E(u_j)\leq E_{\alpha_j}(u_j)\leq c+\frac{1}{j}.
\]
Every sufficiently small admissible variation of $u_j$ remains in $C_j$. Since $u_j$ minimizes $E_{\alpha_j}$ in $C_j$, we have $\mathcal{I}(u_j)=0$.

Extract a bubble tree with base map $u_0$ for this diagonal sequence. The sum of the component energies is at most $c$, so $u_0$ is constant and there are no nonconstant disk bubbles. If there were no sphere bubble, smooth convergence to the constant base map on $M$ would imply that $C_j$ is trivial for all sufficiently large $j$, a contradiction. Since each nonconstant sphere bubble has energy at least $c$, there is exactly one, with $E(\psi_1^1)=c$. In particular,
\[
    \lim_{j\to\infty}E_{\alpha_j}(u_j) =\lim_{j\to\infty}E(u_j) =E(u_0)+E(\psi_1^1)=c.
\]
Lemma~\ref{lem:hemisphere-single-concentration} gives $\mathscr{S}=\{x_1\}$ with $x_1=(0,0,1)$. Thus, after the deletions described in the footnote to Theorem~\ref{thm:energy-loss-and-infinite-necks}(2)(b), the bubble tree consists of the base map and the sphere bubble joined by an interior annular neck region.

Lift $u_j$ to $\widetilde{N}$ with boundary in the fixed sphere $\mathcal{K}_0$. If the limiting geodesic had finite length, Lemma~\ref{lem:general-collar}(2) would give a uniform length bound for the circular average on the entire annulus with fixed component truncations. Choose these truncations so that the Euclidean average lies in a tubular neighborhood where nearest-point projection to $N$ has bounded derivative. Since the oscillation of $u_j$ on each circle is small, the projection of the average lies within a convexity radius of every point of the image of that circle. The projected average has uniformly bounded length. Short geodesics joining the projected average to the values of $u_j$ on each circle give a homotopy of the annular map to this path. Lifting the homotopy bounds the diameter of the image of the annulus under the lift by the length of the path plus twice the convexity radius. Any two points on the same truncated component can be joined by a path of uniformly bounded length in the component coordinates. By $C^1$ convergence, the images of these paths under $u_j$, and hence their lifts, have uniformly bounded length. The lift of the base map meets $\mathcal{K}_0$ along its genuine boundary, so the whole lifted image lies in a fixed closed metric neighborhood of $\mathcal{K}_0$. This neighborhood is compact by completeness of $\widetilde{N}$ and compactness of $\mathcal{K}_0$. Choose a compact submanifold $L\subset\widetilde{N}$, of finite CW type, containing it and $\mathcal{K}_0$. All the invariants $I(u_j)$ then belong to the image of
\[
    H_2(L,\mathcal{K}_0;\mathbb{Z}) \longrightarrow H_2(\widetilde{N},\mathcal{K}_0;\mathbb{Z}) =\frac{\bigoplus_{g\in G}\mathbb{Z} e_g} {\mathbb{Z} e_{\mathrm{id}}}.
\]
The group on the left is finitely generated, so its image is supported on a fixed finite set of basis elements. This is incompatible with $I(u_j)=e_{a^j}$ for the distinct powers $a^j$. Thus the limiting geodesic in $N$ has infinite length. If its image were contained in $\mathcal{K}$, take a segment of length $l>\pi\sqrt{\psi(0)}$ and a parallel unit field $V$ tangent to $\mathcal{K}$ and perpendicular to the geodesic. Since $\mathcal{K}$ is totally geodesic with curvature $1/\psi(0)$, its ambient index form on this segment is
\[
    I_\gamma^N\bigl(\sin(\pi s/l)V,\sin(\pi s/l)V\bigr) =\frac{\pi^2}{2l}-\frac{l}{2\psi(0)}<0 .
\]
Approximation by a smooth field compactly supported inside the segment preserves negativity. By Lemma~\ref{lem:general-collar}, the second variation at $u_j$ would then be negative in some direction supported on the interior annular neck region, contradicting $\mathcal{I}(u_j)=0$.
\end{proof}

\subsection{An intrinsic geodesic of infinite length in \texorpdfstring{$\mathcal{K}$}{K}}
\label{subsec:examples-support}

In this subsection, we construct a sequence of $\alpha$-harmonic maps with free boundary on $\mathcal{K}$ for which the energy identity holds and a limiting intrinsic geodesic of $\mathcal{K}$ has infinite length. The maps have Morse index zero, but their homotopy classes vary.

For this example and the product example below, we choose the exponents so that minimizers in the prescribed homotopy classes satisfy the energy identity. Let $(M,g)$ be a fixed compact Riemann surface with smooth boundary, $N$ a closed Riemannian manifold, and $\mathcal{K}\subset N$ a closed smooth submanifold with $1\leq\dim\mathcal{K}<\dim N$. Consider free homotopy classes $\mathfrak{c}_j$ of maps $(M,\partial M)\to(N,\mathcal{K})$ with
\[
    m_j:=\inf\{E(v):v\in C^\infty(M,N;\mathcal{K}),\ [v]=\mathfrak{c}_j\} \leq C.
\]
Choose a smooth map $v_j$ in $\mathfrak{c}_j$ with $E(v_j)\leq m_j+1/(4j)$. Since $v_j$ is smooth, we can choose $\alpha_j\searrow1$ so that $E_{\alpha_j}(v_j)\leq E(v_j)+1/(4j)$. Let $u_j$ globally minimize $E_{\alpha_j}$ in $\mathfrak{c}_j$. Such a minimizer exists by the direct method: bounded sets in $W^{1,2\alpha_j}$ are precompact in $C^0$, and sufficiently close maps $(M,\partial M)\to(N,\mathcal{K})$ are homotopic through short geodesics for an auxiliary metric making $\mathcal{K}$ totally geodesic. Hence the uniform limit of a minimizing subsequence belongs to $\mathfrak{c}_j$. Small admissible variations stay in the class, so a minimizer is critical and has Morse index zero. The local regularity results in \cite[Proposition~2.3]{sacks1981existence} and \cite[Proposition~1.4]{FraserCPAM} give smoothness in interior and boundary charts, respectively. The first variation gives the natural condition $du_j(\nu)\perp T\mathcal{K}$. Moreover,
\begin{equation}\label{eq:varying-class-energy}
    m_j\leq E(u_j)\leq E_{\alpha_j}(u_j)\leq m_j+\frac{1}{2j}, \qquad 0\leq\Delta_j:=E_{\alpha_j}(u_j)-E(u_j)\leq\frac{1}{2j}.
\end{equation}
After passing to a subsequence, we may assume that the energies converge and that $u_j$ converges in the sense of bubble trees. For each nonconstant bubble, let $\lambda_j$ be its scale in coordinates on the original surface. Choose a compact subset of positive area in the interior of the bubble domain, away from further concentration points, on which the norm of the differential of the bubble is bounded away from zero. The rescaled maps converge in $C^1$ on this subset. On the corresponding subset of $M$, we obtain $|du_j|^2\geq C^{-1}\lambda_j^{-2}$ and Dirichlet energy at least $C^{-1}$ for some fixed $C>1$. Since
\[
    (1+e)^\alpha-1-e =(1+e)\bigl[(1+e)^{\alpha-1}-1\bigr] \geq e\bigl[(1+e)^{\alpha-1}-1\bigr],
\]
we obtain
\[
    \Delta_j\geq C^{-1}\bigl[(1+C^{-1}\lambda_j^{-2})^{\alpha_j-1}-1\bigr].
\]
Consequently $(\alpha_j-1)\log(1/\lambda_j)\to0$ and $\lambda_j^{2-2\alpha_j}\to1$. Since $\Delta_j\to0$ by \eqref{eq:varying-class-energy}, it follows from \cite[Theorem~1.1, equation~(1.8)]{JostLiuZhu2022} that
\[
    \lim_jE_{\alpha_j}(u_j)=\lim_jE(u_j) =E(u_0)+\sum_lE(\psi_l)+\sum_iE(\phi_i),
\]
where the sums contain all nonconstant sphere and disk bubbles. The estimate $(\alpha_j-1)\log(1/\lambda_j)\to0$ does not imply that $\sqrt{\alpha_j-1}\log(1/\lambda_j)$ is bounded.

\begin{theorem}\label{thm:support-infinite-neck}
Let $M=\mathbb{S}^2_+$ be the unit round upper hemisphere and $N=\mathbb{R}^3/(10\mathbb{Z})^3$ the flat torus. There exist a smooth closed embedded surface $\mathcal{K}\subset N$ of genus $2$, a sequence $\alpha_j\searrow1$, and smooth $\alpha_j$-harmonic maps $u_j$ from $M$ to $N$ with free boundary on $\mathcal{K}$ and the following properties.
\begin{enumerate}
    \item We have $\sup_j E_{\alpha_j}(u_j)<\infty$ and $\mathcal{I}(u_j)=0$ for every $j$.
    \item The energy identity \eqref{eq:Main Theorem 1 ide} holds and all nonconstant bubbles are disk bubbles.
    \item After the deletions described in the footnote to Theorem~\ref{thm:energy-loss-and-infinite-necks}(2)(b), all neck regions of the bubble tree are boundary half-annular neck regions. On at least one of them, the limiting intrinsic geodesic of $\mathcal{K}$ has infinite length.
\end{enumerate}
\end{theorem}

\begin{proof}
Inside an isometrically embedded Euclidean ball $B_1\subset N$, take $\mathcal{K}$ to be the smooth boundary of an embedded genus-$2$ handlebody. Fix $k\in\mathcal{K}$ and write
\[
    \pi_1(\mathcal{K},k)= \langle x_1,y_1,x_2,y_2\mid[x_1,y_1][x_2,y_2]=1\rangle.
\]
The assignments $x_1\mapsto A$, $x_2\mapsto B$ and $y_1,y_2\mapsto1$ define a surjection onto the free group $F(A,B)$. Set $w_j=x_2x_1^jx_2x_1^{-j}$. The image of $w_j$ is the cyclically reduced word $BA^jBA^{-j}$ of length $2j+2$. Since cyclically reduced length is constant on conjugacy classes in a free group, the $w_j$ represent distinct free homotopy classes of loops in $\mathcal{K}$. All these loops bound disks in $B_1$.

We construct smooth maps of the disk with uniformly bounded Dirichlet energy. Choose a smooth representative of $x_2$ equal to $k$ on a boundary arc. Contract it to $k$ inside the convex ball $B_1$, using a radial cutoff constant near the center of the disk. This gives a smooth filling $f$ equal to $k$ on a half-disk about a point of that arc. Use two copies of $f$, joined at their constant boundary regions by a half-annulus. If $\gamma_j:[0,1]\to\mathcal{K}$ represents $x_1^j$ and is stationary near both endpoints, define on that half-annulus
\[
    (r,\theta)\longmapsto\gamma_j\left(\frac{\log(r_1/r)}{T}\right), \qquad T=\log(r_1/r_0).
\]
The map is constant near the two semicircular ends and maps both straight boundary segments into $\mathcal{K}$. Its energy is exactly
\[
    \frac{\pi}{2T}\int_0^1|\gamma_j'(s)|^2\,ds.
\]
For each $j$, choose $T$ so large that this energy is at most one. To realize the gluing on a fixed disk, parametrize the second copy of $f$ on the upper half-plane with its constant boundary point at infinity, and then dilate it into the inner half-disk. Its constancy near infinity makes the gluing smooth. With the boundary orientation chosen accordingly, the boundary loop of the resulting map represents $w_j$. Conformal identification with the round hemisphere preserves Dirichlet energy. Thus the corresponding homotopy classes $\mathfrak{c}_j$ satisfy $m_j\leq2E(f)+1$.

Since $m_j\leq 2E(f)+1$, we may choose $\alpha_j\searrow1$ and minimizers $u_j\in\mathfrak{c}_j$ satisfying \eqref{eq:varying-class-energy}. Thus $\sup_j E_{\alpha_j}(u_j)<\infty$, $\mathcal{I}(u_j)=0$ and the energy identity \eqref{eq:Main Theorem 1 ide} holds. Every harmonic sphere in $N$ is constant, since its lift to $\mathbb{R}^3$ has harmonic coordinate functions. Hence there are no interior concentration points and no nonconstant sphere bubbles. We have $\emptyset\neq\mathscr{S}\subset\partial M$, since in the absence of concentration smooth convergence on all of $M$ would make the boundary loops eventually freely homotopic in $\mathcal{K}$, contrary to the pairwise nonconjugacy of the $w_j$. An interior annular neck region would separate an interior cluster from the rest of the tree. On every smaller scale inside that cluster the genuine boundary remains at infinite rescaled distance, so each nonconstant bubble in this cluster would be a sphere bubble. Thus every remaining neck region is a boundary half-annular neck region, and the limiting curves are intrinsic geodesics of $\mathcal{K}$.

% There is also a direct exclusion of infinite ambient necks. Fix a lift
% of the ball $B_1$ to $\mathbb{R}^3$ and denote the lift of $\mathcal{K}$ in this ball
% by $\mathcal{K}_0$. Choose the lift $\widetilde{u}_j:M\to\mathbb{R}^3$ so that
% $\widetilde{u}_j(\partial M)\subset\mathcal{K}_0$. The flat equation is
% \[
%  \operatorname{div}_g\bigl((1+|d\widetilde{u}_j|_g^2)^{\alpha_j-1}
%                    \nabla_g\widetilde{u}_j^m\bigr)=0.
% \]
% Applying the scalar maximum principle to every constant linear
% combination of its coordinates gives
% $\widetilde{u}_j(M)\subset\operatorname{conv}(\mathcal{K}_0)$. An infinite
% ambient unit-speed geodesic would lift to an infinite straight
% geodesic in this fixed compact set, which is impossible.

Suppose that all the limiting intrinsic geodesics of $\mathcal{K}$ have finite length. We show that the free homotopy classes of the boundary loops then have representatives of uniformly bounded length. By the energy identity, we can choose compact subsets of the components away from the attachment points so that the energy of $u_j$ on the complement of the corresponding regions is arbitrarily small for all large $j$. We then enlarge the compact subsets towards the attachment points so that the annuli and transition regions below, enlarged by a fixed factor, are still contained in this complement. The rescaled estimates of Lemmas~\ref{lem:interior small} and~\ref{lem: boundary small} then make the oscillation on each circle or semicircle uniformly small, including at the truncated ends. A fixed finite cover by such disks and half-disks gives the same diameter bound on each transition region of bounded modulus. Keep these truncations fixed. Convergence in $C^1$ bounds the lengths of the images of the boundary arcs on the truncated components. On each intervening half-annulus, Lemma~\ref{lem:general-collar}(2) gives $L(\gamma_{\alpha_j};R\lambda_{\alpha_j}<r<\delta)\leq C$ for the circular average of the reflected map, with $R,\delta$ fixed. The oscillation of $u_j$ on each semicircle is small, and $u_j$ maps both endpoints into $\mathcal{K}$. Hence the average lies in a tubular neighborhood on which nearest-point projection to $\mathcal{K}$ has bounded derivative. Its projection has uniformly bounded length and lies within an intrinsic convexity radius of both boundary values at the corresponding radius. Pointwise short geodesics in $\mathcal{K}$ deform each trace to the projected path, with opposite orientations on the two rays. Keeping the endpoint geodesics joins these paths to the original boundary arcs without changing the free homotopy class of the boundary loop. Any boundary arc in a transition region of bounded modulus has small image diameter and can be replaced, relative to its endpoints, by a short geodesic in $\mathcal{K}$. Finiteness of the tree now gives the asserted uniform length bound.

A closed Riemannian manifold has only finitely many free homotopy classes with loop representatives of length at most a fixed constant. Otherwise, parametrizing the loops with constant speed and applying the Arzel\`a--Ascoli theorem, we obtain a uniformly convergent sequence of loops in pairwise distinct classes. Yet sufficiently close loops are freely homotopic through short geodesics. The uniform length bound would therefore contradict the pairwise nonconjugacy of the $w_j$. Hence, by Lemma~\ref{lem:general-collar}, on at least one boundary half-annular neck region the limiting curve is a unit-speed intrinsic geodesic of infinite length in $\mathcal{K}$, with convergence on every compact interval of the arc-length parameter.
\end{proof}

\subsection{Limiting geodesics of infinite length in both \texorpdfstring{$N$ and $\mathcal{K}$}{N and K}}
\label{subsec:examples-both}

By minimizing the $\alpha$-energy in the classes of the product maps $(F_j,G_j)$ defined below, we obtain a sequence for which the same bubble tree contains a geodesic of infinite length in $N$ and an intrinsic geodesic of infinite length in $\mathcal{K}$.

\begin{theorem}\label{thm:both-infinite-neck-types}
Let $M=\mathbb{S}^2_+$ be the unit round upper hemisphere. There exist a closed connected Riemannian manifold $N$, a closed smooth connected submanifold $\mathcal{K}\subset N$, a sequence $\alpha_j\searrow1$, and smooth $\alpha_j$-harmonic maps
\[
    u_{\alpha_j}:(M,\partial M)\longrightarrow(N,\mathcal{K})
\]
with free boundary on $\mathcal{K}$ and the following properties.
\begin{enumerate}
    \item We have $\sup_j E_{\alpha_j}(u_{\alpha_j})<\infty$ and $\mathcal{I}(u_{\alpha_j})=0$ for every $j$.
    \item The energy identity \eqref{eq:Main Theorem 1 ide} holds. The bubble tree contains a limiting geodesic of infinite length in $N$ on an interior annular neck region and a limiting intrinsic geodesic of infinite length in $\mathcal{K}$ on a boundary half-annular neck region.
\end{enumerate}
\end{theorem}

\begin{proof}
Let $(N_1,\mathcal{K}_1)$ be the flat torus and surface of genus $2$ used in Theorem~\ref{thm:support-infinite-neck}. Recall that $\mathcal{K}_1$ lies in a coordinate ball of $N_1=\mathbb{R}^3/(10\mathbb{Z})^3$. The disk fillings $F_j$ constructed there have uniformly bounded Dirichlet energy, and their boundary loops represent pairwise nonconjugate elements $w_j$ in $\pi_1(\mathcal{K}_1)$. Let $(N_2,\mathcal{K}_2)$ be the reflected pair in Proposition~\ref{prop:reflected-target-classes}, where $\mathcal{K}_2=\mathbb{S}^2$. Its disk classes $C_j$ admit representatives $G_j$ with uniformly bounded Dirichlet energy. Let $a_2\in\pi_1(N_2)$ be the infinite-order element used to define $C_j$. The lifts of $G_j$ with boundary in $\mathcal{K}_{2,0}$ represent the relative homology classes
\[
    e_{a_2^j}\in H_2(\widetilde{N}_2,\mathcal{K}_{2,0};\mathbb{Z}) =\bigoplus_{g\ne\mathrm{id}}\mathbb{Z} e_g.
\]
Here $g$ ranges over $\pi_1(N_2)$ and $\mathcal{K}_{2,0}$ is the fixed lift of $\mathcal{K}_2$ in $\widetilde{N}_2$.

Equip $N=N_1\times N_2$ with the product metric and set $\mathcal{K}=\mathcal{K}_1\times \mathcal{K}_2$. On the fixed round hemisphere, let $\mathcal{P}_j$ be the homotopy class of $(F_j,G_j)$. Since $N$ has the product metric, we have
\[
    E(F_j,G_j)=E(F_j)+E(G_j)\leq C.
\]
The first projection of every member of $\mathcal{P}_j$ has a boundary loop in the conjugacy class of $w_j$, while its second projection belongs to $C_j$.

Put $I_j=\inf\{E(V):V\in\mathcal{P}_j\text{ is smooth}\}$ and choose a smooth $V_j\in\mathcal{P}_j$ with $E(V_j)\leq I_j+j^{-1}$. As in Subsection~\ref{subsec:examples-support}, choose $\alpha_j\searrow1$ so that $E_{\alpha_j}(V_j)\leq E(V_j)+j^{-1}$. Let $u_{\alpha_j}$ be a global minimizer of $E_{\alpha_j}$ in $\mathcal{P}_j$. As in the preceding subsection, $u_{\alpha_j}$ is a smooth $\alpha_j$-harmonic map with free boundary on $\mathcal{K}$. Small admissible variations preserve $\mathcal{P}_j$, so $u_{\alpha_j}$ has Morse index zero. Moreover,
\[
    0\leq E_{\alpha_j}(u_{\alpha_j})-E(u_{\alpha_j}) \leq E_{\alpha_j}(V_j)-I_j\leq\frac{2}{j}.
\]
Thus $E_{\alpha_j}(u_{\alpha_j})\leq C+2j^{-1}$. Applying the estimate following \eqref{eq:varying-class-energy} with $2/j$ in place of $1/(2j)$ gives $\mu=1$ at every nonconstant bubble scale. Pass to a subsequence along which the bounded energies converge and the finite bubble tree is fixed. The generalized energy identity then becomes
\[
    \lim_{j\to\infty}E_{\alpha_j}(u_{\alpha_j}) =\lim_{j\to\infty}E(u_{\alpha_j}) =E(u_0)+\sum_l E(\psi_l)+\sum_i E(\phi_i),
\]
where $u_0$ is the base map and $\psi_l$ and $\phi_i$ are the sphere and disk bubbles, respectively.

Suppose first that all limiting intrinsic geodesics of $\mathcal{K}$ have finite length. Every part of the genuine boundary belongs to a truncated component, a boundary half-annular neck region or a transition region of bounded modulus. The construction of boundary loops in the proof of Theorem~\ref{thm:support-infinite-neck} gives a loop of uniformly bounded length in $\mathcal{K}$ freely homotopic to $u_{\alpha_j}|_{\partial\mathbb{S}^2_+}$. Projection to $\mathcal{K}_1$ is $1$-Lipschitz, so the projected loops obey the same length bound and represent the conjugacy classes of the $w_j$. By compactness of $\mathcal{K}_1$, only finitely many free homotopy classes of loops admit such representatives. The pairwise nonconjugacy of the $w_j$ therefore forces an intrinsic geodesic of infinite length in $\mathcal{K}$. In particular, $\mathscr{S}\cap\partial M\neq\emptyset$.

Suppose now that all the limiting geodesics on the interior annular neck regions have finite length. Since $\mathcal{K}_1$ lies in a ball of $N_1$ and $\mathcal{K}_2$ is simply connected,
\[
    \operatorname{im}\bigl(\pi_1(\mathcal{K})\longrightarrow\pi_1(N)\bigr)=0,
\]
each component of the preimage of $\mathcal{K}$ in $\widetilde{N}$ projects diffeomorphically to $\mathcal{K}$. These components are compact with a uniform diameter bound. Lift $u_{\alpha_j}$ so that its boundary lies in one fixed component $\mathcal{K}_0$, whose second projection is $\mathcal{K}_{2,0}$. Since each disk or sphere component is simply connected, the limiting map on that component lifts before truncation. On each truncated component, uniform convergence gives a homotopy by short geodesics to the limiting map. Lifting this homotopy gives a uniform bound for the diameter of the image of the truncated component under the lift, since all deck translates of the limiting lift have the same diameter. On each full annulus, project the circular average to $N$ and lift the short-geodesic homotopy to the annular map as in the proof of Theorem~\ref{thm:ambient-infinite-neck}. By Lemma~\ref{lem:general-collar}(2), the projected average has uniformly bounded length. Hence the lifted image of the annulus has uniformly bounded diameter. On each boundary half-annular neck region, the oscillation of $u_{\alpha_j}$ on a semicircle is small. The image of the semicircle therefore lies in an evenly covered convex ball centered at the image of either endpoint. The lifted image lies in a fixed metric neighborhood of $\mathcal{K}_0$, even if the corresponding intrinsic geodesic has infinite length. As in the proof of Theorem~\ref{thm:support-infinite-neck}, choose the truncations using the energy identity. Small-energy regularity on the enlarged transition regions puts each image in a convex coordinate ball, so each connected lift has bounded diameter.

The lifted image of the truncated base meets $\mathcal{K}_0$ along the genuine boundary. Applying the diameter bounds along the finite tree places every lifted image in a fixed closed metric neighborhood of $\mathcal{K}_0$, which is compact by properness of $\widetilde{N}$. The projected images in $\widetilde{N}_2$ therefore lie in a common compact set, with boundary in $\mathcal{K}_{2,0}$. Choose a compact submanifold $L\subset\widetilde{N}_2$ of finite CW type containing this set and $\mathcal{K}_{2,0}$. The relative homology classes of the projected maps belong to
\[
    \operatorname{im}\bigl(H_2(L,\mathcal{K}_{2,0};\mathbb{Z})\longrightarrow H_2(\widetilde{N}_2,\mathcal{K}_{2,0};\mathbb{Z})\bigr).
\]
This image is finitely generated and hence supported on only finitely many of the summands indexed by $g\ne\mathrm{id}$. It cannot contain the infinitely many distinct generators $e_{a_2^j}$. This contradiction forces a limiting geodesic of infinite length in $N$ on an interior annular neck region.
\end{proof}

\begin{proof}[Proof of Theorem~\ref{thm:energy-loss-and-infinite-necks}]
Part~(1) follows from Theorem~\ref{thm:free-boundary-energy-defect}. In part~(2), Theorems~\ref{thm:ambient-infinite-neck}, \ref{thm:support-infinite-neck}, and~\ref{thm:both-infinite-neck-types} give the three assertions concerning geodesics of infinite length, respectively. The proof of Theorem~\ref{thm:support-infinite-neck} places $\mathcal{K}_1$ in a Euclidean coordinate ball of $N_1$. The construction in Theorem~\ref{thm:both-infinite-neck-types} uses the product of this pair with the reflected pair of Proposition~\ref{prop:reflected-target-classes}. In both examples for $(N_2,\mathcal{K}_2)$, the base map is constant and the only nonconstant bubble is a sphere bubble. Lemma~\ref{lem:hemisphere-single-concentration} therefore places the unique concentration point at the north pole, in the interior of $M$. In the two reflected examples, the maps attain the class infima $m_j(\alpha)$ in the mutually distinct classes of Proposition~\ref{prop:reflected-target-classes}, along the subsequences chosen in the respective proofs. The maps in Theorems~\ref{thm:support-infinite-neck} and~\ref{thm:both-infinite-neck-types} likewise minimize $E_{\alpha_j}$ in their respective homotopy classes. The boundary loops in $\mathcal{K}_1$ represent pairwise distinct conjugacy classes, so they distinguish the disk classes in the torus and, by the first projection, in the product. Every such minimizer has Morse index zero.
\end{proof}

%%%%%%%%%%%%%%%%%%%%%%%%%%%%%%%%%%%%%%%%%%%%%%%%%%%%
\vskip0.5cm
\section{Homotopy classes and singularities of free boundary flows}\label{sec:homotopy-applications}
%%%%%%%%%%%%%%%%%%%%%%%%%%%%%%%%%%%%%%%%%%%%%%%%%%%%
In this section, we extend the homotopy finiteness argument in \cite{ChenLiHomotopy2014} to harmonic maps from oriented stratified disks with free boundary on $\mathcal{K}$. In Subsection~\ref{subsec:relative-homotopy}, we use the no-neck property for harmonic disks with free boundary \cite{Jost-Liu-Zhu2019} and harmonic spheres \cite{Parker} to show that the free homotopy class is preserved under bubble tree convergence. In Subsection~\ref{subsec:relative-disk-family}, we construct conformal embeddings of the disk with uniformly bounded energy in pairwise distinct free homotopy classes. In Subsection~\ref{subsec:flow-singularities}, we combine this family with the homotopy finiteness theorem to prove that the free boundary harmonic map heat flow and the free boundary mean curvature flow develop singularities in finite time.

\subsection{Finiteness of free homotopy classes represented by harmonic maps from oriented stratified disks}
\label{subsec:relative-homotopy}

In this subsection, we prove that, for each $\Lambda\geq0$, harmonic maps from oriented stratified disks with free boundary on $\mathcal{K}$ and total energy at most $\Lambda$ represent only finitely many free homotopy classes of maps $(D,\partial D)\to(N,\mathcal{K})$.

For the treatment of interior nodes, we refer to \cite[p.~202]{chen-tian} and \cite[Section~2]{ChenLiHomotopy2014}.

\begin{defi*}
Let $D_1,\ldots,D_d$ be oriented closed disks and $S_1,\ldots,S_s$ oriented $2$-spheres, each endowed with a compatible conformal structure, where $d\geq1$ and $s\geq0$. Consider the quotient map
\[
    \pi:\Bigl(\coprod_{j=1}^d D_j\Bigr)\sqcup\Bigl(\coprod_{j=1}^s S_j\Bigr)\longrightarrow\Sigma,\qquad
    \Gamma=\pi\Bigl(\coprod_{j=1}^d\partial D_j\Bigr),
\]
where $\pi$ is one-to-one except over finitely many points $p_1,\ldots,p_m\in\Sigma$. For each $i$, the set $P_i=\pi^{-1}(p_i)$ consists of at least two points lying on distinct components. We call $p_i$ a \emph{node} and write
\[
    b_i=\#\Bigl(P_i\cap\coprod_{j=1}^d\partial D_j\Bigr),\qquad k_i=\#P_i-b_i.
\]
Thus $p_i$ has $b_i$ boundary branches and $k_i$ interior branches. It is an interior node if $b_i=0$ and a boundary node if $b_i>0$.

We call $(\Sigma,\Gamma)$ an \emph{oriented stratified disk} if the following conditions hold.
\begin{enumerate}
    \item The incidence graph is a tree. Its vertices are the components and the nodes, and each point of $P_i$ gives an edge joining $p_i$ to the component containing that point.
    \item The disks and the boundary nodes, together with the edges corresponding to the boundary branches, form a connected subtree. At each boundary node a cyclic order of its boundary branches is prescribed.
\end{enumerate}
\end{defi*}

If $(b_i,k_i)=(0,2)$ or $(2,0)$ for every $i$, we call $(\Sigma,\Gamma)$ an \emph{oriented nodal disk}. In this case we regard each node as an edge joining its two components. To obtain a \emph{nodal resolution} in the general case, we leave these two types of nodes unchanged. At each remaining interior node we insert a sphere with $k_i$ distinct marked points. At each remaining boundary node we insert a disk with $b_i$ distinct boundary marks in the prescribed cyclic order and $k_i$ distinct interior marks. We identify each point of $P_i$ with the corresponding mark on the inserted component. In particular, if a sphere meets a disk at a boundary point, the inserted disk meets the original disk at a boundary node and the sphere at an interior node, as in \cite{GaoWangZhuFreeBoundaryCompactness}. Collapsing the inserted components to the corresponding nodes recovers $\Sigma$.

\begin{defi*}
Let $D$ be an oriented closed disk and $(\Sigma,\Gamma)$ an oriented stratified disk with nodes $p_1,\ldots,p_m$. A continuous surjection $\varphi:(D,\partial D)\to(\Sigma,\Gamma)$ is called an \emph{oriented normalization} of $\Sigma$ if the sets $\Omega_i=\varphi^{-1}(p_i)$ and the map $\varphi$ satisfy the following conditions.
\begin{enumerate}[label=(\arabic*)]
    \item The restriction
    \[
        \varphi:D\setminus\bigcup_{i=1}^m\Omega_i\longrightarrow\Sigma\setminus\{p_1,\ldots,p_m\}
    \]
    is an orientation-preserving homeomorphism.
    \item If $b_i=0$, then $\Omega_i\subset\operatorname{int}D$ is homeomorphic to a $2$-sphere with $k_i$ open disks removed, the closures of these disks being pairwise disjoint.
    \item If $b_i>0$, then $\Omega_i$ is obtained from a closed disk in $D$ by removing $k_i$ open disks whose closures are pairwise disjoint and contained in its interior. The intersection $\Omega_i\cap\partial D$ consists of $b_i$ pairwise disjoint nondegenerate closed arcs on the outer boundary of $\Omega_i$. The $b_i$ complementary open arcs on the outer boundary, taken in the positive direction, correspond to the boundary branches at $p_i$ in the prescribed cyclic order.
\end{enumerate}
In (2) and (3), each of the $k_i$ boundary circles in $\operatorname{int}D$ corresponds to one interior branch at $p_i$. For each circle or arc, let $U$ be the adjacent component of $D\setminus\bigcup_{j=1}^m\Omega_j$. If $\varphi(U)\subset\pi(C)$, the corresponding branch is determined by the unique point of $P_i\cap C$.

For each component $C$ of $\Sigma$, we define the degree of $\varphi$ on $C$ by the unique decomposition
\[
    \varphi_*[D,\partial D]=\sum_{C\subset\Sigma}\deg_C(\varphi)\,[C,\partial C]\quad\text{in }H_2(\Sigma,\Gamma;\mathbb{Z}).
\]
Here $[C,\partial C]$ denotes the image under inclusion of the relative fundamental class in $H_2(C,\partial C;\mathbb{Z})$ if $C$ is a disk and of the fundamental class in $H_2(C;\mathbb{Z})$ if $C$ is a sphere.
\end{defi*}

In particular, the inverse image of a node of an oriented nodal disk is an annulus at an interior node and a strip at a boundary node. We also allow finitely many regular points to be included among the $p_i$ in the definition of $\varphi$. In this case $\#P_i=1$, and $\Omega_i$ is a disk or a half-disk according as $p_i\notin\Gamma$ or $p_i\in\Gamma$.

To construct an oriented normalization, take a nodal resolution of $\Sigma$. Remove small disjoint disks about the interior marks and half-disks about the boundary marks. Join the resulting circles in pairs by annuli and the semicircles in pairs by strips, respecting the orientations. Since the disks form a tree joined by strips and the sphere components are attached along a tree by annuli, the resulting surface is an oriented disk. Identify it with $D$ by an orientation-preserving homeomorphism. Collapse each annulus or strip to the corresponding node and use radial coordinates near the attaching circles or semicircles to map the remaining regions homeomorphically onto the punctured components. Collapsing the inserted components then gives $\varphi$. It follows from (1) and (3) that every oriented normalization $\varphi$ has degree $+1$ on each component of $\Sigma$ and that $\varphi|_{\partial D}$ traverses the disk boundaries with their positive orientations in the prescribed order.

A continuous map $u:(\Sigma,\Gamma)\to(N,\mathcal{K})$ is a \emph{harmonic map with free boundary on $\mathcal{K}$} if it is smooth and harmonic on each component $C$ and satisfies the free boundary condition on each disk component $C$,
\[
    u(\partial C)\subset\mathcal{K},\qquad du(\nu)\perp T_u\mathcal{K}\quad\text{on }\partial C,
\]
where $\nu$ is the outward unit conormal of $C$. Constant components are allowed. On each component inserted in a nodal resolution, the pullback of $u$ is identically equal to $u(p_i)$, where $p_i$ is the corresponding node. We define the total energy of $u$ by
\[
    E(u)=\frac{1}{2}\sum_{C\subset\Sigma}\int_C |du|_{g_C,h}^2\,dV_{g_C},
\]
where $g_C$ is any smooth metric in the conformal class of $C$. For an oriented normalization $\varphi$ of $\Sigma$, we set
\[
    [u]_{D}:=[u\circ\varphi] \quad\text{in}\quad [(D,\partial D),(N,\mathcal{K})].
\]
Here $[(D,\partial D),(N,\mathcal{K})]$ denotes the set of free homotopy classes of maps $(D,\partial D)\to(N,\mathcal{K})$. During a homotopy the boundary values may move in $\mathcal{K}$. We show below that $[u]_D$ is independent of the choice of oriented normalization and nodal resolution.

\begin{theorem}\label{thm:relative-homotopy-finiteness}
Let $(N,h)$ be a closed Riemannian manifold and let $\mathcal{K}\subset N$ be a nonempty closed smooth embedded submanifold, with $1\leq\dim\mathcal{K}\leq\dim N-1$. For every $\Lambda\geq0$, the set
\[
    \mathscr{F}_\Lambda:=\left\{[u]_D:
    \begin{array}{l}
        (\Sigma,\Gamma)\text{ is an oriented stratified disk,}\\
        u:(\Sigma,\Gamma)\to(N,\mathcal{K})\text{ is harmonic}\\
        \text{with free boundary on }\mathcal{K}\text{ and }E(u)\leq\Lambda
    \end{array}\right\}
    \subset[(D,\partial D),(N,\mathcal{K})]
\]
is finite.
\end{theorem}

\begin{proof}
Suppose that $\Sigma$ has $d$ disk components and $s$ sphere components. Since its incidence graph is a tree, van Kampen's theorem gives $\pi_1(\Sigma)=0$. Applying the Mayer--Vietoris sequence successively at the nodes gives
\[
    H_2(\Sigma;\mathbb{Z})=\mathbb{Z}^s.
\]
The space $\Gamma$ is a union of $d$ circles joined along a tree of boundary nodes. Consequently, $\pi_1(\Gamma)$ is free of rank $d$ and $\pi_2(\Gamma)=H_2(\Gamma;\mathbb{Z})=0$. The oriented component classes give a basis of
\[
    H_2(\Sigma,\Gamma;\mathbb{Z})=\mathbb{Z}^{d+s}.
\]
To see the last assertion, the homology classes of the sphere components generate the image of $H_2(\Sigma;\mathbb{Z})$ in the homology sequence of the pair, and the relative fundamental classes of the disk components map to the independent oriented circle classes in $H_1(\Gamma;\mathbb{Z})$.

The orientations of the disks and the prescribed cyclic orders at the boundary nodes determine a free homotopy class $W$ of loops in $\Gamma$. Follow each disk boundary in its positive direction. On arriving at a node $p_i$ along one boundary branch, continue along the next boundary branch in the prescribed cyclic order, returning to the same branch if $b_i=1$. This gives a single closed curve traversing each boundary arc once. Indeed, at a node with $b_i$ boundary branches the rule joins $b_i$ distinct circuits into one, since the incidence graph of the disks and boundary nodes is a tree. For an oriented normalization $\varphi$, condition~(1) gives the positive orientation on each of these arcs. By condition~(3), each arc of $\Omega_i\cap\partial D$ joins two consecutive branches in precisely this order and is mapped to $p_i$. Thus $[\varphi|_{\partial D}]=W$.

We claim that two maps $a_0,a_1:(D,\partial D)\to(\Sigma,\Gamma)$ are homotopic through maps taking $\partial D$ into $\Gamma$ if their boundary loops are freely homotopic in $\Gamma$ and
\begin{equation}\label{eq:normalization-class}
    (a_0)_*[D,\partial D]=(a_1)_*[D,\partial D] \quad\text{in }H_2(\Sigma,\Gamma;\mathbb{Z}).
\end{equation}
Use a homotopy of the boundary loops and the homotopy extension property for $\partial D\subset D$ to make both maps based at the same $y\in\Gamma$, with the same boundary element in $\pi_1(\Gamma,y)$. Since the boundary stays in $\Gamma$ throughout the homotopy, \eqref{eq:normalization-class} still holds. Let $\alpha_i\in\pi_2(\Sigma,\Gamma,y)$ be the resulting relative classes. The homotopy sequence of the pair \cite[Section~4.1]{Hatcher2002} is
\[
    0\longrightarrow\pi_2(\Sigma,y) \xrightarrow{\ j\ }\pi_2(\Sigma,\Gamma,y) \xrightarrow{\ \partial\ }\pi_1(\Gamma,y) \longrightarrow0.
\]
Since $\partial\alpha_0=\partial\alpha_1$, there is $\beta\in\pi_2(\Sigma,y)$ such that $\alpha_1\alpha_0^{-1}=j(\beta)$. The relative Hurewicz map takes $\alpha_i$ to $(a_i)_*[D,\partial D]$ and is additive under the gluing of disks defining the group law. Hence \eqref{eq:normalization-class} implies that it sends $j(\beta)$ to zero. By naturality, the map $H_2(\Sigma;\mathbb{Z})\to H_2(\Sigma,\Gamma;\mathbb{Z})$ therefore sends $h_{\Sigma}(\beta)$ to zero. This map is injective because $H_2(\Gamma;\mathbb{Z})=0$, and the absolute Hurewicz map $h_{\Sigma}$ is an isomorphism because $\Sigma$ is simply connected. Hence $\beta=0$, proving the claim.

For each component $C$ choose an interior point away from the nodes and the finitely many additional points with nontrivial preimages under $\varphi$. Its unique preimage has local degree $+1$. Computing the coefficient of each component class at this point gives
\[
    \varphi_*[D,\partial D]=\sum_{C\subset\Sigma}[C,\partial C]\quad\text{in }H_2(\Sigma,\Gamma;\mathbb{Z}),
\]
where the component classes are understood via inclusion. Together with $[\varphi|_{\partial D}]=W$, the claim proves that $[u\circ\varphi]$ is independent of $\varphi$.

Let $c:(\widehat{\Sigma},\widehat{\Gamma})\to(\Sigma,\Gamma)$ collapse the components inserted in a nodal resolution, and let $\widehat{\varphi}$ be an oriented normalization of $\widehat{\Sigma}$. Under $c_*$ the inserted component classes vanish and each original component class maps to itself. On the boundary of an inserted disk, the marks occur in the prescribed cyclic order. Collapsing this boundary to $p_i$ therefore gives the same passage from each branch to the next as in $W$. Hence $c\circ\widehat{\varphi}$ and $\varphi$ have freely homotopic boundary loops and satisfy \eqref{eq:normalization-class}. Applying the claim on $\Sigma$ gives
\[
    [u\circ c\circ\widehat{\varphi}]=[u\circ\varphi].
\]
Since $u\circ c$ is constant on each inserted component, $E(u\circ c)=E(u)$. We may thus work with oriented nodal disks in the rest of the proof.

We next bound the number of components after removing inessential constant components. Choose one disk as a root and give it three distinct auxiliary boundary marks away from its nodes. Delete every constant sphere leaf, and suppress every constant sphere with two incident nodes. Delete a constant nonroot disk with one boundary node and no interior nodes, and suppress a constant nonroot disk with two boundary nodes and no interior nodes. In a suppression, the neighboring branches are joined at their common image value, with the inherited boundary order. Repeat these operations until none applies. Each operation decreases the number of components, preserves the total energy and the free homotopy class $[u]_D$. Indeed, the map factors through the collapse of the constant component. Composing this collapse with an oriented normalization preserves the degree $+1$ on each surviving component and the free homotopy class of the boundary loop, so the preceding claim applies.

Let $q$ be the number of nonconstant components of the reduced domain. A remaining constant sphere has valence at least $3$. For a nonroot constant disk, let $b$ and $i$ be its numbers of boundary and interior nodes. The disk subtree is connected, so $b\geq1$, and the reduction gives
\[
    b+2i\geq3.
\]
For a constant root with $b$ boundary nodes and $i$ interior nodes, the three auxiliary boundary marks give $b+2i+3\geq3$. In particular, we retain a constant disk with one boundary node and one interior node, as well as a constant root carrying only an interior sphere branch.

We double the tree along the subtree formed by the disk components and the edges corresponding to boundary nodes. A disk gives one vertex, a sphere gives two, a boundary edge gives one edge, and an interior edge gives two. Writing $d$ and $s$ for the numbers of disks and spheres in the reduced domain, we obtain a connected graph with $d+2s$ vertices and $(d-1)+2s$ edges. Hence it is a tree. In the doubled tree, each disk vertex has degree $b+2i$, and the degree of each sphere vertex is unchanged. Write $A$ and $G$ for its numbers of nonconstant and constant vertices. Then $A\leq2q$. For each constant vertex $v$,
\[
    \deg(v)+m(v)\geq3, \qquad \sum_v m(v)\leq3,
\]
where $m(v)$ counts the auxiliary root marks when the root is constant. If the doubled tree has more than one vertex, each nonconstant vertex has degree at least $1$, and therefore
\[
    -2=\sum_v\bigl(\deg(v)-2\bigr) \geq-A+G-3.
\]
Thus $G\leq A+1$, and the original reduced domain has at most
\begin{equation}\label{eq:relative-component-bound}
    A+G\leq2A+1\leq4q+1
\end{equation}
components. The single-vertex case satisfies the same bound when $q\geq1$. If $q=0$, continuity makes the whole map constant at a point of $\mathcal{K}$. Such maps represent only finitely many classes, since $\mathcal{K}$ has finitely many connected components.

We now apply bubble tree compactness on each component, keeping track of the marked points corresponding to the nodes. Let $\{u_j:(\Sigma_j,\Gamma_j)\to(N,\mathcal{K})\}$ be a sequence with $E(u_j)\leq\Lambda$. We may restrict to maps with a nonconstant component and perform the reduction just described. By the choice of $\varepsilon_0$ before Theorem~\ref{Main Theorem 1}, we have
\[
    q\leq Q:=\left\lfloor\frac{\Lambda}{\varepsilon_0^2}\right\rfloor.
\]
By \eqref{eq:relative-component-bound}, there are at most $4Q+1$ components. Passing to a subsequence, we fix the rooted incidence tree, the disk and sphere vertices, the vertices carrying constant maps, the node types, and the cyclic orders at the disk boundaries. Identify the components conformally with standard disks and spheres, preserving their orientations. On the root disk choose the parametrization so that the three auxiliary boundary marks have fixed preimages in cyclic order. There are now finitely many sequences of harmonic maps on fixed domains, with finitely many marked points whose positions may vary.

The tension fields of the maps on the disk components vanish, so the compactness theorem in \cite[Theorem~1.1 and Section~5]{Jost-Liu-Zhu2019} applies on each disk. For the sequences of harmonic spheres, we apply \cite[Theorem~2.2]{Parker}, as in \cite[Section~4]{ChenLiHomotopy2014}. After passing to a common subsequence, we obtain harmonic base maps and finitely many nonconstant harmonic disk and sphere bubbles, smooth convergence on compact subsets away from the attaching points, and the energy identity on each component. By the no-neck property in these two results, the diameter of the image of each neck region tends to zero as we first pass to the limit along the sequence and then exhaust the components away from the attaching points. At a boundary concentration point, the estimates in \cite[Section~5]{Jost-Liu-Zhu2019} also apply to the transition from a boundary scale to the scale of an interior sphere bubble. In that case we retain a constant disk component when needed to attach the sphere bubble by an interior node. By the removable singularity theorems, the limiting maps extend smoothly across the attaching points.

We keep the two marked points of each original node on their respective components until the bubble trees have been constructed. In the preceding extraction we retain the constant components separating distinct bubble branches. When several child centers coalesce on the parent at distances large compared with their scales, rescaling by the diameter of the set of centers separates at least two branches. At the boundary we include the reflected centers and take the upper half of the rescaled domain. Repeating this for the smaller groups of centers with coincident limits gives distinct attaching points on each component. After passing to a subsequence, each mark either converges away from the attaching points in the coordinates of a component or lies between two successive component scales. Indeed, if a mark approaches an attaching point, we pass to the corresponding child whenever the distance of the mark from its center is bounded by a fixed multiple of the child scale. Since the tree is finite, the mark eventually lies either away from the attaching points of a component or in the neck region between two consecutive components.

In the latter case, let $r_j$ and $R_j$ be the inner and outer scales, respectively. In the annular or half-annular coordinates centered at the child, the mark $z_j$ satisfies
\[
    \frac{r_j}{|z_j|}\longrightarrow0,\qquad \frac{|z_j|}{R_j}\longrightarrow0.
\]
For the finitely many such marks in this neck region, pass to a subsequence so that all ratios of their distances from the center have limits in $[0,\infty]$. For each group with mutually comparable distances, choose one mark $z_j$ and use the coordinate $z/|z_j|$. Since $r_j/|z_j|\to0$ and $R_j/|z_j|\to\infty$, the two ends correspond to $0$ and $\infty$. The marks in this group have finite nonzero limits after passing to a subsequence. In order of decreasing scale we thus insert spheres on an interior annular neck region and disks on a boundary half-annular neck region. The limiting maps on these components are constant by the no-neck property.

We next separate the marks with the same limit on any one component, including the components just inserted. If several marked points converge to the same interior point, translate one of the points to the origin and divide the coordinates by the diameter of the cluster. The attaching point on the new sphere corresponding to the parent component is then at infinity, and at least two child points or clusters have distinct finite limits. These limits give the marked points on the new sphere.

In an upper half-plane chart we include the conjugates of the interior marks when determining which marked points have the same limit. For a cluster invariant under conjugation, translate by the real part of one of its points and dilate by the reciprocal of its diameter. Taking the upper half of the rescaled sphere gives a disk with the inherited boundary order. In particular, if a single interior mark $z_j=x_j+iy_j$ tends to a regular boundary point, then $(z-x_j)/y_j$ places the mark at $i$ and the parent boundary node at infinity. Its sphere branch attaches at the interior point $i$ of this constant disk. A cluster separated from its conjugate is resolved in the interior.

Repeat the rescaling for each group of marks which still have the same limit. At each rescaling by the diameter, at least two points in the group, including the reflected points in a boundary chart, have distinct limits. Each group to be separated at the next step is therefore strictly smaller. Thus after finitely many steps all marks are distinct on each component, and every original interior mark lies in the interior. The maps on the additional components are constant by convergence at a regular point or by vanishing oscillation on the neck region.

We now identify the two limiting marks of each original node. They have the same image, since for every $j$ their images agree and the maps converge uniformly near each mark in the final component coordinates. At the attaching points of each bubble tree the adjacent limiting values agree by the no-neck property. Replacing each original vertex by its component tree and reconnecting the original edges gives a tree. Its disk vertices remain connected along boundary edges, and the boundary marks retain their cyclic orders. We obtain a finite oriented nodal disk $(\Sigma_\infty,\Gamma_\infty)$ and a continuous harmonic map
\[
    u_\infty:(\Sigma_\infty,\Gamma_\infty)\longrightarrow(N,\mathcal{K}).
\]
The restriction of $u_\infty$ to each disk component has free boundary on $\mathcal{K}$. Constant disk components take their values in $\mathcal{K}$, since their boundary values are limits of values in the closed submanifold $\mathcal{K}$. Summing the energy identities over the components gives $E(u_\infty)\leq\Lambda$.

We compare the two homotopy classes on a common smooth disk. Choose disjoint coordinate disks or half-disks of radius $\delta$ about the preimages of the nodes on each component of $\Sigma_\infty$. For fixed $\delta>0$ sufficiently small and $j$ sufficiently large, the component coordinates identify the complements of the open disks and half-disks of radius $\delta/2$ with disjoint subdomains of the original components before identification. At each original mark, compose the coordinate identification with a diffeomorphism tending smoothly to the identity which takes the limiting mark to the moving mark. These diffeomorphisms can be supported in disjoint coordinate neighborhoods and preserve the boundary, since the marks have been separated.

Inside the images of the disks and half-disks of radius $\delta/2$ about the original marks, choose smaller neighborhoods on each of which the oscillation of $u_j$ is less than $1/j$. Smoothing the original nodes in these neighborhoods gives an oriented disk $S_j$ and an oriented normalization
\[
    q_j:(S_j,\partial S_j)\longrightarrow(\Sigma_j,\Gamma_j)
\]
which is the identity outside these neighborhoods.

In $S_j$ the complementary regions between the truncated components are annuli at interior nodes and strips at boundary nodes. Indeed, for a bubble branch they are the regions between the two truncation circles or semicircles in the rescaling coordinates. An intermediate rescaling separates such a region into the new truncated component and the neck regions joining it to the adjacent components. At an original node the two punctured neighborhoods are joined by the annulus or strip used in the construction of $q_j$.

Define
\[
    p_j:(S_j,\partial S_j)\longrightarrow(\Sigma_\infty,\Gamma_\infty)
\]
by the inverse component identifications outside the disks and half-disks of radius $\delta$. In the above coordinates, use
\[
    (r,\theta)\longmapsto(2r-\delta,\theta),\qquad \delta/2\leq r\leq\delta,
\]
on each annulus or half-annulus and collapse the intervening annulus or strip to the corresponding node. At $r=\delta/2$ the radial coordinate $2r-\delta$ vanishes, so the two extensions agree at the node. On the complement of the collapsed annuli and strips, $p_j$ is an orientation-preserving homeomorphism onto the complement of the nodes. The half-annular coordinates preserve the cyclic order of the boundary branches. Thus $p_j$ is an oriented normalization of $\Sigma_\infty$.

For fixed $\delta$, the maps $u_j\circ q_j$ converge uniformly in the component coordinates outside the disks and half-disks of radius $\delta/2$. On $\delta/2\leq r\leq\delta$ the change in the limiting map caused by the radial reparametrization is bounded by its oscillation on the corresponding disk or half-disk of radius $\delta$. On a neck region arising from bubbling, the oscillation of $u_j\circ q_j$ tends to zero as $j\to\infty$ and then $\delta\searrow0$ by the no-neck property. On the annulus or strip at an original node, the same conclusion follows from convergence near the two separated marks and the choice of the smoothing neighborhoods. The values at the two ends of each annulus or strip approach the common nodal value in these successive limits by continuity of the two limiting maps. Taking $\delta=\delta_j\searrow0$ by a diagonal argument, simultaneously for the finitely many components, annuli and strips, we obtain
\begin{equation}\label{eq:relative-uniform-recovery}
    \sup_{x\in S_j} d_h\bigl(u_j(q_j(x)),u_\infty(p_j(x))\bigr) \longrightarrow0.
\end{equation}

Finally, two sufficiently close maps $(S_j,\partial S_j)\to(N,\mathcal{K})$ are homotopic through maps taking $\partial S_j$ into $\mathcal{K}$. Use the auxiliary metric constructed before \eqref{eq: second vari}, for which $\mathcal{K}$ is totally geodesic. Compactness gives a uniform neighborhood of the diagonal in which the unique short geodesic depends continuously on its endpoints. Shrink this neighborhood so that whenever both endpoints lie in $\mathcal{K}$, their short intrinsic geodesic has length below the ambient injectivity radius. Since $\mathcal{K}$ is totally geodesic, this is the unique short ambient geodesic. Thus the pointwise geodesic homotopy maps $\partial S_j$ into $\mathcal{K}$ at each time.

By \eqref{eq:relative-uniform-recovery}, $u_j\circ q_j$ and $u_\infty\circ p_j$ are homotopic through maps $(S_j,\partial S_j)\to(N,\mathcal{K})$ for all sufficiently large $j$. Identifying $S_j$ with $D$ by an orientation-preserving homeomorphism and using the fact that the class represented by each map is independent of the choice of oriented normalization, we obtain
\[
    [u_j]_{D}=[u_\infty]_{D}
\]
for all sufficiently large $j$ in this subsequence. If $\mathscr{F}_\Lambda$ were infinite, we could choose a sequence of representatives with pairwise distinct free homotopy classes $[u_j]_D$. The preceding argument would give a subsequence with an eventually constant class, a contradiction. Thus $\mathscr{F}_\Lambda$ is finite.
\end{proof}

\subsection{Embedded disks of uniformly bounded area in distinct free homotopy classes}
\label{subsec:relative-disk-family}

In this subsection, we construct a fixed pair $(N,\mathcal{K})$ and infinitely many conformal embeddings of the disk with uniformly bounded area in pairwise distinct free homotopy classes. The doubled spheres also represent pairwise distinct free homotopy classes.

We identify $(D,g_D)$ with the closed upper hemisphere of the unit round $2$-sphere and denote reflection across the equator by $R$.

\begin{prop}\label{prop:relative-disk-family}
Let $P=\mathbb{T}^3\#\mathbb{T}^3$ and let $B$ be a small smoothly embedded closed $3$-ball in the first summand of $P$, disjoint from the sphere given by the connected sum. Set
\[
    W=P\setminus\operatorname{int}B, \qquad N=W_+\cup_{\partial W}W_-, \qquad \mathcal{K}=\partial W,
\]
where $W_+$ and $W_-$ are two copies of $W$. Let $r:N\to N$ be the reflection interchanging $W_+$ and $W_-$. There exist a smooth metric $h$ on $N$ for which $r$ is an isometry and smooth conformal embeddings
\[
    u_j:(D,g_D)\longrightarrow (N,h),\qquad j\geq1,
\]
with the following properties.
\begin{enumerate}
    \item For every $j$, $u_j(D)\subset W_+$ and $u_j^{-1}(\mathcal{K})=\partial D$. The images $u_j(D)$ coincide near their common boundary, are totally geodesic there and meet $\mathcal{K}$ orthogonally. In particular,
    \begin{equation}\label{eq:disk-family-boundary}
        u_j(\partial D)\subset\mathcal{K}, \qquad du_j(\nu)\perp T_{u_j}\mathcal{K},
    \end{equation}
    where $\nu$ is the outward unit conormal of $(D,g_D)$. Moreover, $\tau_{g_D}(u_j)=0$ near $\partial D$ for every $j$.
    \item For some $\Lambda<\infty$ independent of $j$,
    \begin{equation}\label{eq:disk-family-energy}
        E(u_j)=\operatorname{Area}_h(u_j(D))\leq \Lambda.
    \end{equation}
    The free homotopy classes $[u_j]\in[(D,\partial D),(N,\mathcal{K})]$ are pairwise distinct.
    \item We may take $u_j=w_j|_D$, where $w_j:(\mathbb{S}^2,g_{\mathrm{round}})\to(N,h)$ are smooth conformal embeddings satisfying
    \begin{equation}\label{eq:disk-family-double}
        w_j\circ R=r\circ w_j, \qquad E(w_j)=2E(u_j)\leq2\Lambda.
    \end{equation}
    The free homotopy classes $[w_j]$ are pairwise distinct.
\end{enumerate}
\end{prop}

\begin{proof}
Choose a smooth disk $A_0\subset\mathcal{K}$ with boundary $C$, and choose a metric $h_{\mathcal{K}}$ on $\mathcal{K}\simeq\mathbb{S}^2$ which is a product on an annulus about $C$. Thus $C$ is a geodesic. Give $W$ a smooth metric which equals $dt^2+h_{\mathcal{K}}$ in a product neighborhood $\mathcal{K}\times[0,\delta)$ of $\partial W$, and reflect this metric across $\mathcal{K}$. The resulting metric $h$ on $N$ is smooth and $r$-invariant. In particular, $\mathcal{K}$ is totally geodesic.

We first compute the second homology group of the universal cover and the action of the deck transformations on this group. Denote the fundamental groups of the first and second torus summands in $W_+$ by $A_+$ and $B_+$, and their reflected copies by $A_-$ and $B_-$. Each is isomorphic to $\mathbb{Z}^3$. Let $S_+$ be the internal connected-sum sphere in $W_+$ and put $S_-=r(S_+)$. The torus pieces are joined in the order
\[
    B_+\ \stackrel{S_+}{\longleftrightarrow}\ A_+ \ \stackrel{\mathcal{K}}{\longleftrightarrow}\ A_- \ \stackrel{S_-}{\longleftrightarrow}\ B_-.
\]
The $A_\pm$ pieces are tori with two balls removed, and the $B_\pm$ pieces are tori with one ball removed. Since all joining spheres are simply connected, van Kampen's theorem gives
\[
    G:=\pi_1(N)=A_+*B_+*A_-*B_-.
\]
For this identification choose a base point in $\mathcal{K}$ and take the base paths in $W_-$ to be the reflections of those in $W_+$.

The universal cover of a torus with $m\geq1$ balls removed is
\[
    V=\mathbb{R}^3\setminus\bigcup_\ell\operatorname{int}B_\ell,
\]
where the disjoint closed balls $B_\ell$ form a locally finite periodic collection. This space is simply connected: filling the balls attaches simply connected spaces along simply connected spheres and does not change the fundamental group. Van Kampen's theorem applies first on finite portions and then to the union. Excision gives
\[
    H_q(\mathbb{R}^3,V;\mathbb{Z}) \simeq\bigoplus_\ell H_q(B_\ell,\partial B_\ell;\mathbb{Z})
    =\begin{cases}
        \displaystyle\bigoplus_\ell\mathbb{Z},&q=3,\\
        0,&q\neq3.
    \end{cases}
\]
Here and below the direct sums contain only finite sums, as singular chains have compact support. The long exact sequence of the pair therefore shows that the boundary spheres form a free basis of $H_2(V;\mathbb{Z})$.

The universal cover $\pi:\widetilde{N}\to N$ is obtained by joining these simply connected covering pieces along their boundary spheres. Their adjacency graph is the tree associated with the above free product: a reduced loop would give a nonempty reduced word equal to the identity. This also verifies directly that the resulting covering is simply connected. There is one $G$-orbit of edges for each of the three spheres $S_+,\mathcal{K},S_-$, and each edge has trivial stabilizer. The Mayer--Vietoris sequence gives
\[
    \bigoplus_e H_2(S_e;\mathbb{Z}) \longrightarrow\bigoplus_v H_2(V_v;\mathbb{Z}) \longrightarrow H_2(\widetilde{N};\mathbb{Z}) \longrightarrow\bigoplus_e H_1(S_e;\mathbb{Z})=0.
\]
In the middle direct sum every boundary sphere of every vertex piece is an independent generator. For each edge the first map identifies the two generators corresponding to its boundary sphere, with the same intrinsic orientation; it imposes no other relation. This description also applies to the infinite tree, since the lifted joining spheres are locally finite and each singular chain meets only finitely many pieces. Consequently, as a left $\mathbb{Z}[G]$-module,
\begin{equation}\label{eq:disk-family-cover-homology}
    H_2(\widetilde{N};\mathbb{Z}) =\mathbb{Z}[G]e_+\oplus\mathbb{Z}[G]e_0 \oplus\mathbb{Z}[G]e_-.
\end{equation}
Here $e_0$ is the class of a fixed lift $\mathcal{K}_0$ of $\mathcal{K}$, and $e_\pm$ are the classes of lifts of $S_\pm$ adjacent to the covering torus pieces on the respective sides of $\mathcal{K}_0$. A deck transformation $\gamma\in G$ acts by $\gamma(ge_t)=(\gamma g)e_t$. We orient all other lifted spheres by translating the chosen parametrizations, so that this action introduces no signs.

Since $\mathcal{K}$ is simply connected, $\pi|_{\mathcal{K}_0}:\mathcal{K}_0\to\mathcal{K}$ is a diffeomorphism. Every continuous $u:(D,\partial D)\to(N,\mathcal{K})$ therefore has a unique lift $\widetilde{u}$ with $\widetilde{u}(\partial D)\subset\mathcal{K}_0$. Define
\[
    I(u)=\widetilde{u}_*[D,\partial D] \in H_2(\widetilde{N},\mathcal{K}_0;\mathbb{Z}).
\]
Let $H:D\times[0,1]\to N$ be a homotopy with $H(\partial D\times[0,1])\subset\mathcal{K}$. Lift $H$ starting from the chosen lift of $H(\cdot,0)$. Since $\partial D\times[0,1]$ is connected, its image under the lift lies in $\mathcal{K}_0$. Hence $I(H(\cdot,0))=I(H(\cdot,1))$. The long exact sequence in homology of the pair $(\widetilde{N},\mathcal{K}_0)$ and $H_1(\mathcal{K}_0)=0$ give
\begin{equation}\label{eq:disk-family-relative-homology}
    H_2(\widetilde{N},\mathcal{K}_0;\mathbb{Z}) \simeq H_2(\widetilde{N};\mathbb{Z})/\mathbb{Z} e_0.
\end{equation}

We now construct properly embedded disks and compute their invariants. For $0<\varepsilon<\delta/2$, round the corner of
\[
    (A_0\times\{\varepsilon\})\cup(C\times[0,\varepsilon])
\]
along $C\times\{\varepsilon\}$, leaving $C\times[0,\varepsilon/4]$ unchanged. The resulting smooth disk $D_0$ satisfies $\partial D_0=C$ and $D_0\cap\mathcal{K}=C$. Together with $A_0$ it bounds a ball $U$ in $\mathcal{K}\times[0,\delta)$. Fix an orientation of $N$, orient $U$ accordingly, and orient $D_0$ by its boundary orientation as part of $\partial U$. Orient $A_0$ and then $\mathcal{K}$ so that, as oriented chains,
\[
    \partial U=D_0-A_0.
\]
The lift of $U$ attached to $\mathcal{K}_0$ shows that $I(D_0)=0$. Here the notation $I(D_0)$ means the invariant of any orientation-preserving parametrization of $D_0$.

The closure of the complement of $U$ in the first torus piece has the same fundamental group as the piece, since restoring $U$ attaches a ball along the simply connected disk $D_0$. Choose $p\in\operatorname{int}D_0$ outside $C\times[0,\varepsilon/4]$, $q\in S_+$, and a reference arc $\beta_0$ from $p$ to $q$ whose interior lies in the interior of this complement. Join the base point in $\mathcal{K}$ to $p$ by a path in $\mathcal{K}$ to $C$ followed by a path in $D_0$. With this identification, represent a primitive element $a\in A_+$ by a loop based at $p$. For every $j\geq1$, the homotopy class of $a^j\beta_0$ relative to its endpoints has a smooth embedded representative $\beta_j$. Indeed, by general position, a smooth path in a $3$-manifold with distinct endpoints can be perturbed to an embedded arc relative to its endpoints. Choose all these arcs with the same prescribed normal endpoint directions. Their interiors lie in the first torus piece and are disjoint from $D_0,S_+,\mathcal{K}$. We choose the endpoint neighborhoods and the tubes below disjoint from $C\times[0,\varepsilon/4]$.

Fix the lift of $D_0$ attached to $\mathcal{K}_0$, and choose the base lift of $S_+$ by lifting $\beta_0$ from this disk. With the deck convention determined by lifting the loop $a$, the lift of $\beta_j$ ends on the sphere indexed by $a^j$. These spheres are distinct, since $a$ has infinite order and edge stabilizers are trivial.

Delete a small disk about $p$ from $D_0$ and a small disk about $q$ from $S_+$. Join their boundary circles by the lateral boundary of a thin embedded tubular neighborhood of $\beta_j$, and round the junctions. This interior connected sum of a disk and a sphere is a smooth properly embedded disk $D_j\subset W_+$ which agrees with $D_0$ near $C$. Orient $D_j$ to agree with $D_0$ on $C\times[0,\varepsilon/4]$. Orient $S_+$ as the boundary of the second punctured torus piece, using the orientation induced from $N$. The arcs approach $D_0$ from outside $U$ and $S_+$ from the first torus piece, so these orientations give the connected-sum relation with a plus sign for every $j$. Use this orientation to define $e_+$. The lifts of $D_j$ and $D_0$ meeting $\mathcal{K}_0$ have the same oriented boundary. Their difference, minus the oriented lift of $S_+$ indexed by $a^j$, is the boundary of the $3$-dimensional handle, with its junctions rounded. Passing from this absolute cycle identity to relative homology gives
\begin{equation}\label{eq:disk-family-relative-class}
    [\widetilde{D}_j,\partial\widetilde{D}_j] -[\widetilde{D}_0,\partial\widetilde{D}_0] =a^j e_+ \quad\text{in }H_2(\widetilde{N},\mathcal{K}_0;\mathbb{Z}).
\end{equation}
Since $I(D_0)=0$, the identification \eqref{eq:disk-family-relative-homology} gives
\[
    I(D_j)=a^j e_+\pmod{\mathbb{Z} e_0}.
\]
These elements are pairwise distinct by \eqref{eq:disk-family-cover-homology}. Since $I$ is invariant under homotopies through maps $(D,\partial D)\to(N,\mathcal{K})$, the disks represent pairwise distinct free homotopy classes.

The tube radius can be chosen separately for every $j$ to give a uniform area bound. For a fixed smooth embedded arc $\beta_j$ of length $L_j$, let $s_j>0$ be small enough that its tubular neighborhood and the endpoint modifications are embedded. Fermi coordinates give, as $s\searrow0$,
\[
    \operatorname{Area}_h(\text{lateral tube of radius }s) =2\pi s L_j+O_j(s^2),
\]
and the portions where the tube is joined smoothly to the two surfaces have area $O_j(s^2)$. The constants in these estimates may depend on the fixed arc and its endpoint geometry. Choose $0<r_j<s_j$ so that the total added area is at most $1$. Deleting the endpoint disks only decreases area, and hence
\begin{equation}\label{eq:disk-family-area}
    \operatorname{Area}_h(D_j) \leq\operatorname{Area}_h(D_0)+\operatorname{Area}_h(S_+)+1 =:\Lambda.
\end{equation}

To distinguish the free homotopy classes of the doubled spheres, set $\Sigma_j=D_j\cup r(D_j)$. Near $C$ the union agrees with $C\times(-\varepsilon/4,\varepsilon/4)$, so $\Sigma_j$ is a smooth embedded sphere. Orient it to agree with $D_j$ on the $W_+$ half. Its $W_-$ half then has the negative of the pushforward orientation of $D_j$ under $r$. The reflection fixes the base point in $\mathcal{K}$ and induces an automorphism $\rho:G\to G$ interchanging $A_+$ with $A_-$ and $B_+$ with $B_-$. Its lift $\widetilde{r}$ fixing a point of $\mathcal{K}_0$ fixes $\mathcal{K}_0$ pointwise. Choose the base lift and orientation of $S_-$ by reflecting the chosen lift and orientation of $S_+$. Therefore
\[
    \widetilde{r}_*(ge_+)=\rho(g)e_-, \qquad \widetilde{r}_*(ge_0)=\rho(g)e_0.
\]

Put $b=\rho(a)\in A_-$. The lift of $\Sigma_j$ meeting $\mathcal{K}_0$ is $\widetilde{D}_j\cup\widetilde{r}(\widetilde{D}_j)$. The double of $D_0$ bounds the ball $U\cup_{A_0}r(U)$. Applying the chain relation used in \eqref{eq:disk-family-relative-class} on both halves, with the negative orientation on the reflected half, gives
\begin{equation}\label{eq:disk-family-closed-class}
    c_j:=[\widetilde{\Sigma}_j] =a^j e_+-b^j e_- \quad\text{in }H_2(\widetilde{N};\mathbb{Z}).
\end{equation}

If orientation-preserving parametrizations of $\Sigma_i$ and $\Sigma_j$ were freely homotopic, lifting the homotopy would give $c_j=\gamma c_i$ for some $\gamma\in G$. Comparing the distinct $e_+$ and $e_-$ summands in \eqref{eq:disk-family-cover-homology} yields
\[
    \gamma a^i=a^j,\qquad \gamma b^i=b^j, \qquad\text{hence}\qquad \gamma=a^{j-i}=b^{j-i}.
\]
Distinct factors in a free product have trivial intersection, and $a,b$ have infinite order. It follows that $i=j$ and $\gamma=1$. Thus these classes lie in distinct orbits under the action of the deck transformations.

It remains to choose the parametrizations so that they are conformal and equivariant. Apply uniformization to the smooth induced metric on the oriented sphere $\Sigma_j$, obtaining an orientation-preserving conformal diffeomorphism $f_j:\mathbb{S}^2\to\Sigma_j$. The involution $f_j^{-1}\circ r\circ f_j$ is anti-conformal and has a fixed circle. Choose three distinct points of this circle. In the Riemann sphere coordinate, an orientation-preserving M\"obius transformation sends them to $0,1,\infty$. The conjugated anti-conformal involution fixes these three points. Its composition with complex conjugation is a holomorphic M\"obius transformation fixing $0,1,\infty$, and is therefore the identity. Thus this involution is complex conjugation. A fixed orientation-preserving conformal change of spherical coordinates identifies its fixed circle with the standard equator, yielding an orientation-preserving conformal parametrization $w_j$ with
\[
    w_j\circ R=r\circ w_j.
\]
If necessary, precompose with the round rotation $(x_1,x_2,x_3)\mapsto(x_1,-x_2,-x_3)$, which preserves orientation, commutes with $R$, and exchanges the hemispheres. We can therefore arrange that $w_j(D)=D_j$ for the same upper hemisphere $D$ for every $j$.

The restrictions $u_j=w_j|_D$ are smooth orientation-preserving conformal embeddings with $u_j(D)=D_j\subset W_+$ and $u_j^{-1}(\mathcal{K})=\partial D$. Differentiating $w_j\circ R=r\circ w_j$ along the equator, we see that $dw_j$ maps the $(-1)$-eigenspace of $dR$, spanned by $\nu$, into the normal line of $\mathcal{K}$. This proves \eqref{eq:disk-family-boundary}. Near $C$, all the disks agree with $C\times[0,\varepsilon/4]$, which is totally geodesic in the product metric since $C$ is a geodesic of $(\mathcal{K},h_{\mathcal{K}})$. Hence $\tau_{g_D}(u_j)=0$ near $\partial D$.

By conformality and \eqref{eq:disk-family-area}, $E(u_j)=\operatorname{Area}_h(D_j)\leq\Lambda$, which gives \eqref{eq:disk-family-energy}. Reflection invariance gives $E(w_j)=2E(u_j)$ and hence \eqref{eq:disk-family-double}. The classes $[u_j]$ are pairwise distinct by \eqref{eq:disk-family-relative-class}, and so are the classes $[w_j]$ by \eqref{eq:disk-family-closed-class} and the computation of the orbits above.
\end{proof}

\subsection{Finite-time singularities of free boundary flows}
\label{subsec:flow-singularities}

In this subsection, we give a criterion for finite-time singularities of the free boundary harmonic map heat flow with a general supporting submanifold. By Theorem~\ref{thm:relative-homotopy-finiteness}, infinitely many disks in Proposition~\ref{prop:relative-disk-family} satisfy this criterion. For the same initial disks, reflection and the compactness theorem for branched conformal immersions of closed surfaces \cite{ChenLiWillmore2014} also imply that the free boundary mean curvature flow develops a curvature singularity in finite time.

For a map from a fixed Riemannian disk $(D,g)$, we write
\[
    E(u)=\frac{1}{2}\int_D |du|_g^2\,dV_g, \qquad \tau_g(u)=\operatorname{tr}_g\nabla du.
\]
For an immersion $F$, the mean curvature vector $H$ in $N$ is the trace of its second fundamental form, so $\tau_{F^*h}(F)=H$. If $F$ is conformal for $g$, then $E(F)=\operatorname{Area}(F)$.

\begin{theorem}\label{thm:free-boundary-flow-singularities}
Let $(N,h)$ be a closed Riemannian manifold and let $\mathcal{K}\subset N$ be a nonempty closed smooth embedded submanifold, with $1\leq\dim\mathcal{K}\leq\dim N-1$.
\begin{enumerate}
    \item Let $g$ be a fixed smooth Riemannian metric on $D$ and $\nu$ the outward unit conormal of $(D,g)$. Suppose that the harmonic map heat flow from $(D,g)$ into $N$ with free boundary on $\mathcal{K}$,
    \begin{equation}\label{eq:free-boundary-heat-flow}
        \partial_tu=\tau_g(u),\qquad u(\partial D,t)\subset\mathcal{K},\qquad du(\nu)\perp T_{u}\mathcal{K}\quad\text{on }\partial D,
    \end{equation}
    admits a local regular solution with smooth initial map $u_0:(D,\partial D)\to(N,\mathcal{K})$. Suppose that no harmonic map $v$ from an oriented stratified disk to $N$ with free boundary on $\mathcal{K}$ satisfies
    \[
        [v]_D=[u_0],\qquad E(v)\leq E(u_0).
    \]
    Then the maximal existence time of the regular solution is finite.

    \item Let
    \[
        W=(\mathbb{T}^3\#\mathbb{T}^3)\setminus\operatorname{int}B, \qquad N=W_+\cup_{\partial W}W_-, \qquad \mathcal{K}=\partial W\simeq\mathbb{S}^2,
    \]
    where the smoothly embedded closed 3-ball $B$, the reflection invariant metric $h$ and the smooth conformal embeddings $u_j:(D,\partial D)\to(N,\mathcal{K})$ are as in Proposition~\ref{prop:relative-disk-family}. Take $h$ to be a product metric in a tubular neighborhood of $\mathcal{K}$. Let $(D,g_D)$ be the unit round upper hemisphere. The maps $u_j$ represent pairwise distinct free homotopy classes and satisfy
    \[
        u_j(D)\subset W_+,\qquad \sup_j E(u_j)=\sup_j\operatorname{Area}_h(u_j(D))<\infty.
    \]
    For each $u_j$ in an infinite subsequence, both of the following assertions hold.
    \begin{itemize}
        \item The harmonic map heat flow \eqref{eq:free-boundary-heat-flow} from $(D,g_D)$ into $N$ with free boundary on $\mathcal{K}$ and initial map $u_j$ develops a singularity in finite time.
        \item The mean curvature flow \eqref{eq:intro-free-boundary-mean-curvature-flow} with free boundary on $\mathcal{K}$ and initial surface $u_j(D)$ also develops a singularity in finite time. The second fundamental form of the time slices is unbounded as $t$ approaches the maximal existence time.
    \end{itemize}
\end{enumerate}
\end{theorem}

\begin{proof}
\noindent\emph{Free boundary harmonic map heat flow.} On every time interval on which the solution is smooth, the first variation of the Dirichlet energy gives
\begin{align*}
    \frac{d}{dt}E(u(t)) &=-\int_D\langle\tau_g(u),\partial_tu\rangle\,dV_g +\int_{\partial D}\langle du(\nu),\partial_tu\rangle\,ds_g \notag\\
    &=-\int_D|\partial_tu|^2\,dV_g.
\end{align*}
Indeed, $\partial_tu$ is tangent to $\mathcal{K}$ along the boundary, whereas $du(\nu)$ is normal to $\mathcal{K}$. Consequently,
\begin{equation}\label{eq:heat-integrated-dissipation}
    E(u(T))+\int_0^T\int_D|\partial_tu|^2\,dV_g\,dt=E(u_0).
\end{equation}
If the solution is smooth only for positive time, we first integrate between two positive times and then let the earlier time tend to zero, using continuity at $t=0$ in the energy norm.

Suppose that $u$ is smooth for all positive time. By \eqref{eq:heat-integrated-dissipation}, there are times $t_i\to\infty$ such that, for $u_i=u(\cdot,t_i)$,
\begin{equation}\label{eq:heat-flow-times}
    E(u_i)\leq E(u_0),\qquad \|\tau_g(u_i)\|_{L^2(D,g)}^2 =\int_D|\partial_tu(\cdot,t_i)|^2\,dV_g\longrightarrow0.
\end{equation}
The metric $g$ is fixed, and each $u_i$ satisfies the free boundary conditions in \eqref{eq:free-boundary-heat-flow}. Applying the bubble tree convergence theorem in \cite[Theorem~1.1]{Jost-Liu-Zhu2019}, we obtain, after passing to a subsequence, a base map on $D$, finitely many harmonic disk bubbles with free boundary on $\mathcal{K}$, and finitely many harmonic sphere bubbles. By \eqref{eq:heat-flow-times}, $\tau_g(u_i)\to0$ in $L^2(D,g)$, so the base map is harmonic. We retain the constant components needed to separate attaching points, inserting a constant disk when a sphere branch would otherwise meet a disk at its boundary. We thus obtain a harmonic map $v:(\Sigma,\Gamma)\to(N,\mathcal{K})$ from an oriented stratified disk, with
\begin{equation}\label{eq:heat-limit-tree-energy}
    E(v)=\lim_{i\to\infty}E(u_i)\leq E(u_0).
\end{equation}

The convergence is uniform on compact subsets of each component away from the attachment points by the local $W^{2,2}$ estimates, and the diameter of the image of each neck region tends to zero by \cite[Section~5]{Jost-Liu-Zhu2019}. Applying the construction of \eqref{eq:relative-uniform-recovery} to this fixed disk gives oriented normalizations $p_i:(D,\partial D)\to(\Sigma,\Gamma)$ such that $\sup_D d_h(u_i,v\circ p_i)\to0$. Joining $u_i$ to $v\circ p_i$ pointwise by short geodesics for the auxiliary metric used in the proof of Theorem~\ref{thm:relative-homotopy-finiteness}, we obtain, for all sufficiently large $i$,
\[
    [u_i]=[v\circ p_i]=[v]_D \quad\text{in }[(D,\partial D),(N,\mathcal{K})].
\]
Since $u(\partial D,t)\subset\mathcal{K}$ for $0\leq t\leq t_i$, the flow gives a homotopy from $u_0$ to $u_i$. Hence $[u_i]=[u_0]$. Together with \eqref{eq:heat-limit-tree-energy}, this contradicts the hypothesis in (1).

For (2), let $u_j:(D,\partial D)\to(N,\mathcal{K})$ and $w_j:\mathbb{S}^2\to N$ be the conformal embeddings of the disk and their equivariant doubles given by Proposition~\ref{prop:relative-disk-family}. Write $R$ for equatorial reflection on the round sphere and $r$ for reflection on $N$. Thus
\begin{equation}\label{eq:initial-flow-equivariance}
    w_j\circ R=r\circ w_j, \qquad w_j|_D=u_j.
\end{equation}
Let $\Lambda$ be the uniform upper bound for the areas of the disks in Proposition~\ref{prop:relative-disk-family}. Then
\[
    E(u_j)=\operatorname{Area}_h(u_j(D))\leq\Lambda,\qquad E(w_j)=\operatorname{Area}_h(w_j(\mathbb{S}^2))\leq2\Lambda.
\]
The free homotopy classes $[u_j]$ are pairwise distinct, as are the classes $[w_j]$. By Theorem~\ref{thm:relative-homotopy-finiteness}, only finitely many of the classes $[u_j]$ are represented by harmonic maps from oriented stratified disks with free boundary on $\mathcal{K}$ and total energy at most $\Lambda$. By \cite[Theorem~1.1 and its proof in Sections~4.1--4.3]{ChenLiHomotopy2014}, only finitely many of the classes $[w_j]$ are represented by harmonic maps from oriented stratified $2$-spheres of total energy at most $2\Lambda$. In that proof, the rescalings in oriented isothermal coordinates preserve orientation, and the parametrizations of the bubble spheres can be chosen to preserve orientation as well. The modifications near the nodes do not change the resulting degree $+1$ on each component. Any two such normalizations are homotopic by the Hurewicz isomorphism, since the stratified sphere is simply connected and both normalizations send the fundamental class of $\mathbb{S}^2$ to the sum of the fundamental classes of its components. Discard the indices corresponding to either finite set of classes. We continue to denote the remaining embeddings and their doubles by $u_j$ and $w_j$, respectively.

The harmonic map heat flow from $\mathbb{S}^2$ into $N$ with smooth initial map $w_j$ admits a smooth solution for a short time. Since $R$ and $r$ are isometries, uniqueness implies that the solution preserves the equivariance in \eqref{eq:initial-flow-equivariance}. Restriction to the fixed round hemisphere gives a local regular solution of \eqref{eq:free-boundary-heat-flow}. Along the equator, the unit conormal of the hemisphere is a $(-1)$-eigenvector of $dR$. By equivariance, its image under the differential of the evolving map lies in the $(-1)$-eigenspace of $dr$ and is therefore normal to $\mathcal{K}$. By (1), the maximal existence time of the regular solution with initial map $u_j$ is finite.

\smallskip\noindent\emph{Free boundary mean curvature flow.} Fix $j$ in the subsequence chosen above. Let $F:\mathbb{S}^2\times[0,T_j)\to N$ be the maximal smooth mean curvature flow of the doubled sphere with $F(\cdot,0)=w_j$ and $\partial_tF=H$. Short-time existence and preservation of embeddedness follow from \cite[Lemmas~3.1 and~3.2(ii)]{Huisken1986}. The map $r\circ F\circ R$ satisfies the same mean curvature flow equation with the same initial parametrization, so uniqueness gives
\begin{equation}\label{eq:mcf-reflection-equivariance}
    F(\cdot,t)\circ R=r\circ F(\cdot,t) \qquad(0\leq t<T_j).
\end{equation}
Here uniqueness follows by writing nearby evolving hypersurfaces as normal graphs: the difference of two graph solutions satisfies a linear uniformly parabolic equation with zero initial data. The maximum principle gives equality of the images; since both parametrizations have velocity exactly $H$, their relative reparametrization has zero time derivative, and hence is the identity.

The equator maps into $\operatorname{Fix}(r)=\mathcal{K}$. The induced metric $g_t=F(\cdot,t)^*h$ is $R$-invariant. Along the equator, $dR$ is the identity on its tangent line and minus the identity on its $g_t$-orthogonal normal line. Differentiating \eqref{eq:mcf-reflection-equivariance}, we obtain
\[
    dF(T\partial D)\subset T\mathcal{K}, \qquad dF(\nu_t)\perp T\mathcal{K},
\]
where $\nu_t$ is the outward unit conormal of $(D,g_t)$. Since $F$ is an immersion, $dF(\nu_t)$ is nonzero, so the contact is orthogonal. The same symmetry gives $dr(H)=H$ along the equator, and therefore $H$ is tangent to $\mathcal{K}$ there. If an interior point $x$ of a hemisphere mapped into $\mathcal{K}$, then $x\ne R(x)$ and $F(x,t)=F(R(x),t)$, contradicting embeddedness. Thus each open hemisphere stays in its original copy of $\operatorname{int}W$ by continuity in time. It follows that $F|_D$ is a smooth embedded free boundary mean curvature flow in $(W,\mathcal{K})$ on $[0,T_j)$.

Conversely, any smooth mean curvature flow with free boundary and initial surface $u_j(D)$ extends by reflection across $\mathcal{K}$. In the product neighborhood of $\mathcal{K}$, let $s$ be the signed distance to $\mathcal{K}$ and choose local coordinates $(y,z)$ on $\mathcal{K}$ so that the evolving disk is a graph $z=f(s,y,t)$ near a given boundary point. Orthogonal contact gives $f_s(0,y,t)=0$ and hence $f_{sy}(0,y,t)=0$. The even extension in $s$ is therefore $C^{2,1}$ across $s=0$. It satisfies the graphical mean curvature equation on both sides by reflection and on $s=0$ by continuity. Parabolic regularity gives a smooth doubled flow, with smooth initial surface $w_j(\mathbb{S}^2)$. By uniqueness of the mean curvature flow of closed surfaces, the free boundary mean curvature flow agrees with $F|_D$ as a family of surfaces throughout their common smooth existence interval.

The area dissipation identity on the closed double gives
\begin{equation}\label{eq:closed-mcf-dissipation}
    \operatorname{Area}(F(\cdot,s)) +\int_0^s\int_{\mathbb{S}^2}|H|^2\,d\mu_t\,dt =\operatorname{Area}(w_j)\leq2\Lambda.
\end{equation}

Suppose that $T_j=\infty$. From \eqref{eq:closed-mcf-dissipation} we can choose $t_i\to\infty$ with
\begin{equation*}
    \int_{\mathbb{S}^2}|H(\cdot,t_i)|^2\,d\mu_{t_i}\longrightarrow0.
\end{equation*}
By uniformization, choose orientation-preserving diffeomorphisms $\phi_i:\mathbb{S}^2\to \mathbb{S}^2$ so that $f_i=F(\cdot,t_i)\circ\phi_i$ is conformal with respect to $g_{\mathrm{round}}$. These conformal embeddings have area at most $2\Lambda$, and the squared $L^2$ norm of their mean curvature vectors in $N$ tends to zero. After an isometric embedding of $N$ into Euclidean space, their Euclidean Willmore energy is uniformly bounded, since the second fundamental form of $N$ contributes at most a constant times their area \cite[Lemma~4.1, (4.1)]{ChenLiWillmore2014}. We use the compactness theorem for branched conformal immersions of closed surfaces, together with the parametrized convergence described immediately after the theorem \cite[p.~1111, Theorem~1 and~(1)--(3)]{ChenLiWillmore2014}. See also \cite[Section~7]{ChenLiHomotopy2014}. Applying this theorem and passing to a subsequence gives either collapse to a point or a finite bubble tree of branched conformal spheres in $N$. Its area identity bounds the sum of the limiting component areas by $2\Lambda$. In the spherical case, the bubble coordinates are obtained by translations and dilations in conformal charts \cite[proof of Theorem~2.8]{ChenLiWillmore2014}. In these coordinates the maps converge weakly in $W^{2,2}$ and uniformly on compact subsets of each component away from the finite exceptional set, which contains the attachment points. Moreover, the Hausdorff $1$-content of the image of each neck region tends to zero. Since each neck image is connected, its diameter tends to zero.

Write $f_i^*h=e^{2\lambda_i}g_{\mathrm{round}}$. Since $\tau_{g_{\mathrm{round}}}(f_i)=e^{2\lambda_i}H_{f_i}$, where $H_{f_i}$ is the mean curvature vector in $N$, we obtain
\begin{align}\label{eq:mcf-L1-tension}
    \|\tau_{g_{\mathrm{round}}}(f_i)\|_{L^1(\mathbb{S}^2,g_{\mathrm{round}})} &=\int_{\mathbb{S}^2}|H(\cdot,t_i)|\,d\mu_{t_i}\notag\\
    &\leq(2\Lambda)^{1/2} \left(\int_{\mathbb{S}^2}|H(\cdot,t_i)|^2\,d\mu_{t_i}\right)^{1/2} \longrightarrow0.
\end{align}
In dimension $2$, the integral of the norm of the tension field is invariant under conformal changes of the domain metric and conformal coordinate changes. It follows from \eqref{eq:mcf-L1-tension} that the $L^1$ norm of the tension field of each rescaled map tends to zero on compact subsets away from the exceptional points. On these subsets the weak $W^{2,2}$ convergence implies strong $W^{1,p}$ convergence for every $1\leq p<\infty$ by local compactness. In a fixed isometric embedding of $N$, the terms in the harmonic map equation which are quadratic in the first derivatives therefore converge strongly in $L^1$. Passing to the limit in the weak formulation of the equation for $f_i$ and using \eqref{eq:mcf-L1-tension}, we see that the limiting map on each component is harmonic away from its finitely many exceptional points. By the removable singularity theorem \cite[Theorem~3.6]{sacks1981existence}, the limiting map extends to a smooth harmonic sphere. Since the map is conformal, its Dirichlet energy equals its area. We thus obtain a harmonic map from an oriented stratified sphere of total energy at most $2\Lambda$.

Since each orientation-preserving diffeomorphism $\phi_i$ of $\mathbb{S}^2$ is homotopic to the identity and $F$ gives a homotopy from $w_j$ to $F(\cdot,t_i)$, $[f_i]=[w_j]$. If the maps $f_i$ collapsed to a point, then for large $i$ their images would lie in a contractible normal ball, contradicting the nontriviality of $[w_j]$. In the bubble tree case, the maps converge uniformly on the truncated components and the diameters of the neck images tend to zero. As in the proof of Theorem~\ref{thm:relative-homotopy-finiteness}, we contract each neck image in a small normal ball, modify the maps on the adjacent caps in the same ball and join the uniformly close maps on the truncated components by short geodesics. The limiting harmonic map composed with the resulting pinching map from $\mathbb{S}^2$ to the stratified sphere is freely homotopic to $f_i$. Thus $[w_j]$ is represented by a harmonic map from an oriented stratified sphere of energy at most $2\Lambda$, contrary to the choice of $j$. Therefore $T_j<\infty$.

By the continuation criterion for closed mean curvature flow \cite[Theorem~7.1]{Huisken1986},
\[
    \limsup_{t\uparrow T_j}\sup_{\mathbb{S}^2}|A_{F(\cdot,t)}|=\infty.
\]
Reflection is an isometry exchanging the two hemispheres, and hence
\[
    \sup_D|A_{F|_D}(\cdot,t)| =\sup_{\mathbb{S}^2}|A_{F(\cdot,t)}|.
\]
Thus the free boundary mean curvature flow with initial surface $u_j(D)$ develops a singularity at $T_j<\infty$, and the second fundamental form of the time slices is unbounded as $t\uparrow T_j$. This proves (2).
\end{proof}
\vskip0.5cm
\bibliographystyle{amsalpha}
\bibliography{references}
\providecommand{\MR}{\relax\ifhmode\unskip\space\fi MR }
\providecommand{\MRhref}[2]{
    \href{http://www.ams.org/mathscinet-getitem?mr=#1}{#2}
}
\end{document}